\documentclass[reqno,10pt]{amsart}

\usepackage{amsmath,amsthm,amssymb}
\usepackage{enumitem}
\usepackage{stackengine}
\usepackage{xcolor,tikz}
\usetikzlibrary{arrows.meta, positioning}
\usepackage{appendix}
\usepackage{todonotes}

\usepackage{multicol, mathtools}

\usepackage[
    a4paper,
    top=25mm,
    bottom=25mm,
    left=30mm,
    right=30mm,
    footskip=12mm
]{geometry}

\newtheorem{theorem}{Theorem}[section]
\newtheorem{lemma}[theorem]{Lemma}
\newtheorem{proposition}[theorem]{Proposition}
\theoremstyle{definition}
\newtheorem{definition}[theorem]{Definition}
\newtheorem{corollary}{Corollary}[theorem]

\theoremstyle{remark}
\newtheorem{remark}[theorem]{Remark}

\newtheorem*{theoremA}{\textbf{\textup{Theorem A}}}
\newtheorem*{theoremB}{\textbf{\textup{Theorem B}}}
\newtheorem*{theoremC}{\textbf{\textup{Theorem C}}}

\newtheorem*{theoremF}{\textbf{\textup{Theorem F}}}

\numberwithin{equation}{section}

\def\XXint#1#2#3{{\setbox0=\hbox{$#1{#2#3}{\int}$}
     \vcenter{\hbox{$#2#3$}}\kern-.5\wd0}}

\newcommand{\ps}{(-\Delta_p)^s}
\newcommand{\na} {\nabla}

\newcommand{\Om}{\Omega}
\newcommand{\omc}{(\overline{\Omega})}
\newcommand{\pa}{\partial}
\newcommand{\bdry}{\mathbb{R}^n \setminus \Omega}

\newcommand{\sr}{\mathbb{R}}

\newcommand{\wsp}{W^{s,p} (\mathbb{R}^n)}
\newcommand{\test}{C_c^{\infty} (\Om)}

\newcommand{\R}{\mathbb{R}}

\newcommand{\cA}{\mathcal{A}}

\newcommand{\sgn}{\operatorname{sgn}}
\newcommand{\m}[1]{\mathcal{L}^n \left( #1 \right)}
\newcommand{\om}{\omega}

\newcommand{\pz}{P\'olya-Szeg\"o~}

\newcommand{\Rn}{\mathbb{R}^{n}}

\newcommand{\seminorm}[1]{[#1]_{s,p}}
\newcommand{\Dsp}{\mathcal{D}^{s,p}_{0}}

\newcommand{\Asym}{\mathcal{A}}

\newcommand{\dx}{\ dx}
\newcommand{\dy}{\ dy}
\newcommand{\dt}{\ dt}
\newcommand{\dz}{\ dz}
\newcommand{\norm}[1]{\left\| #1 \right\|}
\newcommand{\abs}[1]{\left| #1 \right|}

\newcommand{\semi}[1]{[#1]_{s,p}}

\usepackage{hyperref}

\begin{document}

\title[Quantitative stability of symmetry results in nonlocal setting]{Quantitative stability of nonlocal P\'olya-Szeg\"o inequality, Faber-Krahn inequality and Gidas-Ni-Nirenberg symmetry under domain perturbation}


\author{Avas Banerjee}
\email{avas24r@isid.ac.in (Avas Banerjee)}
\address{Theoretical Statistics and Mathematics Unit, Indian Statistical Institute, Delhi Centre, 7, S. J. S. Sansanwal Marg, 110016, New Delhi, India.}

\author{Sarbani Pramanik}
\email{sarbanipramanik20@iisertvm.ac.in (Sarbani Pramanik)}
\address{School of Mathematics, Indian Institute of Science Education and Research Thiruvananthapuram, Maruthamala, Thiruvananthapuram, Kerala, 695551, India.}



\subjclass{35R11, 49Q10, 49Q20, 49R05, 35B35}






\keywords{Quantitative stability, \pz inequality, Faber-Krahn inequality, Saint-Venant inequality, Gidas-Ni-Nirenberg symmetry, Two-copy space}


\begin{abstract}
    We establish, in the nonlocal setting, quantitative stability of three classical results involving symmetry. First, we prove a quantitative P\'olya-Szeg\"o inequality. In sharp contrast to its local counterpart, our estimate requires no Brothers-Ziemer-type condition, which is consistent with the characterization of the equality cases. In the absence of a coarea formula for $p>1$ and given the non-additivity of the Gagliardo seminorm with respect to the positive and negative parts of a function, our proof follows a new approach. We introduce a \textit{two-copy measure space} and derive an exact deficit identity in terms of the Riesz-Sobolev deficits of pairs of level sets, providing a quantitative refinement of the argument of Almgren-Lieb [J. Amer. Math. Soc. 2 (1989)]. We then carry this stability result forward in two directions. We obtain a stability estimate for a family of Faber-Krahn-type inequalities, extending the result of Brasco-Cinti-Vita [J. Funct. Anal. 279 (2020)] from $p=2$ to every $p>1$. The proof is variational -- we show that level sets of an almost minimizer are close to balls and almost exhaust the whole domain. As a corollary, we obtain the stability of the nonlocal Saint-Venant inequality for every $p>1$. Finally, we prove the quantitative stability of Gidas-Ni-Nirenberg-type symmetry of positive solutions to Dirichlet problems. In the nonlocal setting, to the best of our knowledge, this is the first result addressing stability of radial symmetry and monotonicity under domain perturbations. No regularity is imposed on the solution beyond boundedness, the domain is only assumed to be Lipschitz, and the nonlinearity may be discontinuous in certain cases. In particular, for least energy solutions, our stability estimate provides a quantitative version of the symmetry result of Chen-Li [Adv. Math. 335 (2018)].
\end{abstract}


\maketitle


\hypersetup{pdfborder={0 0 0}}   

\makeatletter
\def\l@section{\@tocline{1}{3pt}{0pc}{}{}}
\def\l@subsection{\@tocline{2}{0pt}{1.5pc}{2.3pc}{}}
\renewcommand{\tocsection}[3]{%
  \indentlabel{\setbox\z@\hbox{#2}\ifdim\wd\z@>\z@\textcolor{red}{\ignorespaces#1 #2.}\quad\fi}%
  \textcolor{red}{#3}}
\renewcommand{\tocsubsection}[3]{%
  \indentlabel{\setbox\z@\hbox{#2}\ifdim\wd\z@>\z@\textcolor{red}{\ignorespaces#1 #2.}\quad\fi}%
  \textcolor{red}{#3}}
\makeatother

\setcounter{tocdepth}{2}   
\tableofcontents

\hypersetup{pdfborder={0 0 1}}   


\section{Introduction}\label{introduction}

Symmetrization is one of the oldest and most effective devices in the analysis of problems involving symmetry. It connects or compares a set or a function with its ``symmetric" version. Roughly speaking, one makes a set or the level sets of a function radially symmetric while preserving their volume, and then studies how analytic quantities change under this process. For Dirichlet-type energies and principal frequency, this comparison leads to the \pz inequality and to the Faber-Krahn inequality, respectively. Another closely related question concerns the radial symmetry of positive solutions to elliptic problems with Dirichlet boundary conditions, which reflects the connection between the symmetry of the domain and that of the solutions. In essence, all three topics capture the common idea of symmetry, expressed either through sets or through functions.

In this paper, we connect these three problems through \emph{stability analysis} in the nonlocal framework. In general, stability analysis asks whether a rigidity statement persists in an approximate sense, quantifying how far an object can be from the optimal class in terms of the deficit in the inequality. In our setting, this means that near equality implies near symmetry. We first establish quantitative stability of the nonlocal \pz inequality, and then push it forward in two directions, obtaining two different types of stability -- a quantitative Faber-Krahn inequality and stability of radial symmetry under domain perturbation. Our results differ substantially from their local counterparts and from the existing literature, either in the statements themselves or in the methods of proof. We now discuss these results separately in the following subsections, and then devote a final subsection describing the main ideas behind our proofs.

\subsection{The \pz Inequality}\label{subsection_polya_szego_intro}

The classical \pz inequality states that Dirichlet-type integrals decrease under symmetrization. More precisely, if $u\in W^{1,p}(\R^n)$, $1 \leq p < \infty$, vanishes at infinity, then its symmetric decreasing rearrangement $u^*\in W^{1,p}(\R^n)$ and
\begin{equation}\label{equn_polya_szego_inequality_local}
    \int_{\R^n} |\nabla u^*|^p \dx \leq \int_{\R^n} |\nabla u|^p \dx.
\end{equation}
The original approach of \cite{polyaszego1951book}, based on the coarea formula and isoperimetric inequality, was made rigorous for Sobolev functions in \cite{talenti1976best, aubin1976problemes, hilden1976symmetrization}. Alternative proofs were later given via the Riesz rearrangement inequality in \cite{lieb1989nonlocal_plya_szego, lieb2001analysis}, and using two-point rearrangements or polarizations in \cite{baernstein1976spherical, brock2000approach}. For a detailed account, we refer to \cite{baernstein2019symmetrization, bianchi2024polya, kawohl2006rearrangements}. The inequality \eqref{equn_polya_szego_inequality_local} has since been extended in several directions, including Steiner symmetrization \cite{cianchi2006steiner}, convex symmetrization \cite{alvino1997convex}, functions of bounded variation \cite{cianchi2002functions}, Riemannian manifolds and metric measure spaces \cite{sperner1973symmetrisierung, balogh2023sharp, mondino2020polya, nobili2025fine}.

Once the inequality is established, it is natural to ask when equality holds in \eqref{equn_polya_szego_inequality_local}. Brothers and Ziemer \cite{brothers_ziemer1988local_polya_szego} proved that if $p>1$ and
\begin{equation}\label{eq:BZ}
    \m{\left\{ x:\nabla u^*(x)=0,\ 0 < u^* (x) < \mathrm{ess\ sup} \ u \right\}} = 0,
\end{equation}
then equality in \eqref{equn_polya_szego_inequality_local} implies $u=u^*(\cdot - x_0)$ a.e. for some $x_0 \in \R^n$; see also \cite{ferone2003minimal} for a different proof. Recently, \cite{cagnetti2025necessary_sufficient} showed that condition \eqref{eq:BZ} is necessary as well. Here, we emphasize the fact that \emph{a mere equality in \eqref{equn_polya_szego_inequality_local} does not force $u$ to be a translate of $u^*$}. For instance, one can consider a function $u$ which has a plateau at a level strictly between $0$ and $\mathrm{ess\ sup} \ u$ and the graph of $u$ above and below the plateau level are symmetric about different points. For $p=1$, however, rigidity fails even under \eqref{eq:BZ}; by the coarea formula, equality only ensures that almost every level set is a ball, with no relation between the centers.

The next refined question is the stability of \eqref{equn_polya_szego_inequality_local}:
\begin{equation*}
    \textit{if almost equality holds in \eqref{equn_polya_szego_inequality_local} and \eqref{eq:BZ}, how close is $u$ to a translate of $u^*$?}
\end{equation*}
This was answered by Cianchi-Esposito-Fusco-Trombetti \cite{cianchi2008stability_polya_szego}. Precisely, they established the following stability result.
\begin{theoremA}[\cite{cianchi2008stability_polya_szego}, Theorem 1.1]
    Let $p>1$ and $n\ge2$. There exist positive constants $r$, $\sigma$ and $C$, depending only on $n$ and $p$, such that for every $u\in W^{1,p}(\R^n)$ with $\m{\{|u|>0\}}=1$ and $\int_{\R^n} |\nabla u^*|^p \dx = 1$, there holds
    \begin{equation}\label{equn_ps_ceft}
        \min_{\pm}{ \inf_{x_0\in\Rn}{ \int_{\Rn} |u(x) \pm u^*(x+x_0)| \dx}} \leq C\ \left[ M_{u^*} \left(\mathcal{E}(u)^r \right)+ \mathcal{E}(u) \right]^{\sigma},
    \end{equation}
    where
    \begin{equation*}
        \mathcal{E}(u) = \frac{\int_{\R^n} |\nabla u|^p \dx}{\int_{\R^n}|\nabla u^*|^p \dx} - 1 \quad \text{and} \quad M_{u^*}(\zeta)= \m{\{|\nabla u^*| \leq \zeta\}\cap\{0<u^*<\operatorname{ess\,sup}u\}},\ \zeta \geq 0.
    \end{equation*}
\end{theoremA}
The term $M_{u^*}$ is a quantitative version of condition \eqref{eq:BZ}; the estimate \eqref{equn_ps_ceft} recovers the Brothers-Ziemer theorem \cite[Theorem 1.1]{brothers_ziemer1988local_polya_szego} when $\mathcal{E}(u) = 0$ and $M_{u^*} (0) = 0$. The proof of Theorem A is built on the approach of \cite[Theorem 1.1]{brothers_ziemer1988local_polya_szego}. The equality in the \pz inequality forces almost every level sets to be balls (possibly not concentric) and $|\na u|$ to be constant on $\{u = t\}$. In \cite{cianchi2008stability_polya_szego}, the authors derive the quantitative forms of these two facts from the quantitative isoperimetric inequality and a quantitative H\"older's inequality, respectively, and then combine them with the \pz deficit through the coarea formula. A further delicate argument is then carried out to show that the nearly spherical level sets are nearly concentric, and this is where $M_{u^*}$ enters. Signed functions are handled as well, by comparing $u$ with translates of $\pm u^*$.

Now, we turn to the nonlocal setting, where the inequality itself resembles the local case, but the rigidity phenomenon is \textit{fundamentally different}. The nonlocal counterpart of \eqref{equn_polya_szego_inequality_local} is due to Almgren and Lieb \cite{lieb1989nonlocal_plya_szego} and the equality cases are characterized by Frank-Seiringer \cite{frank_seiringer2008rigidity_nonlocal_polya_szego}.
\begin{theoremB}[\cite{lieb1989nonlocal_plya_szego}, Theorem 9.2]
    Let $1 \leq p < \infty$ and $0 < s < 1$. If $u \in \wsp$, then $u^* \in \wsp$ and
    \begin{equation}\label{equn_nonlocal_polya_szego}
        \seminorm{u^*}^p \leq \seminorm{u}^p.
    \end{equation}
\end{theoremB}

\begin{theoremC}[\cite{frank_seiringer2008rigidity_nonlocal_polya_szego}, Theorem A.1]
    For $p=1$, equality holds in \eqref{equn_nonlocal_polya_szego} if and only if $u$ is proportional to a non-negative function $v$ such that the level set $\{ v > \tau \}$ is a ball for a.e. $\tau > 0$. For $p>1$, equality holds in \eqref{equn_nonlocal_polya_szego} if and only if $u$ is proportional to a translate of a symmetric decreasing function.
\end{theoremC}
The main difficulty in the nonlocal framework is that the Gagliardo seminorm, for $p>1$, admits no coarea formula. The proofs in \cite{lieb1989nonlocal_plya_szego} and \cite{frank_seiringer2008rigidity_nonlocal_polya_szego} rely on the Riesz rearrangement inequality and its rigidity, respectively. Notably, no analogue of condition \eqref{eq:BZ} is needed in Theorem C; since the kernel $|z|^{-n-sp}$ is \emph{strictly decreasing}, the equality in the Riesz inequality forces the relevant sets to be concentric balls. See \cite{lieb1977existence, burchard1994cases} for the complete characterization of the equality cases in the Riesz inequality. For $p=1$, in view of the coarea formula $\displaystyle [u]_{s,1} = 2 \int_0^\infty P_s(\{u>t\})\ dt$, equality in \eqref{equn_nonlocal_polya_szego} only ensures that almost every level set is a ball, similar to the local case. 

In view of Theorem C, it is natural to expect a quantitative stability estimate for \eqref{equn_nonlocal_polya_szego} solely in terms of the deficit 
$$ \mathcal{D}_{\rm PS}(u) := \frac{\semi{u}^p-\semi{u^*}^p}{[u^*]_{s,p}^p},$$
with no analogue of the term $M_{u^*}$ as in \cite{cianchi2008stability_polya_szego}. To the best of our knowledge, no such result has been recorded in the literature and this is the content of our first main result.

\begin{theorem}[Quantitative nonlocal \pz principle]\label{theorem_polya_szego_stability}
    Let $n\ge2$, $1<p<\infty$ and $0<s<1$. Then there exist positive constants $C$ and $\gamma$, depending only on $n$, $p$ and $s$, such that for every $u\in W^{s,p}(\R^n)$ satisfying 
    \begin{equation}\label{finite_measure_condition}
        \m{\{|u|>0\}}<+\infty,
    \end{equation}
    there holds
    \begin{equation}\label{equn_polya_szego_stability_estimate}\tag{QPS}
        \min_{\pm} \inf_{x_0 \in \sr^n} \int_{\sr^n} \abs{u(x) \pm u^*(x+x_0)} \dx \leq C\ \m{\{|u|>0\}}^{1- \frac{1}{p} + \frac{s}{n}}\ \seminorm{u^*}\ \mathcal{D}_{\rm PS}(u)^{\gamma}.
    \end{equation}
    Moreover, if $u \geq 0$, the minimum over $\pm$ is attained with the sign ``$-$'', i.e.
    \begin{equation}\label{equn_polya_szego_stability_estimate_plus}\tag{QPS$_+$}
        \inf_{x_0 \in \sr^n} \norm{u - u^*(\cdot + x_0)}_{L^1(\sr^n)} \leq C\ \m{\{|u| > 0\}}^{1- \frac{1}{p} + \frac{s}{n}}\ \seminorm{u^*}\ \mathcal{D}_{\rm PS}(u)^{\gamma}.
    \end{equation}
\end{theorem}

\smallskip

We emphasize, that unlike the local case, flat plateaus of $u^*$ pose no obstruction here. Our proof captures this purely nonlocal phenomenon quantitatively, establishing the ``unconditional" $L^1$-stability estimate \eqref{equn_polya_szego_stability_estimate}. A key ingredient in the proof is the quantitative nonlocal isoperimetric inequality, for which we refer to \cite{fusco2011quantitative} and \cite{figalli2015stability_nonlocal_isoperimetric}. In this framework, the main difficulties stem from the lack of the coarea formula and the fact that the Gagliardo seminorm is not additive with respect to the positive and negative parts of a function. As a result, the proof of Theorem \ref{theorem_polya_szego_stability} differs substantially from the local argument in \cite{cianchi2008stability_polya_szego}, and we discuss it in detail in Subsection \ref{subsection_strategy_and_novelty}. We conclude this subsection on the nonlocal \pz inequality with a few remarks.

\begin{remark}
    In view of the continuous embedding $\displaystyle W^{1,p}(\R^n)\hookrightarrow W^{s,p}(\R^n)$ and the Bourgain-Brezis-Mironescu formula $\displaystyle \lim_{s\to1^-}(1-s)\semi{u}^p=K_{n,p}\int_{\R^n}|\nabla u|^p\,dx$, the local P\'olya--Szeg\"o inequality \eqref{equn_polya_szego_inequality_local} can be recovered from the nonlocal one \eqref{equn_nonlocal_polya_szego}. However, because of the different rigidity (Theorem~C versus the Brothers--Ziemer theorem) and stability (Theorem~A versus Theorem~\ref{theorem_polya_szego_stability}) properties of the two inequalities, it is not possible to deduce the local stability result from the nonlocal one.
\end{remark}

\begin{remark}
    Using the Gagliardo-Nirenberg interpolation inequality (\cite[Lemma 2.3]{franzina2019non}), the $L^1$ norm on the left-hand side of \eqref{equn_polya_szego_stability_estimate} can be replaced by the $L^q$ norm for every $q\in[1,p_s^*)$ if $sp<n$, every $q\in[1,\infty)$ if $sp=n$, and $q=\infty$ if $sp>n$, where $p_s^*=np/(n-sp)$. On the other hand, an estimate of this form is not expected to hold with $q=p^*_s$. 
\end{remark}

\begin{remark}
    The case $p=1$ is excluded from Theorem~\ref{theorem_polya_szego_stability}. The fractional isoperimetric inequality $P_s(E)\ge P_s(E^*)$ is equivalent to Theorem~B with $p=1$ and the sharp quantitative stability of the nonlocal isoperimetric inequality is already done in \cite{figalli2015stability_nonlocal_isoperimetric}.
\end{remark}


\subsection{The Faber-Krahn Inequality}\label{subsection_faber_krahn_intro}

The first and most classical application of the P\'olya-Szeg\"o inequality concerns the principal frequency of a domain. In 1877, Lord Rayleigh conjectured that among all membranes of a given area, the circular one has the deepest principal tone \cite{strutt1894theory}. This was proved for planar domains independently by Faber \cite{faber1923beweis} and Krahn \cite{krahn1925rayleigh}, and Krahn later extended it to all dimensions in \cite{krahn1926minimaleigenschaften}. The principal frequency of a domain corresponds to the first Dirichlet eigenvalue of the Laplacian, which is defined by
\begin{equation*}
    \lambda_{1,2} (\Omega) = \min_{u\in \mathcal{D}^{1,2}_0 (\Omega) \setminus \{0\}} \frac{\int_\Omega |\nabla u|^2 \dx}{\int_\Omega u^2 \dx} = \min_{u\in \mathcal{D}^{1,2}_0 (\Omega)}{ \left\{ \int_\Omega |\nabla u|^2 \dx : \norm{u}_2 = 1 \right\} },
\end{equation*}
where $\Om$ is an open set with $\m{\Om} < \infty$ and $\mathcal{D}^{1,2}_0 (\Omega)$ denotes the closure of $C^\infty_c(\Omega)$ with respect to the norm $\|\nabla u\|_{L^2 (\Om)}$. Equivalently, $\lambda_{1,2} (\Omega)$ is the smallest real number $\lambda$ for which the Dirichlet boundary value problem
\begin{equation*}
    \begin{aligned}
        -\Delta u &= \lambda u \text{ in } \Om\\
        u &= 0 \text{ on } \partial\Om
    \end{aligned}
\end{equation*}
admits a positive solution in $\mathcal{D}^{1,2}_0 (\Omega)$. The Faber-Krahn inequality states that
\begin{equation}\label{equn_fk_local_linear_1}
    \lambda_{1,2} (\Omega) \geq \lambda_{1,2} (B_\Om),
\end{equation}
where $B_\Om$ is a ball in $\sr^n$ with $\m{B_\Om} = \m{\Om}$. Noting the natural scaling $\lambda_{1,2} (t\Omega) = t^{-2} \lambda_{1,2}(\Omega)$, \eqref{equn_fk_local_linear_1} can equivalently be written in the following scale-invariant form:
\begin{equation}\label{equn_fk_local_linear_2}
    \m{\Om}^{2/n} \lambda_{1,2}(\Om) \geq \m{B}^{2/n} \lambda_{1,2}(B),
\end{equation}
which holds for any ball $B \subset \sr^n$. Moreover, equality holds in \eqref{equn_fk_local_linear_2} if and only if $\Om$ is a ball, up to sets of zero capacity. The proof of \eqref{equn_fk_local_linear_2}, essentially due to Faber and Krahn and systematized by P\'olya and Szeg\"o \cite{polyaszego1951book}, is a direct consequence of \eqref{equn_polya_szego_inequality_local}.

For $1<p<\infty$, the first Dirichlet eigenvalue of the $p$-Laplacian is defined as
\begin{equation*}
    \lambda_{1,p} (\Om) = \min_{u\in \mathcal{D}^{1,p}_0 (\Omega)}{ \left\{ \int_\Omega |\nabla u|^p \dx : \norm{u}_p = 1 \right\} },
\end{equation*}
and the Faber-Krahn inequality reads as follows:
\begin{equation}\label{equn_fk_local_nonlinear}
    \m{\Om}^{p/n} \lambda_{1,p}(\Om) \geq \m{B}^{p/n} \lambda_{1,p}(B), \text{ for any ball } B\subset \sr^n,
\end{equation}
with the equality attained only for balls. For complete proofs, we refer to \cite{alvino1998properties, bhattacharya1999proof}. The result can be further generalized to a family of Faber-Krahn-type inequalities
\begin{equation}\label{fk_general_local}
    \m{\Om}^{\frac{p}{q} - 1 + \frac{p}{n}}\lambda_{1,p,q}(\Om) \geq \m{B}^{\frac{p}{q} - 1 + \frac{p}{n}}\lambda_{1,p,q}(B),
\end{equation}
for $1 \leq q < p^*$ if $p<n$ and $1 \leq q < \infty$ if $p\geq n$, where $p^*$ is the critical Sobolev exponent and $\lambda_{1,p,q}(\Om)$ denotes the sharp Poincar\'e-Sobolev constant, given by
\begin{equation}
    \lambda_{1,p,q} (\Om) = \min_{u\in \mathcal{D}^{1,p}_0(\Om) \setminus \{0\}} \frac{\|\nabla u\|^p_p}{\|u\|^p_q} = \min_{u\in \mathcal{D}^{1,p}_0 (\Omega)}{ \left\{ \int_\Om |\nabla u|^p \dx : \norm{u}_q = 1 \right\} }.\nonumber
\end{equation}
Here also, the equality holds in \eqref{fk_general_local} only for balls \cite[eq. (1.8)]{brasco2015faber}. For similar results in the manifold settings, see \cite{chavel1984eigenvalues, sperner1973symmetrisierung, berardmeyer1982, matei2000first, mondino2020polya} among others.

Since balls are the only equality cases in \eqref{equn_fk_local_nonlinear}, it is natural to ask whether the Faber-Krahn deficit $\lambda_{1,p}(\Om) - \lambda_{1,p}(\Om^*)$ controls, in a quantitative way, how far $\Omega$ is from being a ball. The initial contributions in this direction are due to Melas \cite{melas1992stability} and Hansen-Nadirashvili \cite{hansen1994isoperimetric} for Dirichlet eigenvalues of the Laplacian. Later \cite{bhattacharya2001some} obtained a lower bound of the Faber-Krahn deficit with $\mathcal{A}(\Om)^3$, where $\cA(\Om)$ denotes the Fraenkel asymmetry, for bounded planar domains. Fusco-Maggi-Pratelli \cite{fusco2009stability} considered the family of Faber-Krahn-type inequalities given by \eqref{fk_general_local} and established the quantitative stability result
\begin{equation*}
    \mathcal{A}(\Om) \leq C(n,p,q) D_{p,q}(\Om)^{1/(2+p)},
\end{equation*}
where the deficit $D_{p,q}(\Om)$ is given by
\begin{equation*}
    D_{p,q}(\Om) = \frac{\m{\Om}^{\frac{p}{q} - 1 + \frac{p}{n}}\lambda_{1,p,q}(\Om)}{\m{B}^{\frac{p}{q} - 1 + \frac{p}{n}}\lambda_{1,p,q}(B)} - 1.
\end{equation*}
All these works follow a common strategy -- in the proof of the \pz inequality \eqref{equn_polya_szego_inequality_local}, the isoperimetric inequality is replaced by a quantitative version \cite{fusco2008sharp, cicalese2012selection} and applied to the level sets of the eigenfunction; the asymmetry of these level sets is then transferred to that of $\Om$. This approach, however, fails to capture the optimal exponent. It was conjectured independently in \cite{bhattacharya1999estimates, nadirashvili1996conformal} that the best possible exponent of $\mathcal{A}(\Om)$ is $2$. This conjecture was settled in \cite[Main theorem]{brasco2015faber} for the Laplacian, and \cite{fusco2017quantitative} obtained the sharp exponent for the $p$-Laplacian. For other types of stability results related to Faber-Krahn-type inequalities, see \cite{allen2021sharp, allen2023linear} and the references therein.

In the nonlocal setting, the sharp Poincar\'e-Sobolev constant is defined as
\begin{equation*}
    \lambda_{s,p,q} (\Om) = \min_{u\in \mathcal{D}^{s,p}_0(\Om) \setminus \{0\}} \frac{\seminorm{u}^p}{\|u\|^p_q} = \min_{u\in \mathcal{D}^{s,p}_0 (\Omega)}{ \left\{ \seminorm{u}^p : \norm{u}_q = 1 \right\} },
\end{equation*}
where $1<p<\infty$, $0<s<1$, $1\leq q < p_s^* = \frac{np}{n-sp}$ and $\mathcal{D}_0^{s,p}(\Omega)$ is the closure of $C_c^\infty (\Om)$ with respect to the norm $[\cdot]_{W^{s,p}(\sr^n)}$. The particular case $q=p$ corresponds to the first eigenvalue of the fractional $p$-Laplacian with zero exterior condition. Analogous to the local case, the nonlocal \pz inequality (Theorem B) and its rigidity (Theorem C) yield the following family of nonlocal Faber-Krahn-type inequalities.

\begin{theorem}\label{general nonlocal Faber Krahn}
    Let $1<p<\infty$, $0<s<1$, $1 \leq q< p_s^*=\frac{np}{n-sp}$ and let $\Omega\subset\R^n$ be open with $\m{\Omega}<\infty$. Then for any ball $B \subset \sr^n$,
    \begin{equation}\label{equn_general nonlocal Faber Krahn}
        \m{\Omega}^{\frac{p}{q} - 1 + \frac{sp}{n}} \lambda_{s,p,q} (\Omega) \geq \m{B}^{\frac{p}{q} - 1 + \frac{sp}{n}} \lambda_{s,p,q}(B),
    \end{equation}
    and equality holds if and only if $\Omega$ is a ball (up to a set of zero $(s,p)$-capacity).
\end{theorem}

When $q=p$, Theorem \ref{general nonlocal Faber Krahn} gives the usual Faber-Krahn inequality proved in \cite[Theorem 3.5]{brasco2014fractional}. In \cite[Theorem 3.3]{brasco2020quantitative}, Brasco, Cinti and Vita considered the inequality \eqref{equn_general nonlocal Faber Krahn} in the case $p=2$ and established a quantitative stability result.
\begin{theoremF}[\cite{brasco2020quantitative}, Theorem 1.3]
    Let $n \geq 2$, $0<s<1$ and $1 \leq q < 2^*_s$. For every open $\Omega \subset \R^n$ with $\m{\Omega}<\infty$,
    \begin{equation}\label{equn_fk_stability_brasco}
        \m{\Omega}^{\frac{2}{q} - 1 + \frac{2s}{n}} \lambda_{s,2,q}(\Omega) - \m{B}^{\frac{2}{q} - 1 + \frac{2s}{n}} \lambda_{s,2,q}(B) \geq \frac{\sigma_1}{1-s} \mathcal{A}(\Omega)^{\frac{3}{s}},
    \end{equation}
    where $\sigma_1 = \sigma_1(n,s,q) > 0$ and is uniform as $s\nearrow1$.
\end{theoremF}
Very recently, \cite{goldman2026fractionalfaberkrahninequalitysharp} obtained a sharp version of \eqref{equn_fk_stability_brasco} by replacing the exponent $3/s$ by $2$, which was also conjectured in \cite[Remark 1.6]{brasco2020quantitative}. However, the approaches in \cite{brasco2020quantitative} and \cite{goldman2026fractionalfaberkrahninequalitysharp} both rely on the Caffarelli-Silvestre extension, which is specific to the linear case and does not extend to the fractional $p$-Laplacian for $p\not= 2$. Nevertheless, employing the stability of the nonlocal \pz inequality (Theorem \ref{theorem_polya_szego_stability}), we establish a quantitative version of the family of Faber-Krahn-type inequalities given by \eqref{equn_general nonlocal Faber Krahn}, which is the second main result of this article.

To this end, we define the generalized nonlocal Faber-Krahn deficit as
\begin{equation}\label{equn_fk_deficit}
    \mathcal{D}_{\rm FK}(\Omega) := \frac{\m{\Om}^{\frac{p}{q} - 1 + \frac{sp}{n}} \lambda_{s,p,q}(\Om)}{\m{B}^{\frac{p}{q} - 1 + \frac{sp}{n}} \lambda_{s,p,q}(B)} - 1,
\end{equation}
where $\Om \subset \sr^n$ is any open set with finite measure and $B \subset \sr^n$ is a ball.

\begin{theorem}[Quantitative version of generalized nonlocal Faber-Krahn inequality]\label{theorem_stability_nonlocal_faber_krahn}
    Let $n \geq 2$, $1<p<\infty$, $0< s < 1$, $1 \leq q < p_s^*$ and $\Omega \subset \R^n$ be any open set with $0 < \m{\Om} < \infty$. Then, there exists $C= C(n,p,s,q) > 0$ such that for any ball $B \subset \sr^n$, there holds
    \begin{equation*}
        \mathcal{A}(\Om) \leq C\ \mathcal{D}_{\rm FK} (\Om)^{\gamma/2},
    \end{equation*}
    where $\gamma = \gamma(n,p,s) > 0$ is the exponent obtained in Theorem \ref{theorem_polya_szego_stability} and $\mathcal{D}_{\rm FK} (\Om)$ is given by \eqref{equn_fk_deficit}.
\end{theorem}

The case $q=1$ is of particular interest, as it corresponds to the \textit{Saint-Venant inequality}: among all domains of a given volume, the ball maximizes the torsional rigidity. For an open set $\Omega \subset \mathbb R^n$ with $0<\m{\Om} <\infty$, the $(s,p)$-torsional rigidity of $\Om$ is defined by
\begin{equation}\label{defn_torsion}
    \mathcal T_{s,p}(\Omega) :=\left(\frac{1}{\lambda_{s,p,1} (\Om)}\right)^{\frac{1}{p-1}} = \max \left\{ \left( \int_{\Omega} |v| \dx \right)^{\frac{p}{p-1}} :\ v \in \mathcal D^{s,p}_0(\Omega),\ [v]_{s,p}=1\right\}.
\end{equation}
It is also straightforward to note that $\mathcal T_{s,p}(\Omega)$ has the following equivalent characterization:
\begin{equation*}
    \mathcal T_{s,p}(\Omega) = \int_\Omega u_{s,p,\Om} \dx,
\end{equation*}
where the $(s,p)$-torsion function $u_{s,p,\Om} \in \mathcal D^{s,p}_0(\Omega)$ is the unique positive solution of
\begin{equation*}
    \begin{aligned}
        \ps u &= 1 \text{ in } \Om\\
        u &= 0 \text{ in } \bdry
    \end{aligned}
\end{equation*}
With this definition of $\mathcal T_{s,p}(\Omega)$, taking $q=1$ in Theorem \ref{general nonlocal Faber Krahn}, we obtain the nonlocal Saint-Venant inequality
\begin{equation}\label{nonlocal Saint Venant inequality}
    \frac{\mathcal T_{s,p}(B)}{\m{B}^{1+\frac{sp}{n(p-1)}}} \geq \frac{\mathcal T_{s,p}(\Omega)}{\m{\Omega}^{1+\frac{sp}{n(p-1)}}},
\end{equation}
for every open set $\Omega$ with finite measure and every ball $B$ in $\sr^n$. For a detailed account on this topic, see \cite[page 87]{polyaszego1951book} and \cite[Section 3]{franzina2019non}. Quantitative stability of the Saint-Venant inequality was established in \cite{brasco2015faber, fusco2017quantitative} in the local case. In the nonlocal case, it was obtained for $p=2$ in \cite{brasco2020quantitative}, and a sharp version, again for $p=2$, is recently proved in \cite{goldman2026fractionalfaberkrahninequalitysharp}. In this article, as a direct consequence of Theorem \ref{theorem_stability_nonlocal_faber_krahn}, we obtain the following quantitative stability of the nonlocal Saint-Venant inequality for every $p>1$.

\begin{corollary}\label{general nonlocal Saint-Venant stability}
    Let $n \geq 2$, $1<p<\infty$, $0<s<1$ and $\Om \subset \sr^n$ be any open set with $0 < \m{\Om} < \infty$. Then there exists $C= C(n,p,s) > 0$ such that for every ball $B \subset \sr^n$,
    \begin{equation*}
        \frac{\mathcal T_{s,p}(B)}{\m{B}^{1+\frac{sp}{n(p-1)}}} - \frac{\mathcal T_{s,p}(\Omega)}{\m{\Om}^{1+\frac{sp}{n(p-1)}}}\ \geq\ C\ \mathcal A(\Omega)^{2/\gamma},
    \end{equation*}
    where $\gamma = \gamma(n,p,s) > 0$ is as in Theorem \ref{theorem_polya_szego_stability}.
\end{corollary}


\subsection{Gidas-Ni-Nirenberg-type Symmetry}\label{subsection_radial_symmetry_intro}

We now turn to the second direction in which the stability of nonlocal \pz inequality is carried forward, namely Gidas-Ni-Nirenberg-type symmetry for nonlocal Dirichlet problems. In the seminal work \cite{gidas1979symmetry}, Gidas-Ni-Nirenberg established that if $u \in C^2 \omc$ is a positive solution of
\begin{equation}\label{equn_symmetry_intro_local}
    \begin{aligned}
        -\Delta u &= f(u) \text{ in } \Omega\\
        u &= 0 \text{ on } \partial \Omega
    \end{aligned}
\end{equation}
where $\Om$ is a ball in $\sr^n$ and $f$ is a $C^1$-function, then $u$ is radially decreasing. This result was later extended in \cite{berestycki1991method, dancer1992some} under weaker regularity assumptions on both $f$ and $\Om$. Analogous results for the $p$-Laplacian, in smooth domains and with locally Lipschitz $f$, were obtained in \cite{damascelli1998monotonicity, damascelli2004regularity}. For symmetry results in the whole space, we refer to \cite{gidas1981symmetry, damascelli1999symmetry}. The proofs in Gidas-Ni-Nirenberg \cite{gidas1979symmetry} as well as in \cite{berestycki1991method, dancer1992some, damascelli1998monotonicity, damascelli2004regularity, gidas1981symmetry, damascelli1999symmetry} rely on the moving plane method, introduced by Alexandrov \cite{alexandrov1962characteristic} and Serrin \cite{serrin1971symmetry}. A different approach, based on isoperimetric inequality and Pohozaev identity, was introduced by Lions \cite{lions1981two}. He proved the symmetry of positive solutions of \eqref{equn_symmetry_intro_local} when the dimension is $n=2$ and $f$ is discontinuous. Subsequently, this method was extended to the $p$-Laplacian, first for $p=n$ in \cite{kesavan1994symmetry} and then for every $p \in (1, \infty)$ and $n$ in \cite{serra2013radial}.

The nonlocal setting has also been extensively studied in the context of radial symmetry and monotonicity of positive solutions. For the fractional Laplacian, symmetry results for various nonlinearities were obtained in \cite{lopez2005comparison, felmer2014radial, chen2017direct} via the method of moving planes. Chen-Li \cite{chen2018maximum} extended this method to the fractional $p$-Laplacian and established that any positive solution $u \in C^{1,1}_{\mathrm{loc}} (B_1 (0)) \cap C(\overline{B_1 (0)})$ of
\begin{equation}\label{equn_symmetry_intro_nonlocal}
    \begin{aligned}
        (-\Delta_p)^s u &= u^q \text{ in } B_1 (0),\ q\geq p-1\\
        u &= 0 \text{ on } \sr^n \setminus B_1 (0)
    \end{aligned}
\end{equation}
is radially symmetric and monotone decreasing about the origin.
Further results for locally Lipschitz nonlinearities were obtained in \cite{wu2020sliding, dai2022monotonicity}. However, in all these works, the ``direct method" of moving plane is carried out under the $C^{1,1}_{\mathrm{loc}}$-regularity assumption on the solutions, which is too restrictive. Indeed, interior $C^{1, \alpha}$-regularity of fractional $p$-harmonic functions is currently known only for $2 \leq p < \frac{2}{1-s}$; see \cite{giovagnoli2025c} for details. Very recently, \cite{biswas2026strong} obtained a symmetry result for $C^1$-solutions when $p > 2$ and \cite{xu2026direct} established radial symmetry and monotonicity in the case $1<p\leq 2$ assuming only $L^\infty$-regularity of the solutions. For results in $\sr^n$, see \cite{chen2006classification, felmer2014radial, chen2017direct} in the linear case and \cite{chen2018maximum, wu2020sliding, dai2022monotonicity, xu2026direct} in the nonlinear case.

In contrast with the qualitative theory, stability of Gidas-Ni-Nirenberg-type symmetry is a recent topic. Even for local operators, apart from the early work of Rosset \cite{rosset1994approximate}, quantitative results \cite{ciraolo2024quantitative, dipierro2025quantitative, ciraolo2025quantitative, ciraolo2025quantitativeJMPA, gatti2025approximate} have appeared only in the last few years. For the Laplacian, both \cite{rosset1994approximate} and \cite{ciraolo2024quantitative} consider domain perturbations and use a quantitative moving plane method to obtain stability of radial monotonicity and radial symmetry respectively. For the $p$-Laplacian, \cite{dipierro2025quantitative} compares $u$ with $u^*$ in $L^1$, using integral identities in the spirit of the rigidity result of Serra \cite{serra2013radial}. In \cite{ciraolo2025quantitative}, the authors establish a similar $L^1$-stability estimate under much weaker assumptions on $f$ and $\Om$ by employing a quantitative Talenti-type comparison principle. For other notions of stability of symmetry, we refer to \cite{ciraolo2024quantitative, gatti2025approximate} for bounded domains and \cite{ciraolo2025quantitativeJMPA} for the whole space. In the nonlocal framework, to the best of our knowledge, the only available stability result is \cite{shen2026quantitative}, which treats perturbations of the nonlinearity but only in the case $p=2$; no stability results are known under domain perturbation or for nonlinear nonlocal operators.

The third main result of this paper combines both of these features. We consider the following Dirichlet problem
\begin{equation}\tag{$P$}\label{P}
    \left.
    \begin{aligned}
        \ps u &= f(u) &&\text{in } \Om\\
        u &> 0 &&\text{in } \Om\\
        u &= 0 &&\text{in } \bdry
    \end{aligned}
    \right\}
\end{equation}
where $n \geq 2$, $1 < p < \infty$, $s \in (0,1)$, $f : [0,\infty) \to \sr$ is a non-negative continuous function and $\Om \subset \sr^n$ is a bounded open set with Lipschitz boundary. Note that the requirement ``$u>0$ in $\Om$" is not restrictive and can be relaxed to $u \geq 0$, $u \not\equiv 0$ in $\Om$. As $f \geq 0$, it follows from the strong minimum principle \cite[Theorem A.1]{brasco2014convexity} that any non-negative non-trivial solution $u$ is strictly positive in $\Om$. Although \cite[Theorem A.1]{brasco2014convexity} is stated for connected sets, the result holds even if $\Om$ is disconnected; see \cite[Proposition 2.6]{brasco2016second} in this regard. We now establish our quantitative stability result (Theorem \ref{theorem_symmetry_stability}) under the following hypotheses.

\begin{enumerate}
    \item[(A1)] The map $t \mapsto f(t) t^{1-p}$ is monotone on $(0, \infty)$ and one of the following holds:
    \begin{enumerate}
        \item[(A1-a)] the map $t \mapsto f(t) t^{1-p}$ is non-increasing, or

        \item[(A1-b)] the map $t \mapsto f(t) t^{1-p}$ is increasing with $\lim_{t \to 0+} \frac{f(t)}{t^{p-1}} =0$, $\lim_{t \to \infty} \frac{f(t)}{t^{p-1}} = + \infty$ and there exists $C_0 > 0$ such that
        \[ f(t) \leq C_0 \left( 1 + t^r \right), \text{ for all } t \geq 0, \text{ where } r \in \begin{cases}
        \left( p-1, p_s^* -1 \right), \text{ if } sp<n,\\
        \left( p-1, \infty \right), \text{ if } sp \geq n,
        \end{cases}\]
        and $p_s^*$ is the critical fractional Sobolev exponent.
    \end{enumerate}

    \smallskip

    \item[(A2)] Let $u \in \Dsp (\Om) \cap L^{\infty}(\Om)$ be a weak solution of \eqref{P}. In case of (A1-b), we assume, in addition, that $u$ is a least energy solution.
\end{enumerate}

\begin{remark}
    The boundedness of $u$ in (A2) is not an additional condition. In both cases (A1-a) and (A1-b), $f$ has at most subcritical growth, so every weak solution of \eqref{P} is in $L^\infty (\Om)$, for instance, see \cite[Theorem 3.1]{brasco2016second}, \cite[Proposition 2.3]{iannizzotto2026doubly}; also see \cite[Theorem 3.2]{franzina2013fractional} and \cite[Theorem 3.3]{brasco2014fractional} for eigenvalue problems.
\end{remark}

Next, to measure the closeness of $\Omega$ to a ball, we consider the inradius of $\Om$, given by
\begin{equation*}
    r_{\mathrm{in}} (\Om):= \sup \left\{ r > 0 : \exists\ x \in \Om \text{ such that } B_r(x) \subset \Om \right\},
\end{equation*}
and define the normalized inradius deficit as
\begin{equation*}
    \mathcal{D}_{\mathrm{in}}(\Om):= \frac{r_{\mathrm{in}} (\Om^*) - r_{\mathrm{in}} (\Om)}{r_{\mathrm{in}} (\Om^*)} = \frac{\rho_{\Om} - r_{\mathrm{in}} (\Om)}{\rho_{\Om}},
\end{equation*}
where $\rho_\Om$ denotes the radius of $\Om^*$. We further set
\begin{equation}\label{equn_symmetry_setting_the_constants}
    \gamma' := \min \left\{ \gamma,\ 1/p \right\}, \quad M := \norm{u}_\infty \quad \text{and} \quad M_f := \sup_{[0,M]} f,
\end{equation}
where $\gamma$ is the exponent obtained in Theorem \ref{theorem_polya_szego_stability}.

\begin{theorem}\label{theorem_symmetry_stability}
    Let $n \geq 2$, $1<p<\infty$, $s \in (0,1)$ and assume (A1)-(A2). Then there exists a positive constant $C$, depending on $n$, $p$, $s$, $\m{\Om}$, $M$, $M_f$, and also on $C_0$ and $r$ in case of (A1-b), such that
    \begin{equation}\label{equn_theorem_stability_symmetry}
        \inf_{x_0 \in \sr^n} \int_{\sr^n} \abs{u(x) - u^* (x+ x_0)} \dx \leq C\ \mathcal{D}_{\mathrm{in}}(\Om)^{\gamma'},
    \end{equation}
    where $\gamma'$ is given in \eqref{equn_symmetry_setting_the_constants}.
\end{theorem}

Theorem \ref{theorem_symmetry_stability} applies to a broad class of nonlinearities. Assumption (A1-a) covers the torsion problem for $f \equiv 1$ and sublinear nonlinearities such as $f(t) = ct^q$ or $f(t) = c(t^{q_1} + t^{q_2} )$ with $0 \leq q,\ q_1,\ q_2 < p-1$ and $c>0$. The homogeneous case $f(t) = \lambda_{s,p}(\Om) t^{p-1}$ is also included in (A1-a). In this case, Theorem \ref{theorem_symmetry_stability} shows that if $\Om$ is close to a ball, the first eigenfunction (normalized suitably) is also nearly radial and radially decreasing. When $p \geq 2$, (A1-a) holds for every non-negative concave function $f$. Indeed, concavity together with $f(0) \geq 0$ implies $t \mapsto \frac{f(t)}{t}$ is non-increasing and so is $t \mapsto \frac{f(t)}{t^{p-1}}$. For $p=2$, one may view (A1-a) as a non-strict version of the condition in Brezis-Oswald uniqueness theorem \cite{brezis1986remarks}. Moreover, under (A1-a), the proof of Theorem \ref{theorem_symmetry_stability} does not use the continuity of $f$. It holds verbatim for $f : [0, \infty) \to [0, \infty)$ that are merely locally bounded on $[0,\infty)$, which allows discontinuous nonlinearities like $f(t) = c \chi_{[0,a)} (t)$, $a>0$. Under assumption (A1-b), Theorem \ref{theorem_symmetry_stability} covers, for least energy solutions, the superlinear, subcritical power nonlinearities as considered in \cite{chen2018maximum}.

Further discussion on Theorem \ref{theorem_symmetry_stability} and on the methodology of its proof is deferred to Subsection \ref{subsection_strategy_and_novelty}. We now conclude with the case of convex domains for which the inradius deficit is controlled by the nonlocal isoperimetric deficit (Lemma \ref{cap estimate}), leading to the following corollary.

\begin{corollary}\label{corollary_symmetry_stability_convex}
    Let (A1)-(A2) hold. Additionally, assume that $\Om$ is convex. Then there exists a positive constant $C$, depending on $n$, $p$, $s$, $\m{\Om}$, $M$, $M_f$, and also on $C_0$ and $r$ in case of (A1-b), such that
    \begin{equation}
        \inf_{x_0 \in \sr^n} \int_{\sr^n} \abs{u(x) - u^* (x+ x_0)} \dx \leq C\ \mathcal{D}_{\mathrm{iso}}(\Om; s)^{\gamma_1},
    \end{equation}
    where $\gamma_1 = \frac{\gamma'}{n+1}$ with $\gamma'$ as in \eqref{equn_symmetry_setting_the_constants} and $\mathcal{D_{\mathrm{iso}}} (\Om; s) = \frac{P_s (\Om) - P_s (\Om^*)}{P_s (\Om^*)}$ is the normalized isoperimetric deficit of $\Om$ with $P_s(\Om)$ denoting the nonlocal $s$-perimeter of $\Om$.
\end{corollary}

\subsection{Strategy and Novelty of our results}\label{subsection_strategy_and_novelty}

Now we discuss the underlying idea of our results and see how our results are different from the existing ones.

\medskip

\textbf{Stability of \pz inequality (Theorem \ref{theorem_polya_szego_stability}).} Our proof of the quantitative nonlocal \pz inequality builds upon the philosophy of retaining and quantifying the remainder terms discarded in Almgren-Lieb \cite{lieb1989nonlocal_plya_szego}. In \cite{lieb1989nonlocal_plya_szego}, the nonlocal \pz inequality is deduced by combining a double layer-cake representation of $|u(x)-u(y)|^p$ with a radial decomposition of the singular kernel $|x-y|^{-n-sp}$ and then invoking the Riesz rearrangement inequality. Turning this qualitative argument into a quantitative $L^1$-stability estimate for general (possibly sign-changing) functions in $W^{s,p}(\mathbb{R}^n)$ requires overcoming certain substantial structural obstacles that have no counterpart in the local theory. In particular, the nonlocal setting lacks a coarea formula for $p>1$, and the Gagliardo seminorm is not additive with respect to the positive and negative parts of $u$. These are discussed below.

\medskip

\textit{Exact deficit identity}: The local Dirichlet energy $\int_{\mathbb{R}^n} |\nabla u|^p \dx$ decomposes via the classical coarea formula into an integral over a single level parameter $t$. In contrast, no such analogue is available in the nonlocal setting for $p>1$: the integrand $|u(x)-u(y)|^p |x-y|^{-n-sp}$ involves the values of $u$ at two points $x$ and $y$, and cannot be split into contributions of single level sets. It can, however, be split in terms of pairs of level sets, and this leads to an exact identity for the \pz deficit. To explain the core mechanism, suppose first that $u \in W^{s,p}(\mathbb{R}^n)$ is non-negative. We express the two-point oscillation through the elementary identity
\begin{equation*}
    |a-b|^p = a^p + b^p - p(p-1) \int_0^\infty \int_0^\infty |t-\tau|^{p-2}\ \chi_{\{a>t\}}\ \chi_{\{b>\tau\}} \ d\tau \ dt, \text{ for } a, b \geq 0,
\end{equation*}
while representing the singular kernel as
\begin{equation*}
    |z|^{-n-sp} = (n+sp) \int_0^\infty r^{-n-sp-1} \chi_{B_r}(z) \ dr.
\end{equation*}
When these representations are inserted into $\seminorm{u}^p$, two distinct types of contributions emerge. The terms involving $u(x)^p + u(y)^p$ are individually infinite but become finite after the kernel is truncated near the origin. Also, since they depend only on the distribution function of $u$, they are identical for $u$ and $u^*$, and hence cancel while taking the difference $\seminorm{u}^p - \seminorm{u^*}^p$. The second contribution is a triple integral over the levels $t$, $\tau >0$ and radius $r > 0$, involving the Riesz-Sobolev functional
\begin{equation*}
    I(E, F; r) = \iint_{\mathbb{R}^n \times \mathbb{R}^n} \chi_E(x)\ \chi_F(y)\ \chi_{B_r}(x-y) \dx \dy
\end{equation*}
evaluated at pairs of level sets $E = \{u > t\}$ and $F = \{u > \tau\}$. Since $\{u^* > t\} = \{u > t\}^*$ for any $t>0$, this leads, for $u \geq 0$, to an exact identity for the \pz deficit:
\[ \delta_{\mathrm{PS}} (u) = c_{n,p,s} \int_0^\infty \int_0^\infty \abs{t - \tau}^{p-2} \int_0^\infty r^{-n -sp -1} D \left( \{u > t\}, \{u > \tau \}; r \right)\ dr\ d\tau\ dt, \]
where $D(E, F; r) = I(E^*, F^*; r) - I(E, F; r)$ is the Riesz-Sobolev deficit. The extension of this deficit identity to sign-changing functions requires one further idea, described next.

\medskip

\textit{Sign-changing functions and the two-copy measure space $X$}: When $u$ is sign-changing, a genuinely nonlocal obstruction arises. In the local setting, the positive and negative parts split as $\int_{\sr^n} |\na u|^p \dx = \int_{\sr^n} |\na u^+|^p \dx + \int_{\sr^n} |\na u^-|^p \dx$. In the nonlocal case, if $x$, $y$ are points such that $u(x)$ and $u(y)$ have the same sign, then $\abs{u(x) - u(y)}^p = \abs{u^+(x) - u^+(y)}^p + \abs{u^-(x) - u^-(y)}^p$, whereas if $u(x) > 0 > u(y)$, then $|u(x)-u(y)|^p = \left( u^+(x) + u^-(y) \right)^p > u^+(x)^p + u^-(y)^p$, yielding only the inequality $\seminorm{u}^p \geq \seminorm{u^+}^p + \seminorm{u^-}^p$. We therefore decompose the deficit as
\begin{equation*}
    \delta_{\rm PS}(u) = \widetilde{\delta}(u) + \left( \seminorm{u^+}^p + \seminorm{u^-}^p - \seminorm{u^*}^p \right), \text{ where } \widetilde{\delta}(u) := \seminorm{u}^p - \seminorm{u^+}^p - \seminorm{u^-}^p \geq 0.
\end{equation*}
A subtler difficulty remains within the bracketed term: in $\seminorm{u^+}^p + \seminorm{u^-}^p$, the level sets $\{u^+ > t\}$ and $\{u^- > t\}$ do not interact with each other, whereas the Schwarz rearrangement $u^* = |u|^*$ realizes them within a single ball $\{u^* > t\} = B_{\rho_t}(0) \subset \mathbb{R}^n$ of combined volume $\mu(t) = \m{\{u^+ > t\}} + \m{\{u^- > t\}} = \omega_n \rho_t^n$. To overcome this problem, we introduce the \textit{two-copy measure space} $X$, which serves as the foundational framework of our approach.

We define $X:= \mathbb{R}^n \times \{1, 2\}$, equipped with the product of Lebesgue measure and counting measure, and place $\{u^+ > t\}$ and $\{u^- > t\}$ on the two copies of $\Rn$ so that
\[ E_t:= \left( \{u^+ > t\}, \{u^- > t\} \right) \subset X. \]
Then $\abs{E_t} = \mathcal{L}^n(\{u^+ > t\}) + \mathcal{L}^n(\{u^- > t\})$ and the set $E_t^*$, the ball in $\sr^n$ centered at the origin with volume $\abs{E_t}$, is exactly $\{ u^* > t\}$. Next, the Riesz-Sobolev functional and its deficit are extended from $\sr^n$ to the present setting. For $E = (E^1, E^2)$, $F = (F^1, F^2) \subset X$, their interaction is measured componentwise and compared with that of $E^*$, $F^*$:
\[ I^X(E, F; r) := I(E^1, F^1; r) + I(E^2, F^2; r)\quad \text{and} \quad D^X(E, F; r) := I(E^*, F^*; r) - I^X(E, F; r),\]
where $E^*, F^* \subset \mathbb{R}^n$ are balls centered at the origin with $\mathcal{L}^n(E^*) = \abs{E}$ and $\mathcal{L}^n(F^*) = \abs{F}$ respectively. The interaction deficit $D^X(E, F; r) $ is non-negative (Lemma \ref{lemma_properties_in_X}~(a)) and with these notions, the deficit identity for non-negative functions extends to every sign-changing $u$ (Lemma~\ref{lemma_deficit_identity}) as
\begin{equation}\label{deficit_identity_introduction}
    \delta_{\rm PS}(u) = \widetilde{\delta}(u) + c_{n,p,s} \int_0^\infty \int_0^\infty |t-\tau|^{p-2} \int_0^\infty r^{-n-sp-1} D^X(E_t, E_\tau; r)\ dr\ d\tau\ dt.
\end{equation}
Since $\widetilde{\delta}(u) \geq 0$ and the integrand in the other term is non-negative, proving a quantitative \pz inequality reduces to estimating the triple integral over $t$, $\tau$ and $r$ from below. Now, a function $u$ is a translate of $\pm u^*$ precisely when all its level sets $E_t$ are balls lying in a single copy with a common center. Accordingly, we select suitable ranges of $t$, $\tau$ and $r$, whose contributions quantify how close the level sets $E_t$ are to satisfying these two complementary geometric properties:
\begin{itemize}
    \item \textbf{Most level sets are nearly balls.} For most levels $t$, $E_t$ is close to a single-copy ball $B_{\rho_t}^{i_t}(x_t):= B_{\rho_t}(x_t) \times \{i_t\} \subset X$, that is, one of $\{u^+ > t\}$ or $\{u^- > t\}$ is nearly a ball while the other has nearly zero measure.

    \item \textbf{The balls are nearly concentric.} For most levels, these balls $B_{\rho_t}^{i_t}(x_t)$ reside in a common copy $i_0$ and their centers $x_t$ lie close to a common point $x_0$.
\end{itemize}

In what follows, we outline how the above two properties are derived (Steps I and II) and how they are combined to establish the stability estimate (Step III).

\medskip

\textit{Step I: Most level sets are nearly balls.} We define the two-copy Fraenkel asymmetry by 
\begin{equation*}
    \mathcal{A}^X(E) := \inf_{\substack{x \in \mathbb{R}^n \\ i \in \{1, 2\}}} \frac{|E\ \Delta\ B_{\rho_E}^i(x)|}{|E|}.
\end{equation*}
In the absence of the coarea formula in the nonlocal setting, we can not follow the same route as in the local case, where the coarea formula and the quantitative isoperimetric inequality allow the \pz deficit to control the Fraenkel asymmetry. Instead, we bridge the gap from $\delta_{\rm PS}(u)$ to $\mathcal{A}^X (E_t)$ through the following three links.
\begin{itemize}
    \item The deficit identity expresses $\delta_{\rm PS}(u)$ through the pair-deficit $D^X(E_t, E_\tau; r)$ which involves two different levels $t$ and $\tau$. When $t < \tau$ are close, $E_\tau \subset E_t$ and $\abs{E_t \setminus E_\tau}$ is small, so the pair-deficit $D^X(E_t, E_\tau; r)$ is close to the self-deficit $D^X(E_t, E_t; r)$. Hence, $\delta_{\rm PS}(u)$ controls the self-deficit $D^X(E_t, E_t; r)$ of the level sets (Lemma \ref{lemma_ps_deficit_to_self_deficit}).

    \smallskip

    \item Introducing a suitable notion of nonlocal perimeter in $X$ as $P_\sigma^X(E) := P_\sigma(E^1) + P_\sigma(E^2)$, $0 < \sigma < 1$, we derive a representation (Lemma \ref{lemma_perimeter_deficit_representation}) for the perimeter deficit in $X$ as
    \[ P_\sigma^X(E) - P_\sigma(E^*) = (n+\sigma) \int_0^\infty r^{-n-\sigma-1} D^X(E, E; r) \ dr. \]
    This gives us a control of the perimeter deficit of the level sets $E_t$ in terms of the self-deficit $D^X(E_t, E_t; r)$ (Lemma \ref{lemma_self_deficit_to_perimeter_deficit}).

    \smallskip

    \item Finally, we establish a quantitative nonlocal isoperimetric inequality tailored to the space $X$ (Lemma \ref{lemma_isoperimetry_in_X}) in the spirit of \cite{figalli2015stability_nonlocal_isoperimetric}. This bounds the asymmetry in $X$ by the perimeter deficit in $X$.
\end{itemize}
Combining the above three links for the level sets of $u$, we obtain that $\cA^X (E_t)$ is controlled by the \pz deficit $\delta_{\rm PS}(u)$ on average over the levels $t$ (Lemma \ref{lemma_most_level_sets_are_nearly_balls}), reflecting that when the \pz deficit is small, most level sets $E_t$ are close to balls in $X$.

\medskip

\textit{Step II: The balls are nearly concentric.} While Step I ensures that for most levels $t$, $E_t$ is close to some ball $B_{\rho_t}^{i_t}(x_t)$ in $X$, it does not prevent the copy index $i_t$ from flipping or the center $x_t$ from drifting with $t$. Thus, to make $u$ close to a translate of $\pm u^*$, the level sets $E_t$ must be shown to be nearly concentric and to lie in a common copy. Here, the nonlocal setting differs sharply from the local one. In the local case, concentricity may fail without an additional assumption on $u^*$ (see \cite[Theorem 1.1]{brothers_ziemer1988local_polya_szego} and \cite[equation (1.3)]{cianchi2008stability_polya_szego}), and hence the stability estimate in \cite{cianchi2008stability_polya_szego} depends also on a quantitative form of Brothers-Ziemer condition, which is achieved through the quantity $M_{u^*}$ (see \cite[Section 2]{cianchi2008stability_polya_szego} for details). In contrast, the nonlocal framework does not require such an assumption (see \cite{frank_seiringer2008rigidity_nonlocal_polya_szego}) and this fact is also reflected through the deficit identity \eqref{deficit_identity_introduction}. The identity contains pairs of distinct level sets $E_t$, $E_\tau$, and even when $E_t$, $E_\tau$ are balls, the pair deficit $D^X (E_t, E_\tau; r)$ is positive unless the two balls are concentric and lie in the same copy. Step II turns this observation into a quantitative estimate through the following two-step chain.
\begin{itemize}
    \item For two balls $E$, $F$ in the same copy, the interaction $I^X$ depends only on the displacement $\xi$ between their centers, through an explicit function $J(\xi)$ (Lemma \ref{lemma_properties_in_X}~(d)). Consequently, the interaction deficit $D^X$ takes the form $J(0) - J(\xi)$. We show that $J(0) - J(\xi)$ grows at least quadratically in $|\xi|$ (Lemma \ref{lemma_concentricity_balls}), which provides a quantitative form of the near concentricity in case of two balls lying in the same copy. If they lie in different copies, they do not interact at all (Lemma \ref{lemma_properties_in_X}~(d)), so that $D^X = J(0) \geq J(0) - J(\xi)$ for any $\xi$, that is, the interaction deficit is at least as large as that for two balls in the same copy, no matter how far apart their centers are.

    \smallskip

    \item For general $E$, $F \subset X$, we first replace each set by an optimal ball for its asymmetry. As a result, the interaction $I^X$ changes by at most a multiple of $\cA^X (E) + \cA^X (F)$ (Lemma 
    \ref{lemma_properties_in_X}~(b)). Combining this with Lemma \ref{lemma_concentricity_balls}, we show that $D^X(E, F; r)$, integrated over a suitable range of radius $r$, together with the asymmetries of $E$ and $F$, controls how close the smaller set, say $F$, is to an optimal ball of $E$ shrunk to the measure of $F$, without changing its copy or center (Lemma \ref{lemma_concentricity_nearly_spherical_sets}).
\end{itemize}
Since $E_t \subset E_{\tau_0}$ whenever $t > \tau_0$, applying this with $E = E_{\tau_0}$ for a suitably chosen reference level $\tau_0$ and $F = E_t$ for $t > \tau_0$, we obtain that for most levels $t$, $E_t$ is close to a ball in $X$, which has the same copy and center as that of an optimal ball for $\cA^X(E_{\tau_0})$. In other words, for most levels, the level sets of $u$ are nearly concentric balls lying in a common copy.

\medskip

\textit{Step III: $u$ is close to a translate of $\pm u^*$.} Through the deficit identity \eqref{deficit_identity_introduction}, the \pz deficit has been translated into the framework of $X$ and Steps I and II give the required estimates on the level sets $E_t \subset X$. The quantity to be bounded by the deficit, however, is $ \min_{\pm} \inf_{x_0 \in \sr^n} \norm{u \pm u^*(\cdot + x_0)}_{L^1 (\sr^n)}$, which involves functions on $\sr^n$, and must therefore be expressed in the setting of $X$ as well. We achieve this by defining functions $\mathbf{u}$ and $\mathbf{v}_{i_0, x_0}$ on $X$, that not only mimic $u$ and $u^* (\cdot - x_0)$, but also the level sets are exactly the sets $E_t$ and $B_{\rho_t}^{i_0} (x_0)$, respectively. As a result, the triangle inequality followed by the layer cake lemma yields
\begin{equation*}
    \min_{\pm} \inf_{x_0 \in \sr^n} \norm{u \pm u^*(\cdot + x_0)}_{L^1 (\sr^n)} \leq \norm{\mathbf{u} - \mathbf{v}_{i_0, x_0}}_{L^1 (X)} \leq \int_0^\infty \abs{E_t\ \Delta\ B_{\rho_t}^{i_0} (x_0)}\ dt.
\end{equation*}
The proof of the theorem thus reduces to showing that, for suitable choices of $i_0$ and $x_0$, the level sets $E_t$ are on average close to these concentric balls -- this is precisely what Steps I and II provide. Since Step II compares a level set with an optimal ball of a larger level set, we take $i_0$, $x_0$ from an optimal ball of a fixed reference level set $E_{\tau_0}$ with $\tau_0$ small. A Chebyshev-type argument leads us to the exact choice of $\tau_0$ for which both $\cA^X (E_{\tau_0})$ and the pair deficits between $E_{\tau_0}$ and the higher levels are simultaneously controlled by $\delta_{\rm PS}(u)$; the estimates of Steps I and II then complete the proof.

\medskip

In essence, our approach differs substantially from the local one and the main novelty lies there itself -- while an adaptation of the local arguments is not possible, we introduce a framework that genuinely captures the nonlocal phenomenon. Through the deficit identity, the shape and concentricity of the level sets are controlled simultaneously, and the most challenging part, accommodating the sign-changing functions, is resolved by the two-copy space $X$. Our stability estimate is in line with the rigidity result of \cite{frank_seiringer2008rigidity_nonlocal_polya_szego}, and lifts the natural contrast between the local and nonlocal rigidity results to the context of quantitative stability.

\medskip

\textbf{Stability of Faber-Krahn inequality (Theorem \ref{theorem_stability_nonlocal_faber_krahn}).} The proofs of quantitative Faber-Krahn inequalities share a common two-step structure. First, one shows that the level sets $\{u>t\}$ of an almost minimizer $u$ of $\lambda_{s,p,q}(\Om)$ are close to balls. Second, one propagates this asymmetry information from the level sets of $u$ to the whole domain $\Om$. In the local case, the first step is achieved by using the coarea formula and the quantitative isoperimetric inequality and thereby obtaining a control over the Fraenkel asymmetry of the level sets of $u$. In the nonlocal linear case \cite{brasco2020quantitative}, the authors use Caffarelli-Silvestre extension which allows an adaptation of the local arguments. However, in the nonlocal framework and for general $1<p<\infty$, there is no coarea formula, and also no such extension is available. Here, we overcome both the challenges by directly employing the quantitative nonlocal \pz inequality (Theorem \ref{theorem_polya_szego_stability}).

More precisely, we begin with an almost optimal function $u$ for the variational problem defining $\lambda_{s,p,q}(\Om)$. The \pz deficit $\mathcal{D}_{\rm PS} (u)$ of $u$ is bounded by the Faber-Krahn deficit $\mathcal{D}_{\rm FK} (\Om)$ of $\Om$. Theorem \ref{theorem_polya_szego_stability} then shows that $u$ is close in $L^1$ to a translate $u^*(\cdot + x_0)$ and the layer-cake representation further allows us to compare the level sets $E_t = \{u>t\}$ with the balls $F_t = \{u^*(\cdot + x_0) > t\}$ of the same measure. In the second step, we obtain an upper bound of the Fraenkel asymmetry of $\Om$ in terms of the deviation of a generic level set $E_t$ of $u$ from being a ball, the height $t$ of the corresponding level set $E_t$ and the Faber-Krahn deficit of $\Om$ (Lemma \ref{lemma_fk_asymmetry_transfer} and Lemma \ref{lemma_fk_main_lemma}). Specifically, we establish a key inequality of the form
\begin{equation*}
    \mathcal{A}(\Om) \leq C(n,p,s,q) \left( \frac{\m{E_t\ \Delta\ F_t}}{\m{\Om}} + t\ \m{\Om}^{1/q} + \mathcal{D}_{\rm FK} (\Om) \right).
\end{equation*}
Finally, we choose an appropriate height $t^*$ (Lemma \ref{lemma_mean_value_fk}) such that both $\m{E_{t^*}\ \Delta\ F_{t^*}}$ and the height $t^*$ are controlled by the Faber-Krahn deficit $\mathcal{D}_{\rm FK}(\Om)$ raised to a suitable exponent. As the same argument applies for every $1 \leq q < p_s^*$, the case $q=1$ readily yields the quantitative stability of the nonlocal Saint-Venant inequality for any $1<p<\infty$ (Corollary \ref{general nonlocal Saint-Venant stability}).

\medskip

\textbf{Stability of Gidas-Ni-Nirenberg-type symmetry under domain perturbation (Theorem \ref{theorem_symmetry_stability}).} Compared to the existing results, Theorem \ref{theorem_symmetry_stability} differs in ways that are already apparent from the statements, and the proof also follows a different path; these differences shape the discussion that follows below. The existing stability results under domain perturbation measure the closeness of $\Om$ to a ball in different ways. Rosset \cite{rosset1994approximate} assumes either $\partial \Om$ lies in a thin annulus $\overline{B_R} \setminus B_{R - \varepsilon}$ with differentiable $f$ or $\Om$ is a $C^1$-perturbation of a ball and $f$ is locally Lipschitz. In \cite{dipierro2025quantitative}, the domain deficit is a sum of the isoperimetric deficit and a boundary integral measuring the deviation of the outward unit normal of $\partial \Om$ from that of a ball of equal volume, while \cite{ciraolo2025quantitative} considers the isoperimetric deficit alone. 

We instead establish a stability estimate in terms of the inradius deficit $\mathcal{D}_{\mathrm{in}} (\Om)$. This choice comes from our variational approach, passing from the $L^1$-distance between $u$ and a translate of $u^*$ to the inradius deficit through a chain of deficits. The $L^1$-distance is controlled by the \pz deficit via Theorem \ref{theorem_polya_szego_stability}. Characterizing $u$ as a local minimizer of $\mathcal{J}_\Om$ over a suitable class $\mathcal{C}(\Om)$, with level $\mathfrak{m}(\Om) = \inf_{\mathcal{C}(\Om)} \mathcal{J}_\Om$, we then bound the \pz deficit in terms of the energy deficit $\mathfrak{m}(\Om) - \mathfrak{m}(\Om^*)$ (Lemma \ref{lemma_ps_deficit_to_energy_deficit}). Since $\mathfrak{m}$ decreases under inclusion, it becomes sufficient to find some $U \subseteq \Om$ for which $\mathfrak{m}(U) - \mathfrak{m}(\Om^*)$ can be estimated appropriately in terms of the inradius deficit. As $\Om^*$ is a ball, the natural choice for $U$ is thus a ball inscribed in $\Om$ and the necessary estimate then follows from scaling alone (Lemma \ref{lemma_energy_deficit_estimate}). Therefore, the inradius deficit becomes a natural candidate to measure the closeness of $\Om$ to a ball in our framework. Notably, the condition in \cite[Theorem 1]{rosset1994approximate} implies that $\mathcal{D}_{\mathrm{in}}(\Om)$ is small; however, our setting is one-sided, without requiring any exterior ball condition. Furthermore, in general, the inradius deficit $\mathcal{D}_{\mathrm{in}}(\Om)$ and the isoperimetric deficit $\mathcal{D}_{\mathrm{iso}}(\Om; s)$ are not comparable. For instance, attaching thin protrusions of small total measure to a ball keeps $\mathcal{D}_{\mathrm{in}}(\Om)$ small while making $\mathcal{D}_{\mathrm{iso}}(\Om; s)$ arbitrarily large, and removing a small concentric ball $\overline{B_{\varepsilon}}$ from $B_1$ (say) makes $\mathcal{D}_{\mathrm{iso}}(\Om; s)$ small but $\mathcal{D}_{\mathrm{in}}(\Om)$ stays away from zero. However, for convex domains, $\mathcal{D}_{\mathrm{in}}(\Om)$ is controlled by the Fraenkel asymmetry $\mathcal{A}(\Om)$ (Lemma \ref{cap estimate}) and combined with the quantitative nonlocal isoperimetric inequality \cite{figalli2015stability_nonlocal_isoperimetric}, we obtain a stability result (Corollary \ref{corollary_symmetry_stability_convex}) in terms of the $\mathcal{D}_{\mathrm{iso}}(\Om; s)$ alone, as in \cite{ciraolo2025quantitative}.

Next, we emphasize that Theorem \ref{theorem_symmetry_stability} is established for any bounded domain with Lipschitz boundary, but the Lipschitz regularity of $\partial\Om$ is used only qualitatively and does not enter the stability estimate \eqref{equn_theorem_stability_symmetry}. The constant $C$ in Theorem \ref{theorem_symmetry_stability} depends on $n, p, s, \m \Om, M$, $M_f$, and also on $C_0, r$ in case of (A1-b). The dependence on $M$ and $M_f$ is natural and is also the case in \cite{ dipierro2025quantitative, ciraolo2025quantitative}. However, this dependence is uniform over families of solutions bounded in $\Dsp (\Om)$, by a priori $L^\infty$ estimates of \cite[Theorem 3.1]{brasco2016second} and \cite[Proposition 2.3]{iannizzotto2026doubly} via Moser iteration. In essence, the constant $C$ depends on the domain only through $\m{\Om}$.

Our assumptions on $f$ and $u$ are also weak in terms of regularity. Under (A1-a), the proof does not use the continuity of $f$, and hence Theorem \ref{theorem_symmetry_stability} applies even to \textit{discontinuous nonlinearities} for which $t \mapsto f(t)t^{1-p}$ is non-increasing. This generality of $f$ is of interest also at the qualitative level, as when $\Om$ is a ball, $\mathcal{D}_{\mathrm{in}} (\Om) =0$ and Theorem \ref{theorem_symmetry_stability} gives $u$ is radial and radially decreasing in $\Om$. To the best of our knowledge, all existing results on Gidas-Ni-Nirenberg type symmetry in the nonlocal setting require $f$ to be locally Lipschitz. As for the solutions, we only take $u \in \Dsp (\Om) \cap L^\infty (\Om)$, similar to \cite{xu2026direct}, whereas \cite{chen2018maximum} and \cite{biswas2026strong} assume $C^{1,1}_{\mathrm{loc}}$ and $C^1$-regularity respectively.

Finally, we conclude this discussion with a comment on the lower bound of the nonlinearity $f$. The local stability results \cite{dipierro2025quantitative, ciraolo2025quantitative} require a positive lower bound on $f$ and their stability constants also depend on that, whereas no such bound is needed in Theorem \ref{theorem_symmetry_stability}. This difference is rooted in the \pz inequality itself. In \cite{dipierro2025quantitative} and \cite{ciraolo2025quantitative}, the lower bound of $f$ is used to control the size of the critical set of $u$. Such a control is unavoidable both when the stability of the local \pz inequality is used directly, as in \cite{ciraolo2025quantitative}, and in arguments of a similar nature, as in \cite{dipierro2025quantitative}. However, this has no analogue in the nonlocal case, and hence no positive lower bound on $f$ is needed here. This illustrates the role of the quantitative stability of the nonlocal \pz inequality in carrying over stability to Gidas-Ni-Nirenberg-type symmetry.

\medskip

\textbf{Organization of the paper:} In Section \ref{section_preliminaries}, we collect the preliminary facts required for our subsequent analysis. Section \ref{section_two_copy_space} introduces the two-copy space and develops certain results in this framework, which are instrumental in the proof of the quantitative \pz inequality. Section \ref{section_polya_szego} is devoted to the proof of Theorem \ref{theorem_polya_szego_stability}. Next, we establish the quantitative stability of the Faber-Krahn inequality (Theorem \ref{theorem_stability_nonlocal_faber_krahn}) in Section \ref{section_faber_krahn}. Finally, in Section \ref{section_radial_symmetry}, after setting up the variational framework, we prove the stability of the Gidas-Ni-Nirenberg-type symmetry under domain perturbation (Theorem \ref{theorem_symmetry_stability}).


\section{Preliminaries}\label{section_preliminaries}

\textbf{Fractional Sobolev space.} Let $1 \leq p < \infty$ and $0 < s < 1$. We consider the fractional Sobolev space $\wsp$, defined as
\[\wsp:= \left\{ u\in L^p(\sr^n): [u]_{s,p} < \infty \right\},\]
which is a Banach space with respect to the norm
\[ \|u\|_{s,p} = \|u\|_{L^p(\sr^n)} + [u]_{s,p},\]
where the term $[u]_{s,p}$ is the Gagliardo seminorm, given by
\[[u]_{s,p} := \left( \iint_{\sr^n \times \sr^n} \frac{|u(x)-u(y)|^p}{|x-y|^{n+sp}}\dx\dy \right)^{1/p}.\]
Below, we show that the Gagliardo seminorm does not remain additive when we break a function into its positive and negative parts.
\begin{proposition}\label{proposition_positive_negative_split}
    For $u \in W^{s,p}(\Rn)$, let $u^\pm = \max\{\pm u, 0\}$. Then $[u]_{s,p}^p \geq [u^+]_{s,p}^p + [u^-]_{s,p}^p$.
\end{proposition}

\begin{proof}
    We compare $|u(x)-u(y)|^p$ with $|u^+(x) - u^+(y)|^p + |u^-(x) - u^-(y)|^p$ pointwise. If $u(x),u(y)$ are both $\geq 0$, or both $\leq 0$, the two quantities coincide. If $u(x) = a > 0 > u(y) = -b$, the first equals $(a+b)^p$ and the second equals $a^p + b^p$; for $p \geq 1$, $(a+b)^p \geq a^p + b^p$. The case $u(x)<0<u(y)$ is similar. Integrating against the kernel gives the claim.
\end{proof}

\begin{lemma}[Poincar\'e-type inequality]\label{lemma_poincare_finite_measure}
    Let $u \in W^{s,p}(\sr^n)$ such that $\m{\{u \not= 0\}} \leq 1$. Then there exists $C=C(n,p,s)>0$ such that
    \begin{equation*}
        \norm{u}_p^p \leq C\ \seminorm{u}^p.
    \end{equation*}
\end{lemma}

\begin{proof}
    Let $S:= \{u \not= 0\}$. Then by definition,
    \begin{equation*}
        \seminorm{u}^p \geq 2 \int_S |u(x)|^p \int_{\sr^n \setminus S} \frac{1}{|x-y|^{n+sp}} \dy \dx.
    \end{equation*}
    Let $R>0$ be such that $\om_n R^n = 2$. Then for a.e. $x \in S$, we have
    \begin{align*}
        \int_{\sr^n \setminus S} \frac{1}{|x-y|^{n+sp}} \dy &\geq R^{-n-sp} \m{S^c \cap B_R(x)}\\
        &\geq R^{-n-sp} \left( \m{B_R(x)} - \m{S} \right) \geq R^{-n-sp} \left( \om_n R^n - 1 \right) = R^{-n-sp}
    \end{align*}
    and hence,
    \begin{equation*}
        \seminorm{u}^p \geq 2 R^{-n-sp} \int_S |u(x)|^p \dx = C(n,p,s) \norm{u}_p^p.
    \end{equation*}
\end{proof}

\medskip

\textbf{Symmetric decreasing rearrangement.} For any $u \in \wsp$ satisfying \eqref{finite_measure_condition}, we define the distribution function $\mu: [0, +\infty) \to [0, +\infty)$ of u as
\begin{equation}
    \mu (t)= \m{\left\{ x\in \sr^n : |u(x)| > t \right\}}, \text{ for } t\geq 0, \nonumber
\end{equation}
and the \emph{symmetric decreasing rearrangement} or the \emph{Schwarz symmetrization} $u^*$ of $u$ is given by
\begin{equation*}
    u^* (x) = \sup \{ t>0 : \mu (t) > \om_n |x|^n \}, \text{ for } x\in\sr^n,
\end{equation*}
where $\om_n$ denotes the volume of the unit ball in $\sr^n$. For any $h>0$, we also define
\[ t_h:= \sup \{ t>0: \mu(t) > h \}. \]
For any measurable set $E \subset \Rn$ with $\mathcal{L}^n(E)<\infty$, let $E^*$ denote the open ball centered at the origin with $\mathcal{L}^n (E^*) = \mathcal{L}^n (E)$. We write $\rho_E$ to denote the radius of the ball $E^*$. Also note that the Schwarz symmetrization $u^*$ of $u$ admits the following representation
\begin{equation*}
    u^{*}(x) = \int_{0}^{\infty} \chi_{\{\abs{u}>t\}^{*}}(x) \dt.
\end{equation*}
We note the following elementary properties, which will be useful in Section \ref{section_polya_szego}.

\begin{proposition}\label{proposition_elementary_properties_under_normalization}
    Let $u \in \wsp$ satisfy \eqref{finite_measure_condition} and
    \[ \m{ \{ \abs{u}>0 \}} =1 \quad \text{and} \quad \seminorm{u^*} =1. \]
    Then there exists $c= c(n,p,s) > 0$ such that for every $h\in (0,1)$, the following hold:
    \begin{enumerate}[label= \textup{(\alph*)}]
        \item $\displaystyle \mu (t_h) \leq h$ and $\displaystyle 0< t_h \leq \frac{c}{h}$,

        \item $\displaystyle \int_{t_h}^\infty \mu(t) \dt \leq ch^{1/p'} $.
    \end{enumerate}
\end{proposition}

\begin{proof}
    (a) The first inequality follows from \cite[Proposition 1.11 (b)]{baernstein2019symmetrization}. Now, by Chebyshev's inequality, for any $t>0$ we get
    \begin{equation*}
        \norm{u}_1 \geq \int_{\{|u|>t\}} |u| \dx \geq t \m{\{|u|>t\}} = t \mu(t) \quad \text{or,} \quad \mu(t) \leq \frac{\norm{u}_1}{t}.
    \end{equation*}
    Thus, if $t>0$ is such that $t > \frac{\norm{u}_1}{h}$, then $t \not\in S_h= \{ t>0 : \mu(t) > h \}$. Thus, $S_h \subseteq \left( 0, \frac{\norm{u}_1}{h} \right]$. Since $t_h = \sup S_h$, we have $t_h \leq \frac{\norm{u}_1}{h}$. Applying H\"older's inequality and Lemma \ref{lemma_poincare_finite_measure}, we get the desired conclusion.
    
    \medskip

    \noindent (b) It is straightforward to note that
    \begin{equation*}
        \int_{t_h}^\infty \mu(t) \dt = \int_{\sr^n} \left( |u| - t_h \right)^+ \dx \leq \int_{\{|u| > t_h\}} |u| \dx \leq \norm{u}_p\ \mu(t_h)^{1/p'} \leq ch^{1/p'},
    \end{equation*}
    where the last inequality follows from part (a) and Lemma \ref{lemma_poincare_finite_measure}.
\end{proof}

Next, we recall the Riesz rearrangement inequality which will play a crucial role in the stability of the nonlocal \pz inequality.

\begin{lemma}[\cite{lieb2001analysis}, Theorem 3.7]\label{lemma_riesz_rearrangement}
    Let $f$, $g$, $h$ be three non-negative measurable functions on $\sr^n$. Then
    \begin{equation*}
        \iint_{\sr^n \times \sr^n} f(x)\ g(y)\ h(x-y) \dx \dy \leq \iint_{\sr^n \times \sr^n} f^*(x)\ g^*(y)\ h^*(x-y) \dx \dy.
    \end{equation*}
\end{lemma}

A special case is of our particular interest. Let $E$, $F \subset \sr^n$ be two measurable sets and $r>0$ be any real number. We consider the Riesz-Sobolev functional
\begin{equation*}
    I(E, F; r) = \iint_{\sr^n \times \sr^n} \chi_E (x)\ \chi_F (y)\ \chi_{B_r} (x-y) \dx \dy.
\end{equation*}
Then, Lemma \ref{lemma_riesz_rearrangement} gives that $I(E, F; r) \leq I(E^*, F^*; r)$.

\medskip

The following proposition is standard and we omit the proof.

\begin{proposition}\label{proposition_equimeasurability}
    Let $u \geq 0$ be a measurable function satisfying \eqref{finite_measure_condition} and let $g: [0, \infty) \to \sr$ be a Borel function. If $g(u) \in L^1 (\sr^n)$, then $g(u^*) \in L^1 (\sr^n)$ and
    \[ \int_{\sr^n} g(u) \dx = \int_{\sr^n} g(u^*) \dx. \]
\end{proposition}

\medskip

\textbf{Layer cake representation.} We will use the following form of the layer cake representation.

\begin{lemma}\label{lemma_layer_cake}
    Let $(Y, \Sigma, \nu)$ be a measure space and $f$, $g \in L^1 (Y)$ be non-negative measurable functions on $Y$. Then
    \begin{equation*}
        \norm{ f - g}_{L^1(Y)} = \int_0^{\infty} \nu \left( \{ f>t \}\ \Delta\ \{ g>t \} \right) \dt.
    \end{equation*}
\end{lemma}

\begin{proof}
    Since $f$ and $g$ are both non-negative, we have
    \begin{align*}
        \norm{ f - g}_{L^1(Y)} &= \int_Y \abs{f (y) -g (y)}\ \nu(dy)\\
        &= \int_Y \left( \int_0^\infty \abs{\chi_{\{f>t\}} (y) - \chi_{\{g>t\}} (y) } \dt \right)\ \nu(dy)\\
        &= \int_0^\infty \left( \int_Y \abs{\chi_{\{f>t\}} (y) - \chi_{\{g>t\}} (y) } \nu(dy) \right) \dt,\ \text{by Tonelli's theorem}\\
        &= \int_0^\infty \left( \int_Y \chi_{ \{f>t\}\ \Delta\ \{g>t\} } (y)\ \nu(dy) \right) \dt\\
        &= \int_0^\infty \nu \left( \{ f>t \}\ \Delta\ \{ g>t \} \right) \dt.
    \end{align*}
    This completes the proof.
\end{proof}

We shall also make use of the following two representation formulas.

\begin{lemma}\label{lemma_representation}
    \begin{enumerate}[label=\textup{(\alph*)}]
        \item Let $p>1$ and $\Phi(a,b) := a^p + b^p - |a-b|^p$, for $a, b \geq 0$. Then $0 \leq \Phi(a,b) \leq a^p + b^p$ and
        \begin{equation*}
        \Phi(a,b) = p(p-1) \int_0^\infty \int_0^\infty |t-\tau|^{p-2}\ \chi_{\{a>t\}}\ \chi_{\{b>\tau\}}\ d\tau \dt.
        \end{equation*}

        \item For $\sigma >0$ and $\varepsilon>0$, set $K^\sigma_\varepsilon (z) := \min{ \{ |z|^{-n - \sigma},\ \varepsilon^{-n - \sigma} \} }$. Then
        \begin{equation*}
        K^\sigma_\varepsilon (z) = (n + \sigma) \int_\varepsilon^\infty r^{-n - \sigma - 1}\ \chi_{B_r} (z)\ dr \in L^1(\sr^n),
        \end{equation*}
        and $K^\sigma_\varepsilon \uparrow |z|^{-n - \sigma}$ pointwise as $\varepsilon \to 0+$.
    \end{enumerate}
\end{lemma}

\begin{proof}
    (a) Since $a,b \geq 0$, we have
    \[ \abs{a-b}^{p} \leq \left(\max{ \{a,b \}}\right)^p \leq a^p + b^p. \]
    Thus, $0 \leq \Phi(a,b) \leq a^p + b^p$. Now, let $g(t, \tau) := \abs{t - \tau}^p$. Since $p>1$, we have
    \[ \pa_{\tau} g = - p \abs{t - \tau}^{p-1} \sgn{(t-\tau)},\]
    which is absolutely continuous in $t$. Hence, $\pa_t \pa_{\tau} g$ exists a.e. and is given by
    \[ \pa_t \pa_{\tau} g = - p(p-1) \abs{t-\tau}^{p-2} \in L^1_{\mathrm{loc}}. \]
    Consequently,
    \begin{align*}
        &p(p-1) \int_0^\infty \int_0^\infty |t-\tau|^{p-2}\ \chi_{\{a>t\}}\ \chi_{\{b>\tau\}}\ d\tau \dt \\
        =\ &p(p-1) \int_0^a \int_0^b \abs{t - \tau}^{p-2}\ d\tau \dt = - \left[ g(a,b) - g(a,0) - g(0,b) + g(0,0) \right] = \Phi(a,b).
    \end{align*}

    \medskip

    \noindent (b) It is straightforward to check that $K^\sigma_\varepsilon \in L^1 (\sr^n)$ and $K^\sigma_\varepsilon \uparrow |z|^{-n - \sigma}$ pointwise as $\varepsilon \to 0+$. Also, since $\chi_{B_r} (z) = 1$ only when $|z| < r$, we have
    \begin{equation*}
        (n + \sigma) \int_\varepsilon^\infty r^{-n - \sigma - 1}\ \chi_{B_r} (z)\ dr = (n + \sigma) \int_{ \max{ \{\varepsilon,\ |z| \} } }^\infty r^{-n - \sigma -1}\ dr = \max{ \{\varepsilon,\ |z|\} }^{-n -\sigma} = K^\sigma_\varepsilon (z).
    \end{equation*}
    This completes the proof.
\end{proof}

\medskip

\textbf{Perimeter of a set and Fraenkel asymmetry.}

\begin{definition}[\cite{caffarelli2009nonlocal}]\label{s-fractional perimeter}
    Let $E \subset \mathbb{R}^n$ be a Lebesgue measurable set and $0 < s < 1$. The $s$-fractional perimeter (or nonlocal perimeter) of $E$ in $\mathbb{R}^n$ is defined by 
    \begin{equation*}
        P_s(E) := \int_E \int_{E^c} \frac{dx \dy}{|x - y|^{n+s}},
    \end{equation*}
    where $E^c = \mathbb{R}^n \setminus E$ is the complement of $E$.
\end{definition}

The following results are standard, and we state them without proof.

\begin{lemma}\label{lem:coarea}
    Let $w\ge0$ be measurable and $0<s<1$.
    \begin{enumerate}[label=\textup{(\alph*)}]
        \item \textup{(Coarea formula)} $[u]_{s, 1} = 2 \int_0^\infty P_s \left( \{u>t \} \right) \dt$.
        
        \item For $E \subset \sr^n$ measurable, $P_s (E) = \int_{\R^n} \m{E \setminus (E + z)} |z|^{-n-s}\dz$. In particular, $P_s (B_1) < \infty$, where $B_1$ is the unit ball in $\sr^n$ and for any $\rho>0$, $P_s (B_\rho) = P_s (B_1) \rho^{n-s}$.
    \end{enumerate}
\end{lemma}

Next, we define the Fraenkel asymmetry of a set.

\begin{definition}\label{def:asym}
    For a measurable set $\Om \subset \sr^n$ with $0< \mathcal{L}^n (\Omega) < \infty$, the Fraenkel asymmetry of $\Om$ is defined as
    \begin{equation*}
        \mathcal{A}(\Om) := \inf_{x_0 \in \sr^n} \frac{\m{\Om\ \Delta\ (x_0 + \Om^*)}}{\m{\Om}}.
    \end{equation*}
\end{definition}

It is evident that $\mathcal{A} (\Omega)$ measures, in a translation- and scale-invariant way, how far $\Omega$ is from \emph{some ball of its own volume}. Moreover, $\mathcal{A} (\Omega) \leq 2$ as $\m{\Om\ \Delta\ (x_0 + \Om^*)} \leq \m{\Om} + \m{\Om^*} = 2 \m{\Om}$. We also note that the infimum in the definition of $\mathcal{A}(\Om)$ is attained, following a standard compactness argument. Finally, we conclude this section by recalling the sharp quantitative isoperimetric inequality in the nonlocal case.

\begin{theorem}[Figalli-Fusco-Maggi-Millot-Morini \cite{figalli2015stability_nonlocal_isoperimetric}]\label{theorem_nonlocal_isoperimetric}
    Let $n \geq 2$ and $0< s < 1$. There exists $C(n,s)>0$ such that for every measurable set $E \subset \R^n$ with $0< \m{E} <\infty$,
    \begin{equation*}
        \cA(E)^2\le C\left(\frac{P_s(E)}{P_s(E^*)}-1\right).
    \end{equation*}
\end{theorem}


\section{The Two-copy Space}\label{section_two_copy_space}

We define the following measure space 
\[X:= \sr^n \times \{1,2\},\]
equipped with the measure given by the product of Lebesgue measure on $\sr^n$ and counting measure on $\{1,2\}$. In this space, we identify any measurable set $E \subset X$ with the pair $\left( E^1, E^2 \right)$, where $E^1$ and $E^2$ are measurable subsets of $\sr^n$ such that
\[ E= \left( E^1 \times \{1\} \right) \cup \left( E^2 \times \{2\} \right). \]
Thus, the measure of $E$ is given by
\[ \abs{E} = \m{E^1} + \m{E^2}. \]
We now define some useful objects with respect to this space $X$.
\begin{itemize}
    \item For any $x\in \sr^n$ and $r > 0$, we define $B_r^i(x):= B_r(x) \times \{i\}$, for $i=1,2$.

    \item For any $E \subset X$ with $\abs{E}< \infty$, we write $E^* \subset \sr^n$ to denote an open ball around origin with $\m{E^*} = \abs{E}$.

    \item For any $E \subset X$ with $0 < \abs{E}< \infty$, let $\rho_E > 0$ be such that $\om_n \rho_E^n = |E|$ and we define
    \[ \mathcal{A}^X(E) := \inf_{\substack{x \in \sr^n \\ i \in \{1,2 \}}} \frac{\abs{E\ \Delta\ B_{\rho_E}^i(x)}}{\abs{E}}. \]

    \item For any $0<\sigma<1$ and $E = \left( E^1, E^2 \right) \subset X$ measurable, we write
    \[ P_\sigma^X(E):= P_\sigma \left(E^1 \right) + P_\sigma \left(E^2 \right), \text{ provided } P_\sigma \left(E^1 \right), P_\sigma \left(E^2 \right) < \infty. \]

    \item For any two measurable sets $E$, $F \subset X$ with $\abs{E},\ \abs{F} < \infty$ and for any $r>0$, let
    \begin{align*}
        I^X(E, F; r) &:= I \left( E^1, F^1; r \right) + I \left( E^2, F^2; r \right),\\
        D^X(E, F; r) &:= I \left( E^*, F^*; r \right) - I^X \left( E, F; r \right).
    \end{align*}

    \item For $u \in \wsp$ satisfying \eqref{finite_measure_condition} and for any $t \geq 0$, we set
    \[ E_t = E_t(u) := \left( \{u^+ > t\}, \{ u^- >t \} \right) \subset X. \]
    Then
    \[ \abs{E_t} = \m{\{u^+ > t\}} + \m{\{u^- > t\}} = \m{ \{|u| > t\}} = \mu (t) < \infty. \]
    Further, let $\rho_t \geq 0$ denote the radius of the ball $E_t^*$, that is,
    \[ E_t^* = \{ u^* > t\} = B_{\rho_t} (0) \subset \sr^n, \text{ where } \om_n \rho_t^n = \abs{E_t} = \mu (t). \]
\end{itemize}

\begin{remark}
    Note that for any $E \subset X$, the set $E^*$ denotes a ball in $\sr^n$ with the total measure of $E$ and center at origin. On the other hand, $B_r^i (x) \subset X$ lies only in one copy ($i$-th copy). As a result, the quantity $\mathcal{A}^X (E_t)$ becomes small only if $\{u^+ > t\}$ or $\{u^- > t\}$ is nearly a ball and the other has nearly zero measure.
\end{remark}

Now, we collect some properties of $I^X$, $D^X$ and $\mathcal{A}^X$, which will be useful in the subsequent analysis.

\begin{lemma}\label{lemma_properties_in_X}
    Let $E$, $F$, $E'$, $F' \subset X$ have finite measure and $r>0$. Then
    \begin{enumerate}[label=\textup{(\alph*)}]
        \item $D^X (E,F; r) \geq 0$,

        \item $\abs{ I^X (E,F; r) - I^X (E',F'; r) } \leq \abs{E\ \Delta\ E'} \abs{F} + \abs{F\ \Delta\ F'} \abs{E'} $,

        \item if $F \subset E$ componentwise, then $D^X (E,F; r) \geq D^X (E,E; r) - \left( \abs{E} - \abs{F} \right) \m{B_r} $,

        \item for any $x,y \in \sr^n$; $a, b, r>0$ and $i,j \in \{1,2\}$
        \begin{equation}\label{equn_I^X_and_J}
            I^X \left( B_a^i (x), B_b^j (y); r \right) = \begin{cases}
            J_{a,b,r}(y-x), \text{ if } i=j\\
            0, \text{ if } i \not= j
        \end{cases}
        \end{equation}
        where $\displaystyle J_{a,b,r}(\xi) = \int_{B_b(\xi)} \m{B_a(0) \cap B_r (z)}\ dz $.

        \item the infimum in the definition of $\mathcal{A}^X (E)$ is attained.
    \end{enumerate}
\end{lemma}

\begin{proof}
    Let $E = \left( E^1, E^2 \right)$, $F = \left( F^1, F^2 \right) \subset X$ with $\abs{E}$, $\abs{F} < \infty$ and $r>0$.

    \medskip

    \noindent (a) To prove $D^X (E,F; r)$ is non-negative, we first define the following truncations: for any $M>0$, let $B_M = B_M (0) \subset \sr^n$ and define
    \[ E_M^i := E^i \cap B_M \quad \text{and} \quad F_M^i := F^i \cap B_M, \quad \text{for } i=1,2. \]
    Next, we place the two truncated components of $E$ (and also of $F$) side by side in one copy of $\sr^n$ at a distance $r$ at least. In particular, we define $\tilde{E}_M$ and $\tilde{F}_M \subset \sr^n$ as
    \[ \tilde{E}_M := E_M^1 \cup \left( E_M^2 + (2M+r)e_1 \right) \quad \text{and} \quad \tilde{F}_M := F_M^1 \cup \left( F_M^2 + (2M+r)e_1 \right), \]
    where $e_1 = (1,0, \dots, 0)$. Note that as the two balls $B_M$ and $B_M + (2M+r)e_1$ are disjoint, we thus have
    \[ \m{\tilde{E}_M} = \m{E_M^1} + \m{E_M^2} \quad \text{and} \quad \m{\tilde{F}_M} = \m{F_M^1} + \m{F_M^2}. \]
    Moreover, we have
    \begin{align*}
        I \left( \tilde{E}_M, \tilde{F}_M; r \right) =\ &\iint_{\sr^n \times \sr^n} \chi_{\tilde{E}_M} (x)\ \chi_{\tilde{F}_M} (y)\ \chi_{B_r} (x-y) \dx \dy \nonumber \\[1em]
        =\ &\mathcal{L}^{2n} \left( { \left\{ (x,y) \in \tilde{E}_M \times \tilde{F}_M : \abs{x-y} < r \right\} } \right) \nonumber \\[1em]
        =\ &I \left( E_M^1, F_M^1; r \right) + I \left( E_M^2 + (2M+r)e_1, F_M^2 + (2M+r)e_1; r \right) \nonumber \\
        &+ I \left( E_M^1, F_M^2 + (2M+r)e_1; r \right) + I \left( E_M^2 + (2M+r)e_1, F_M^1; r \right) \nonumber \\[1em]
        =\ &I \left( E_M^1, F_M^1; r \right) + I \left( E_M^2 + (2M+r)e_1, F_M^2 + (2M+r)e_1; r \right) \nonumber \\[1em]
        =\ &I \left( E_M^1, F_M^1; r \right) + I \left( E_M^2, F_M^2; r \right),
    \end{align*}
    where the last line follows from the observation that $I(\cdot, \cdot; r)$ is invariant under a common translation of both arguments. Applying Riesz inequality (Lemma \ref{lemma_riesz_rearrangement}), we further have
    \begin{equation}\label{equn_D^X_non-negative}
        I \left( E_M^1, F_M^1; r \right) + I \left( E_M^2, F_M^2; r \right) = I \left( \tilde{E}_M, \tilde{F}_M; r \right) \leq I \left( \tilde{E}_M^*, \tilde{F}_M^*; r \right) = I \left( B_{a_M}, B_{b_M}; r \right),
    \end{equation}
    where $\om_n a_M^n = \m{\tilde{E}_M}$ and $\om_n b_M^n = \m{\tilde{F}_M}$.

    Now, since $\chi_{E_M^i} \to \chi_{E^i}$ and $\chi_{F_M^i} \to \chi_{F^i}$ as $M \to \infty$, for $i=1,2$, by dominated convergence theorem
    \[ I \left( E_M^1, F_M^1; r \right) \to I \left( E^1, F^1; r \right) \quad \text{and} \quad I \left( E_M^2, F_M^2; r \right) \to I \left( E^2, F^2; r \right) \quad \text{as } M \to \infty. \]
    On the other hand, as $M \to \infty$,
    \[ \om_n a_M^n = \m{\tilde{E}_M} =  \m{E_M^1} + \m{E_M^2} \to \m{E^1} + \m{E^2} = \abs{E} = \m{E^*} = \om_n \rho_E^n. \]
    Similarly, $\om_n b_M^n \to \abs{F} = \m{F^*} = \om_n \rho_F^n$ as $M \to \infty$. Thus $\chi_{B_{a_M}} \to \chi_{B_{\rho_E}}$, $\chi_{B_{b_M}} \to \chi_{B_{\rho_F}}$ and hence $ I \left( B_{a_M}, B_{b_M}; r \right) \to I \left( E^*, F^*; r \right)$ as $M \to \infty$. Therefore, taking limit in \eqref{equn_D^X_non-negative} as $M \to \infty$, we obtain
    \[ I^X \left( E, F; r \right)= I \left( E^1, F^1; r \right) + I \left( E^2, F^2; r \right) \leq I \left( E^*, F^*; r \right), \]
    or equivalently, $D^X(E, F; r)= I \left( E^*, F^*; r \right) - I^X \left( E, F; r \right) \geq 0$.

    \medskip

    \noindent (b) From the definition of $I^X$ it follows that
    \begin{align}\label{equn_part_b_1}
        \abs{I^X (E, F; r) - I^X (E',F'; r)} &\leq \sum_{i=1}^2 \abs{I (E^i, F^i; r) - I (E'^{\, i}, F'^{\, i}; r)}\nonumber\\
        &\leq \sum_{i=1}^2 \left[ \abs{I (E^i, F^i; r) - I (E'^{\, i}, F^{i}; r)} + \abs{I (E'^{\, i}, F^{i}; r) - I (E'^{\, i}, F'^{\, i}; r)} \right].
    \end{align}
    Now, for $i=1,2$, we have
    \begin{align}\label{equn_part_b_2}
        \abs{I (E^i, F^i; r) - I (E'^{\, i}, F^{i}; r)} &\leq \iint_{\sr^n \times \sr^n} \abs{\chi_{E^i}(x) - \chi_{E'^{\, i}}(x)} \chi_{F^{i}}(y) \chi_{B_r}(x-y) \dx \dy \nonumber\\
        &\leq \iint_{\sr^n \times \sr^n} \chi_{(E^i\ \Delta\ E'^{\, i})} (x) \chi_{F^{i}}(y) \dx \dy \nonumber\\
        &= \m{E^i\ \Delta\ E'^{\, i}} \m{F^i}.
    \end{align}
    Similarly, we have
    \begin{equation}\label{equn_part_b_3}
        \abs{I (E'^{\, i}, F^{i}; r) - I (E'^{\, i}, F'^{\, i}; r)} \leq \m{F^i\ \Delta\ F'^{\, i}} \m{E'^{\, i}},\ i=1,2.
    \end{equation}
    Consequently, from \eqref{equn_part_b_1}, \eqref{equn_part_b_2}, \eqref{equn_part_b_3} and using the facts $\m{F^i} \leq \abs{F}$ and $\m{E'^{\, i}} \leq \abs{E'}$, we obtain
    \begin{align*}
        \abs{I^X (E, F; r) - I^X (E',F'; r)} &\leq \sum_{i=1}^2 \left[ \m{E^i\ \Delta\ E'^{\, i}} \m{F^i} + \m{F^i\ \Delta\ F'^{\, i}} \m{E'^{\, i}} \right]\\
        &\leq \abs{F} \sum_{i=1}^2 \m{E^i\ \Delta\ E'^{\, i}} + \abs{E'} \sum_{i=1}^2 \m{F^i\ \Delta\ F'^{\, i}}\\
        &= \abs{E\ \Delta\ E'} \abs{F} + \abs{F\ \Delta\ F'} \abs{E'}. 
    \end{align*}

    \medskip

    \noindent (c) By definition of $D^X$, we have
    \begin{equation}\label{equn_part_c_1}
        D^X (E, F; r) - D^X (E, E; r) = I \left(E^*, F^*; r \right) - I \left(E^*, E^*; r \right) + I^X \left( E, E; r \right) - I^X \left( E, F; r \right).
    \end{equation}
    Now, since $F \subset E$ componentwise, we get
    \begin{align}\label{equn_part_c_2}
        I^X \left( E, E; r \right) - I^X \left( E, F; r \right) &= \sum_{i=1}^2 \left[ I \left( E^i, E^i; r \right) - I \left( E^i, F^i; r \right) \right] \nonumber \\
        &= \sum_{i=1}^2 \iint_{\sr^n \times \sr^n} \chi_{E^i}(x) \left( \chi_{E^i}(y) - \chi_{F^i}(y) \right) \chi_{B_r}(x-y) \dx \dy \nonumber \\
        &= \sum_{i=1}^2 \iint_{\sr^n \times \sr^n} \chi_{E^i}(x) \chi_{E^i \setminus F^i}(y) \chi_{B_r}(x-y) \dx \dy \geq 0.
    \end{align}
    Again, using $F^* \subset E^*$, we have
    \begin{align}\label{equn_part_c_3}
        I \left(E^*, E^*; r \right) - I \left(E^*, F^*; r \right) &= \iint_{\sr^n \times \sr^n} \chi_{E^*} (x) \left( \chi_{E^*} (y) - \chi_{F^*} (y) \right) \chi_{B_r}(x-y) \dx \dy \nonumber\\
        &= \iint_{\sr^n \times \sr^n} \chi_{E^*} (x) \chi_{E^* \setminus F^*} (y) \chi_{B_r}(x-y) \dx \dy \nonumber\\
        &\leq \iint_{\sr^n \times \sr^n} \chi_{E^* \setminus F^*} (y) \chi_{B_r}(x-y) \dx \dy \nonumber\\
        &= \m{E^* \setminus F^*} \m{B_r} = \left( \abs{E} - \abs{F} \right) \m{B_r}.
    \end{align}
    Combining \eqref{equn_part_c_1}, \eqref{equn_part_c_2} and \eqref{equn_part_c_3}, we obtain
    \[ D^X (E,F; r) \geq D^X (E,E; r) - \left( \abs{E} - \abs{F} \right) \m{B_r}. \]

    \medskip

    \noindent (d) Clearly, if $i \not= j$, $I^X \left( B_a^i (x), B_b^j (y); r \right) =0$ follows directly from the definition. Now, when $i=j$, a simple change of variable gives
    \begin{align*}
        I^X \left( B_a^i (x), B_b^j (y); r \right) &= I \left( B_a (x), B_b (y); r \right) = \int_{B_b(y)} \int_{B_a(x)} \chi_{B_r} (w-z)\ dw\ dz\\
        &= \int_{B_b(y-x)} \int_{B_a(0)} \chi_{B_r} (w-z)\ dw\ dz\\
        &= \int_{B_b(y-x)} \m{B_a(0) \cap B_r(z)}\ dz = J_{a,b,r} (y-x).
    \end{align*}

    \medskip

    \noindent (e) By definition, for any $x\in\sr^n$, we have for $i=1,2$
    \begin{align*}
        \abs{E\ \Delta\ B_{\rho_E}^i(x)} &= \m{E^i\ \Delta\ B_{\rho_E}(x)} + \m{E^{3-i}\ \Delta\ \emptyset}\\
        &= \m{E^i} + \m{B_{\rho_E}(x)} - 2 \m{E^i \cap B_{\rho_E}(x)} + \m{E^{3-i}}\\
        &= 2 \abs{E} - 2 \m{E^i \cap B_{\rho_E}(x)}.
    \end{align*}
    Therefore,
    \[ \mathcal{A}^X(E) := \inf_{\substack{x \in \sr^n \\ i \in \{1,2 \}}} \frac{\abs{E\ \Delta\ B_{\rho_E}^i(x)}}{\abs{E}} = 2 - \frac{2}{\abs{E}} \sup_{\substack{x \in \sr^n \\ i \in \{1,2 \}}} \m{E^i \cap B_{\rho_E}(x)}. \]
    If $g_i (x):= \m{E^i \cap B_{\rho_E}(x)} = \left( \chi_{E^i}\ *\ \chi_{B_{\rho_E}}\right) (x) $, $i=1,2$, then each $g_i$ is continuous on $\sr^n$ and $g_i (x) \to 0$ as $\abs{x} \to \infty$. Hence, $\sup_{x\in\sr^n} g_i (x)$ is attained. Consequently, the infimum in the definition of $\mathcal{A}^X (E)$ is also attained.
\end{proof}

The following lemma gives a representation formula for the perimeter deficit in $X$.

\begin{lemma}\label{lemma_perimeter_deficit_representation}
    Let $0 < \sigma < 1$ and $E \subset X$ be such that $0 < |E| < \infty$ and $P^X_\sigma (E) < \infty$. Then
    \[ P^X_\sigma (E) - P_\sigma (E^*) = (n + \sigma) \int_0^\infty r^{-n - \sigma -1}\ D^X (E, E; r)\ dr \geq 0. \]
\end{lemma}

\begin{proof}
    Let $E= \left( E^1, E^2 \right) \subset X$ be such that $\abs{E}$, $P_\sigma^X (E) < \infty$. Since $K^\sigma_\varepsilon \in L^1 (\sr^n)$, we thus obtain
    \begin{align*}
        \int_{E^1} \int_{{E^1}^c} K^\sigma_\varepsilon (x-y) \dy \dx &= \int_{E^1} \left( \int_{\sr^n} K^\sigma_\varepsilon (x-y) \dy - \int_{E^1} K^\sigma_\varepsilon (x-y) \dy \right) \dx\\
        &= \m{E^1} \norm{K^\sigma_\varepsilon}_{L^1(\sr^n)} - \iint_{\sr^n \times \sr^n} \chi_{E^1} (x)\ \chi_{E^1} (y)\ K^\sigma_\varepsilon (x-y) \dy \dx.
    \end{align*}
    For the second term on the RHS, using the representation derived in Lemma \ref{lemma_representation}~(b) and applying Tonelli's theorem, as the integrand is non-negative, we get
    \begin{multline}
        \int_{E^1} \int_{{E^1}^c} K^\sigma_\varepsilon (x-y) \dy \dx = \m{E^1} \norm{K^\sigma_\varepsilon}_{L^1(\sr^n)} - (n + \sigma) \int_{\varepsilon}^\infty r^{-n - \sigma -1} I \left( E^1, E^1; r \right)\ dr.
    \end{multline}
    Similar identities hold for $E^2$ and $E^*$ as well. Now, adding the identities for $E^1$ and $E^2$ and subtracting that for $E^*$, we arrive at
    \begin{align}
        &\sum_{i=1}^2 \int_{E^i} \int_{{E^i}^c} K^\sigma_\varepsilon (x-y) \dy \dx - \int_{E^*} \int_{{E^*}^c} K^\sigma_\varepsilon (x-y) \dy \dx\nonumber\\[1em]
        =\quad &\norm{K^\sigma_\varepsilon}_{L^1(\sr^n)} \left( \m{E^1} + \m{E^2} - \m{E^*} \right)\nonumber\\
        &- (n+\sigma) \int_\varepsilon^\infty r^{-n - \sigma -1} \left( I \left( E^1, E^1; r \right) + I \left( E^2, E^2; r \right) - I \left( E^*, E^*; r \right) \right)\ dr\nonumber\\
        =\quad &(n+\sigma) \int_\varepsilon^\infty r^{-n - \sigma -1} D^X \left( E, E; r \right)\ dr.
    \end{align}
    Recalling from Lemma \ref{lemma_representation}~(b) that $K^\sigma_\varepsilon \uparrow |z|^{-n - \sigma}$ pointwise as $\varepsilon \to 0+$ and since $P_\sigma^X (E) < \infty$, by monotone convergence theorem, we obtain
    \begin{equation*}
        P^X_\sigma (E) - P_\sigma (E^*) = P_\sigma \left( E^1 \right) + P_\sigma \left( E^2 \right) - P_\sigma \left( E^* \right) = (n+\sigma) \int_0^\infty r^{-n - \sigma -1} D^X \left( E, E; r \right)\ dr \geq 0,
    \end{equation*}
    where the non-negativity follows from the non-negativity of $D^X \left( E, E; r \right)$ (Lemma \ref{lemma_properties_in_X}~(a)).
\end{proof}

Next, we establish a quantitative nonlocal isoperimetric inequality in the framework of $X$. The theorem in \cite{figalli2015stability_nonlocal_isoperimetric} concerns subsets of $\mathbb R^n$, whereas our level sets live in $X$. In this setting, there is a second way of failing to be a ball -- splitting the mass between the two copies. Accordingly, $\mathcal{A}^X (E)$ is bounded by the sum of the asymmetry of the larger component and a multiple of the fraction of mass lying in the smaller copy. Both terms are, in turn, controlled by the perimeter deficit in $X$, leading to the desired result. Although eventually we will use the result for the level sets $E_t$ of $u$, here we write the statement in a general form.

For any $E \subset X$ with $0 < \abs{E} < \infty$ and $P_\sigma^X (E) < \infty$, $\sigma \in (0,1)$, we define
\[ \mathcal{D}^X_{\mathrm{per}} (E; \sigma) := \frac{P_\sigma^X (E)}{P_\sigma (E^*)} - 1, \]
and we call it the normalized $\sigma$-perimeter deficit of $E$ in $X$.

\begin{lemma}[Quantitative isoperimetric inequality in $X$]\label{lemma_isoperimetry_in_X}
    Let $E \subset X$ with $0 < \abs{E} < \infty$ and $P_\sigma^X (E) < \infty$ for some $\sigma \in (0,1)$. Then there exists a positive constant $C= C(n,\sigma)$ such that
    \[ \mathcal{A}^X (E)^2 \leq C\ \mathcal{D}^X_{\mathrm{per}} (E; \sigma). \]
\end{lemma}

\begin{proof}
    Let $E = \left( E^1, E^2 \right) \subset X$ with $0 < \abs{E} < \infty$ and $P_\sigma^X (E) < \infty$. Without loss of generality, we assume that $\m{E^2} \leq \m{E^1}$. Set
    \[ \lambda := \frac{\m{E^2}}{\abs{E}} \in [ 0, 1/2]\]
    and since $E^1 \subset \sr^n$, let $x_0 \in \sr^n$ be such that the infimum in
    \[ \mathcal{A}(E^1) := \inf_{x \in \sr^n} \frac{\m{E^1\ \Delta\ B_{\rho_{E^1}}(x)}}{\m{E^1}}\]
    is attained for $x_0$.
    
    Now, it follows from the definition that
    \begin{align*}
        \mathcal{A}^X(E) = \inf_{\substack{x \in \sr^n \\ i \in \{1,2 \}}} \frac{\abs{E\ \Delta\ B_{\rho_E}^i(x)}}{\abs{E}} \leq \frac{\abs{E\ \Delta\ B_{\rho_E}^1(x_0)}}{\abs{E}} = \frac{\m{E^1\ \Delta\ B_{\rho_E}(x_0)} + \m{E^2}}{\abs{E}}.
    \end{align*}
    We note that
    \[\m{E^1\ \Delta\ B_{\rho_E}(x_0)} \leq \m{E^1\ \Delta\ B_{\rho_{E^1}}(x_0)} + \m{B_{\rho_E}(x_0) \setminus B_{\rho_{E^1}} (x_0)}\]
    and $\m{B_{\rho_E}(x_0) \setminus B_{\rho_{E^1}} (x_0)} = \abs{E} - \m{E^1} = \m{E^2}$. Thus, from the choice of $x_0$ and applying the quantitative isoperimetric inequality (Theorem \ref{theorem_nonlocal_isoperimetric}) for $E^1$, we further obtain
    \begin{align}\label{equn_iso_in_X_1}
        \mathcal{A}^X(E) \leq \frac{\m{E^1\ \Delta\ B_{\rho_{E^1}}(x_0)}}{\abs{E}} + 2\lambda = \mathcal{A} (E^1) \frac{\m{E^1}}{\abs{E}} + 2\lambda \leq c(n, \sigma) \left( \frac{P_\sigma (E^1)}{P_\sigma (E^{1\, *})} - 1 \right)^{1/2} + 2\lambda.
    \end{align}
    as $\m{E^1} \leq \abs{E}$.
    
    Next, we estimate the two terms on the RHS separately. Applying Lemma \ref{lemma_perimeter_deficit_representation} to the sets $\left(E^i, \emptyset \right) \subset X$ and using scaling, we obtain
    \begin{equation}\label{equn_iso_in_X_tool_1}
        P_\sigma (E^i) \geq P_\sigma (E^{i\, *}), \text{ for } i=1,2,
    \end{equation}
    \begin{equation}\label{equn_iso_in_X_tool_2}
        \text{and } P_\sigma (E^{i\, *}) = P_\sigma (B_1) \rho_{E^i}^{n - \sigma} = P_\sigma (E^*) \left( \frac{\rho_{E^i}}{\rho_E} \right)^{n - \sigma} = P_\sigma (E^*) \left( \frac{\m{E^i}}{\abs{E}} \right)^{\frac{n - \sigma}{n}},\ i=1,2.
    \end{equation}
    Consequently, since $\lambda < 1$ and $\frac{n - \sigma}{n} <1$, we also get
    \begin{align}\label{equn_iso_in_X_tool_3}
        P_\sigma (E^{1\, *}) + P_\sigma (E^{2\, *}) = P_\sigma (E^*) \left[ \left( 1 - \lambda \right)^{\frac{n - \sigma}{n}} + \lambda^{\frac{n - \sigma}{n}} \right] \geq P_\sigma (E^*).
    \end{align}
    
    Therefore, we have
    \begin{align*}
        P_\sigma (E^1) - P_\sigma (E^{1\, *}) &= P_\sigma^X (E) - P_\sigma(E^2) - P_\sigma (E^{1\, *}) \leq P_\sigma^X (E) - P_\sigma (E^{2\, *}) - P_\sigma (E^{1\, *}), \text{ by } \eqref{equn_iso_in_X_tool_1}\nonumber\\
        &\leq P_\sigma^X (E) - P_\sigma (E^*), \text{ by } \eqref{equn_iso_in_X_tool_3}.
    \end{align*}
    Dividing both sides with $P_\sigma (E^{1\, *})$ and using \eqref{equn_iso_in_X_tool_2}, we get
    \begin{align}\label{equn_iso_in_X_2}
        \frac{P_\sigma (E^1)}{P_\sigma (E^{1\, *})} - 1 \leq \frac{P_\sigma (E^*)}{P_\sigma (E^{1\, *})} \left( \frac{P_\sigma^X (E) }{P_\sigma (E^*)} -1 \right) = \left( \frac{\abs{E}}{\m{E^1}} \right)^{\frac{n-\sigma}{n}} \mathcal{D}^X_{\mathrm{per}} (E; \sigma) \leq 2\ \mathcal{D}^X_{\mathrm{per}} (E; \sigma),
    \end{align}
    where we have used $\m{E^2} \leq \m{E^1}$ and $\frac{n-\sigma}{n} <1$ for the last inequality.

    For the second term on the RHS of \eqref{equn_iso_in_X_1}, we proceed as follows:
    \begin{align}\label{equn_iso_in_X_3}
        \mathcal{D}^X_{\mathrm{per}} (E; \sigma) &= \frac{P_\sigma (E^1) + P_\sigma (E^2)}{P_\sigma (E^*)} - 1 \geq \frac{P_\sigma (E^{1\, *}) + P_\sigma (E^{2\, *})}{P_\sigma (E^*)} - 1, \text{ by } \eqref{equn_iso_in_X_tool_1}\nonumber\\
        &\geq (1 - \lambda)^{\frac{n-\sigma}{n}} + \lambda^{\frac{n-\sigma}{n}} -1, \text{ by } \eqref{equn_iso_in_X_tool_2}\nonumber\\
        &\geq \lambda^{\frac{n-\sigma}{n}} - \lambda, \text{ using } (1 - \lambda)^{\frac{n-\sigma}{n}} \geq 1 - \lambda\nonumber\\
        &= \lambda^{\frac{n-\sigma}{n}} \left( 1 - \lambda^{\frac{\sigma}{n}} \right) \geq \left( 1 - 2^{-\sigma/n} \right) \lambda, \text{ as } \lambda \leq \frac{1}{2}.
    \end{align}

    Combining \eqref{equn_iso_in_X_1}, \eqref{equn_iso_in_X_2} and \eqref{equn_iso_in_X_3}, we arrive at
    \begin{equation*}
        \mathcal{A}^X (E) \leq c(n, \sigma) \left[ \mathcal{D}^X_{\mathrm{per}} (E; \sigma)^{1/2} + \mathcal{D}^X_{\mathrm{per}} (E; \sigma) \right] \leq c(n,\sigma) \mathcal{D}^X_{\mathrm{per}} (E; \sigma)^{1/2}
    \end{equation*}
    whenever $\mathcal{D}^X_{\mathrm{per}} (E; \sigma) < 1$. On the other hand, if $\mathcal{D}^X_{\mathrm{per}} (E; \sigma) \geq 1$, then we trivially have
    \[ \mathcal{A}^X (E) \leq 2 \leq 2\ \mathcal{D}^X_{\mathrm{per}} (E; \sigma)^{1/2}. \]
    Thus, in either case, we obtain a positive constant $C= C(n, \sigma)$ such that $\mathcal{A}^X (E)^2 \leq C\ \mathcal{D}^X_{\mathrm{per}} (E; \sigma)$ and this completes the proof.
\end{proof}

Now, we proceed to the deficit identity.

\begin{lemma}[Deficit identity]\label{lemma_deficit_identity}
    Let $p>1$ and $u \in \wsp$ satisfy \eqref{finite_measure_condition}. Then 
    \begin{enumerate}[label=\textup{(\alph*)}]
        \item the \pz deficit $\delta_{\mathrm{PS}} (u)$ can be expressed as
        \begin{equation}\label{equn_deficit_identity}
            \delta_{\mathrm{PS}} (u) = \widetilde{\delta} (u) + c_{n,p,s} \int_0^\infty \int_0^\infty \abs{t - \tau}^{p-2} \int_0^\infty r^{-n -sp -1} D^X \left( E_t, E_\tau; r \right)\ dr \dt\ d\tau,
        \end{equation}
        where $\widetilde{\delta} (u) := \seminorm{u}^p - \seminorm{u^+}^p - \seminorm{u^-}^p \geq 0$ and $c_{n,p,s}= p(p-1)(n+sp)$,

        \item for any measurable $\mathcal{R} \subset (0, \infty)^2$ and $\mathcal{I} = \mathcal{I}(t, \tau) \subset (0, \infty)$, we have
        \begin{equation}\label{equn_deficit_inequality}
            \delta_{\mathrm{PS}} (u) \geq c_{n,p,s} \iint_{\mathcal{R}} \abs{t - \tau}^{p-2} \int_{\mathcal{I}} r^{-n -sp -1} D^X \left( E_t, E_\tau; r \right)\ dr \dt\ d\tau.
        \end{equation}
    \end{enumerate}
\end{lemma}

\begin{proof}
    (a) Clearly, for any $u \in \wsp$ satisfying \eqref{finite_measure_condition}, the \pz deficit $\delta_{\mathrm{PS}} (u)$ can be rewritten as
    \[ \delta_{\mathrm{PS}} (u) = \widetilde{\delta} (u) + \left( \seminorm{u^+}^p + \seminorm{u^-}^p - \seminorm{u^*}^p \right)  \]
    and by Proposition \ref{proposition_positive_negative_split}, $\widetilde{\delta} (u) = \seminorm{u}^p - \seminorm{u^+}^p - \seminorm{u^-}^p \geq 0$. Thus, to prove the deficit identity, we only need to show that
    \begin{equation}\label{equn_deficit_identity_representation}
        \seminorm{u^+}^p + \seminorm{u^-}^p - \seminorm{u^*}^p = c_{n,p,s} \int_0^\infty \int_0^\infty \abs{t - \tau}^{p-2} \int_0^\infty r^{-n -sp -1} D^X \left( E_t, E_\tau; r \right)\ dr \dt\ d\tau,
    \end{equation}
    where $E_t = \left( \{u^+ > t\}, \{ u^- >t \} \right) \subset X$ and $c_{n,p,s}= p(p-1)(n+sp)$.

    Define $\displaystyle \mathcal{E}_\varepsilon (w):= \iint_{\sr^n \times \sr^n} \abs{w(x) - w(y)}^p K_\varepsilon^{sp} (x-y) \dx \dy $, $w \in \wsp$, $w \geq 0$. Then by Lemma \ref{lemma_representation}~(a), (b) and Tonelli's theorem, we get
    \begin{align}\label{equn_deficit_identity_int_1}
        \mathcal{E}_\varepsilon (w) =\ &2 \norm{K_\varepsilon^{sp}}_{L^1 (\sr^n)} \norm{w}^p_{L^p (\sr^n)} - \iint_{\sr^n \times \sr^n} \Phi \left( w(x), w(y) \right) K_\varepsilon^{sp} (x-y) \dx \dy\nonumber\\[1em]
        =\ &2 \norm{K_\varepsilon^{sp}}_{L^1 (\sr^n)} \norm{w}^p_{L^p (\sr^n)}\nonumber\\
        &- c_{n,p,s} \int_0^\infty \int_0^\infty \abs{t - \tau}^{p-2} \int_\varepsilon^\infty r^{-n -sp -1} I \left( \{w>t\}, \{w>\tau\}; r \right)\ dr \dt\ d\tau.
    \end{align}
    Applying the above identity \eqref{equn_deficit_identity_int_1} for $u^+$, $u^-$ and $u^*$ and noting that $\norm{u^+}^p_{L^p (\sr^n)} + \norm{u^-}^p_{L^p (\sr^n)}$ $= \norm{u^*}^p_{L^p (\sr^n)}$ and
    \[ I \left( \{u^+>t\}, \{u^+>\tau\}; r \right) + I \left( \{u^->t\}, \{u^->\tau\}; r \right) = I^X \left( E_t, E_\tau; r \right), \]
    we obtain
    \begin{align}\label{equn_deficit_identity_int_2}
        &\mathcal{E}_\varepsilon (u^+) + \mathcal{E}_\varepsilon (u^-) - \mathcal{E}_\varepsilon (u^*)\nonumber\\
        =\ &c_{n,p,s} \int_0^\infty \int_0^\infty \abs{t - \tau}^{p-2} \int_\varepsilon^\infty r^{-n -sp -1} \left[ I \left( \{u^*>t\}, \{u^*>\tau\}; r \right) - I^X \left( E_t, E_\tau; r \right) \right]\ dr \dt\ d\tau\nonumber\\
        =\ &c_{n,p,s} \int_0^\infty \int_0^\infty \abs{t - \tau}^{p-2} \int_\varepsilon^\infty r^{-n -sp -1} \left[ I \left( E_t^*, E_\tau^*; r \right) - I^X \left( E_t, E_\tau; r \right) \right]\ dr \dt\ d\tau\nonumber\\
        =\ &c_{n,p,s} \int_0^\infty \int_0^\infty \abs{t - \tau}^{p-2} \int_\varepsilon^\infty r^{-n -sp -1} D^X \left( E_t, E_\tau; r \right)\ dr \dt\ d\tau.
    \end{align}
    Since $u \in \wsp$ and hence $u^* \in \wsp$ \cite[Theorem 9.2]{lieb1989nonlocal_plya_szego} as well, by monotone convergence theorem, taking limit in \eqref{equn_deficit_identity_int_2} as $\varepsilon \to 0+$, we obtain \eqref{equn_deficit_identity_representation} and this completes the proof.

    \medskip
        
    \noindent (b) Since the integrand in \eqref{equn_deficit_identity_representation} is non-negative (by Lemma \ref{lemma_properties_in_X}~(a)), the assertion in (b) follows immediately from the representation of $\delta_{\mathrm{PS}} (u)$ in part (a).
\end{proof}


\section{Stability of Nonlocal P\'olya-Szeg\"o Inequality}\label{section_polya_szego}

In this section, we establish the first main result of this article, namely Theorem \ref{theorem_polya_szego_stability}.

\subsection{Most level sets are nearly balls}\label{subsection_level_sets_are_balls}

The aim of this subsection is to show, using the deficit identity (Lemma \ref{lemma_deficit_identity}~(b)), that for most levels $t$, the level set $E_t$ is close to a ball of $X$. As outlined in Section \ref{subsection_strategy_and_novelty}, this is achieved in three steps.

\medskip

\textbf{From \pz deficit to self-deficit.} For $t < \tau$, the inclusion $E_\tau \subset E_t$ and Lemma \ref{lemma_properties_in_X}~(c) give
\[D^X(E_t, E_\tau; r) \ge D^X(E_t, E_t; r) - (\mu(t)-\mu(\tau))\omega_n r^n.\]
Inserting this into Lemma \ref{lemma_deficit_identity}~(b), the error term then dictates the choice of the regions $\mathcal{R}$ and $\mathcal{I}$ in \eqref{equn_deficit_inequality}. To prevent the weight $|t-\tau|^{p-2}$ from degenerating on the diagonal $t = \tau$ when $p > 2$, we restrict $\tau$ to $\left( t + \frac{k}{2},\ t + k \right)$ for a parameter $k \in (0,1]$. After multiplication by the weight $r^{-n -sp -1}$, the error term behaves like $r^{-sp -1}$, which is not integrable near $r = 0$. Hence, we take $r \geq \eta \rho_t$, for some $\eta \in (0,1]$. Therefore, the error then contributes at most $\frac{\om_n}{sp} \left( \mu (t) - \mu (\tau) \right) \eta^{-sp} \rho_t^{-sp}$. Since the factor $\rho_t^{-sp}$ is large when $\mu (t)$ is small, we discard the levels $t$ for which $E_t$ has small measure. Integrating over these ranges of $t$, $\tau$ and $r$, together with the deficit identity, we obtain a control over the self-deficits in terms of the \pz deficit of $u$.

To formulate the resulting estimate, for any $E \subset X$ with $0 < \abs{E} < \infty$ and $\eta \in (0,1]$, we set
\begin{equation*}
    \mathcal{D}_\eta (E) := \int_{\eta \rho_E}^\infty r^{-n -sp -1} D^X (E, E; r)\ dr.
\end{equation*}
Also, suppose that $u \in \wsp$ satisfies
\begin{equation}\label{equn_intermediate_normalization}
    \m{\{ \abs{u} > 0\}} = 1, \quad \seminorm{u^*} =1 \quad \text{and} \quad \delta_{\mathrm{PS}} (u) \leq 1.
\end{equation}
Then $\mu(t) \leq 1$ and hence $\rho_t \leq \rho_0 = \om_n^{-1/n} $ for all $t$. For $h \in (0,1)$, set $t_h := \sup{ \left\{ t>0 : \mu (t) > h \right\}}$.
Since $\mu(t)$ is non-increasing, $\mu(t) > h$ whenever $t < t_h$. Thus, we have
\begin{equation}\label{equn_estimate_for_rho_t}
    \rho_t^{-n} = \frac{\om_n}{\mu(t)} < \frac{\om_n}{h} \text{ and hence } \rho_t^{-sp} \leq \left( \frac{\om_n}{h} \right)^{sp/n}, \text{ for } t< t_h.
\end{equation}

\begin{lemma}[From \pz deficit to self-deficit]\label{lemma_ps_deficit_to_self_deficit}
    Let $u \in \wsp$ satisfy \eqref{equn_intermediate_normalization}. Then  there exists a positive constant $C = C(n, p, s)$ such that for every $h \in (0,1)$ and $k$, $\eta \in (0,1]$,
    \begin{equation*}
        \int_0^{t_h} \mathcal{D_\eta} (E_t) \dt \leq C \left[ \delta_{\mathrm{PS}} (u) k^{1-p} + \eta^{-sp} h^{-sp/n} k \right].
    \end{equation*}
\end{lemma}

\begin{proof}
    Let us take $\displaystyle\mathcal{R} = \left\{ (t,\tau): 0< t < t_h,\ t + \frac{k}{2} < \tau < t + k \right\}$ and $\displaystyle\mathcal{I} = \{ r: r \geq \eta \rho_t \}$. Then, for $(t,\tau) \in \mathcal{R}$ and $r \in \mathcal{I}$, we have
    \[ \abs{t - \tau}^{p-2} \geq 2^{-\abs{p-2}} k^{p-2}, \quad \mu(t) - \mu(\tau) \leq \mu(t) - \mu(t+k). \]
    Therefore, applying Lemma \ref{lemma_deficit_identity}~(b) with the above choice for $\mathcal{R}$ and $\mathcal{I}$ together with Lemma \ref{lemma_properties_in_X}~(c), we obtain
    \begin{align}\label{equn_to_self_deficit_1}
        &\delta_{\mathrm{PS}} (u) \nonumber \\
        \geq\ &c_{n,p,s} \iint_{\mathcal{R}} \abs{t - \tau}^{p-2} \int_{\mathcal{I}} r^{-n -sp -1} D^X \left( E_t, E_\tau; r \right)\ dr \dt\ d\tau \nonumber \\
        \geq\ &c_{n,p,s} 2^{-\abs{p-2}} k^{p-2} \int_0^{t_h} \int_{\eta \rho_t}^\infty r^{-n -sp -1} \int_{t + \frac{k}{2}}^{t+k} D^X \left( E_t, E_\tau; r \right)\ d\tau\ dr \dt\nonumber\\
        \geq\ &c_{n,p,s} 2^{-\abs{p-2}} k^{p-2} \int_0^{t_h} \int_{\eta \rho_t}^\infty r^{-n -sp -1} \int_{t + \frac{k}{2}}^{t+k} \left[ D^X \left(E_t, E_t; r \right) - \left( \mu (t) - \mu (t+k) \right) \om_n r^n \right]\ d\tau\ dr \dt \nonumber \\
        =\ &c_{n,p,s} 2^{-\abs{p-2} - 1} k^{p-1} \int_0^{t_h} \int_{\eta \rho_t}^\infty r^{-n -sp -1} \left[ D^X \left(E_t, E_t; r \right) - \left( \mu (t) - \mu (t+k) \right) \om_n r^n \right]\ dr \dt \nonumber \\
        =\ &c_{n,p,s} 2^{-\abs{p-2} - 1} k^{p-1} \int_0^{t_h} \left[ \mathcal{D}_\eta (E_t) - \om_n \left( \mu (t) - \mu (t+k) \right) \int_{\eta \rho_t}^\infty r^{-sp -1}\ dr \right] \dt \nonumber \\
        =\ & c_{n,p,s} 2^{-\abs{p-2} - 1} k^{p-1} \int_0^{t_h} \left[ \mathcal{D}_\eta (E_t) - \frac{\om_n}{sp} \eta^{-sp} \rho_t^{-sp} \left( \mu (t) - \mu (t+k) \right) \right] \dt.
    \end{align}
    Now,
    \[ \int_0^{t_h} \left( \mu (t) - \mu (t+k) \right) \dt = \int_0^{t_h} \mu (t) \dt - \int_k^{t_h + k} \mu (t) \dt \leq \int_0^k \mu(t) \dt \leq k, \text{ as } \mu(t) \leq 1. \]
    Therefore, rearranging the terms in \eqref{equn_to_self_deficit_1} and using \eqref{equn_estimate_for_rho_t}, it follows that
    \begin{equation*}
        \int_0^{t_h} \mathcal{D}_\eta (E_t) \dt \leq \frac{2^{\abs{p-2} + 1}}{c_{n,p,s}} k^{1-p} \delta_{\mathrm{PS}} (u) + \frac{\om_n}{sp} \eta^{-sp} \left( \frac{\om_n}{h} \right)^{sp/n} k \leq C \left( \delta_{\mathrm{PS}} (u) k^{1-p} + \eta^{-sp} h^{-sp/n} k \right),
    \end{equation*}
    where $C > 0$ depends only on $n$, $p$ and $s$.
\end{proof}

\textbf{From self-deficit to perimeter deficit.} The representation formula in Lemma \ref{lemma_perimeter_deficit_representation} expresses the $\sigma$-perimeter deficit of a set $E$ as the integral, over all $r>0$, of the self-deficit $D^X (E, E; r)$ with a weight $r^{-n - \sigma -1}$. However, Lemma \ref{lemma_ps_deficit_to_self_deficit} controls the self-deficits of $E_t$ with a weight $r^{-n - sp -1}$ and for $r \geq \eta \rho_t$. Thus, two adjustments are required:
\begin{enumerate}
    \item Since $sp \not< 1$, in general, we must choose $\sigma < \min{ \{sp, 1 \}}$. Then the weight $r^{-n -\sigma -1}$ can be decomposed as $r^{sp- \sigma} r^{-n -sp -1}$ and $sp -\sigma >0$. As $\int_0^\infty r^{sp- \sigma}\ dr$ is not finite, we break this integral in two parts -- one from $0$ to $\Lambda \rho_E$ for some $\Lambda \geq 1$ and for the other part we use the trivial bound $D^X(E, E; r) \leq \abs{E}^2$, which gives an error of order $\Lambda^{-n}$.

    \smallskip

    \item Secondly, the small radii are not controlled by Lemma \ref{lemma_ps_deficit_to_self_deficit}. For them, we use $\sigma'$-perimeter for some $0<\sigma' < 1$ and this gives an error of order $\eta^{\sigma' - \sigma}$.
\end{enumerate}
In order to balance the two errors, we choose $\Lambda^{-n} =  \eta^{\sigma' - \sigma}$, where $\sigma < \sigma'$ as $\eta \in (0,1]$. For simplicity, we further choose
\begin{equation}\label{equn_sigma_and_sigma'}
    \sigma = \frac{s}{3} \quad \text{and} \quad \sigma' = \frac{2s}{3},
\end{equation}
and these choices now meet all the requirements.

The next lemma now relates the self-deficit to the perimeter deficit in $X$ and to keep the result as general as possible, we write it for a general set $E \subset X$ instead of level sets $E_t$.

\begin{lemma}[From self-deficit to perimeter deficit]\label{lemma_self_deficit_to_perimeter_deficit}
    Let $E \subset X$ with $0 < \abs{E} < \infty$ and $P_{\sigma'}^X (E) < \infty$. Then $P_\sigma^X (E) < \infty$ and for every $\eta \in (0,1]$, there holds
    \begin{equation*}
        \mathcal{D}^X_{\mathrm{per}} (E; \sigma) \leq C \left[ \eta^{-\frac{s^2p}{3n}} \rho_E^{sp-n} \mathcal{D}_\eta (E) + \eta^{\frac{s}{3}} \left( \rho_E^{\sigma' - n} P_{\sigma'}^X (E) + 1 \right) \right],
    \end{equation*}
    where $C= C(n, s) > 0$ and $\sigma$, $\sigma'$ are as in \eqref{equn_sigma_and_sigma'}.
\end{lemma}

\begin{proof}
    Let $E= (E^1, E^2) \subset X$. Since $P_{\sigma'}^X (E) < \infty$, by definition, both $P_{\sigma'} (E^1)$ and $P_{\sigma'} (E^2)$ are also finite. Now, as $\sigma < \sigma'$, from Lemma \ref{lem:coarea}~(b), we have
    \begin{align*}
        P_\sigma (E^1) &= \int_{\sr^n} \m{E^1 \setminus \left( E^1 + z \right)} |z|^{-n - \sigma} \dz\\
        &\leq \int_{\{ |z| \leq 1\}} \m{E^1 \setminus \left( E^1 + z \right)} |z|^{-n - \sigma'} \dz + \int_{\{ |z| > 1\}} \m{E^1 \setminus \left( E^1 + z \right)} |z|^{-n - \sigma} \dz\\
        &\leq P_{\sigma'} (E^1) + \m{E^1} \int_{\{ |z| > 1\}} |z|^{-n - \sigma} \dz < \infty.
    \end{align*}
    Similarly, $P_\sigma (E^2) < \infty$ and hence $P_\sigma^X (E) < \infty$. Applying Lemma \ref{lemma_perimeter_deficit_representation}, we get
    \begin{align}\label{equn_to_perimeter_deficit_main}
        P^X_\sigma (E) - P_\sigma (E^*) &= (n + \sigma) \int_0^\infty r^{-n - \sigma -1}\ D^X (E, E; r)\ dr\nonumber\\
        &= (n + \sigma) \left( \int_0^{\eta \rho_E} + \int_{\eta \rho_E}^{\Lambda \rho_E} + \int_{\Lambda \rho_E}^\infty \right) r^{-n - \sigma -1}\ D^X (E, E; r)\ dr, \text{ where } \Lambda^{-n} =  \eta^{\sigma' - \sigma}\nonumber\\
        &= I_1 + I_2 + I_3 \text{ (say)}.
    \end{align}
    Now, we have
    \begin{align*}
        D^X (E, E; r) &= I(E^*, E^*; r) - I^X (E, E; r) = I(E^*, E^*; r) - \sum_{i=1}^2 I (E^i, E^i; r)\\
        &\leq \abs{E} \m{B_r} - \sum_{i=1}^2 \int_{B_r} \m{ E^i \cap \left( E^i +z \right)} \dz = \sum_{i=1}^2 \int_{B_r} \m{E^i \setminus \left( E^i +z \right)} \dz
    \end{align*}
    so that by Tonelli's theorem and as $\sigma' > \sigma$, we obtain
    \begin{align}\label{equn_to_perimeter_deficit_1}
        I_1 &\leq (n + \sigma) \sum_{i=1}^2 \int_0^{\eta \rho_E} r^{-n - \sigma -1} \int_{\sr^n} \m{E^i \setminus \left( E^i +z \right)} \chi_{ \{ |z| < r \} } \dz\ dr\nonumber\\
        &= (n + \sigma) \sum_{i=1}^2 \int_{\sr^n} \m{E^i \setminus \left( E^i +z \right)} \int_0^{\eta \rho_E} r^{-n - \sigma -1} \chi_{ \{ |z| < r \} }\ dr \dz\nonumber\\
        &\leq (n + \sigma) \sum_{i=1}^2 \int_{B_{\eta \rho_E}} \m{E^i \setminus \left( E^i +z \right)} \int_{|z|}^{\eta \rho_E} r^{-n - \sigma -1}\ dr \dz\nonumber\\
        &\leq \sum_{i=1}^2 \int_{B_{\eta \rho_E}} \m{E^i \setminus \left( E^i +z \right)} |z|^{-n - \sigma} \dz \leq \sum_{i=1}^2 \left( \eta \rho_E \right)^{\sigma' - \sigma} P_{\sigma'}(E^i) = \eta^{\sigma' - \sigma} \rho_E ^{\sigma' - \sigma} P^X_{\sigma'}(E).
    \end{align}
    Next, for $I_2$, using the non-negativity of $D^X (E, E; r)$, we get
    \begin{align}\label{equn_to_perimeter_deficit_2}
        I_2 &= (n + \sigma) \int_{\eta \rho_E}^{\Lambda \rho_E} r^{-n - \sigma -1}\ D^X (E, E; r)\ dr \leq (n + \sigma) \left( \Lambda \rho_E \right)^{sp - \sigma} \int_{\eta \rho_E}^{\Lambda \rho_E} r^{-n - sp -1}\ D^X (E, E; r)\ dr\nonumber\\
        &\leq (n + \sigma) \left( \Lambda \rho_E \right)^{sp - \sigma} \mathcal{D}_\eta (E) \leq (n+\sigma) \Lambda^{sp} \rho_E^{sp- \sigma} \mathcal{D}_\eta (E), \text{ as } \Lambda \geq 1.
    \end{align}
    Lastly, since $D^X (E, E; r) \leq I(E^*, E^*; r) \leq \abs{E}^2$ and $\Lambda \geq 1$, $I_3$ can be estimated as
    \begin{align}\label{equn_to_perimeter_deficit_3}
        I_3 \leq (n + \sigma) \abs{E}^2 \int_{\Lambda \rho_E}^\infty r^{-n - \sigma -1}\ dr \leq\ \om_n^2 \Lambda^{-n - \sigma} \rho_E^{n - \sigma} \leq\ \om_n^2 \Lambda^{-n} \rho_E^{n - \sigma}.
    \end{align}
    Therefore, substituting the estimates \eqref{equn_to_perimeter_deficit_1}, \eqref{equn_to_perimeter_deficit_2} and \eqref{equn_to_perimeter_deficit_3} in \eqref{equn_to_perimeter_deficit_main} and recalling that $\Lambda^{-n} =  \eta^{\sigma' - \sigma}$, we obtain
    \[ P^X_\sigma (E) - P_\sigma (E^*) \leq (n+\sigma) \eta^{- \frac{s^2 p}{3n}} \rho_E^{sp- \sigma} \mathcal{D}_\eta (E) + \eta^{\sigma' - \sigma} \left( \rho_E ^{\sigma' - \sigma} P^X_{\sigma'}(E) + \om_n^2 \rho_E^{n - \sigma} \right). \]
    Finally, dividing both sides by $P_\sigma (E^*) = P_\sigma (B_1) \rho_E^{n-\sigma}$, we get
    \[ \mathcal{D}^X_{\mathrm{per}} (E; \sigma) \leq C \left[ \eta^{-\frac{s^2p}{3n}} \rho_E^{sp-n} \mathcal{D}_\eta (E) + \eta^{\frac{s}{3}} \left( \rho_E^{\sigma' - n} P_{\sigma'}^X (E) + 1 \right) \right], \]
    where the constant $C$ depends only on $n$ and $s$. This completes the proof.
\end{proof}

\textbf{From perimeter deficit to asymmetry in $X$.} This part follows from the quantitative nonlocal isoperimetric inequality in $X$ (Lemma \ref{lemma_isoperimetry_in_X}).

\medskip

Next, we combine these three links, established in Lemmas \ref{lemma_ps_deficit_to_self_deficit}, \ref{lemma_self_deficit_to_perimeter_deficit} and \ref{lemma_isoperimetry_in_X}, and derive that for most levels ($t < t_h$, where $h \in (0,1)$), the asymmetry of $E_t$ is controlled by the \pz deficit $\delta_{\mathrm{PS}} (u)$ up to the errors introduced by the parameters $k$ and $\eta$. However, choosing these as suitable powers of $\delta_{\mathrm{PS}} (u)$ gives the following key estimate.

\begin{lemma}\label{lemma_most_level_sets_are_nearly_balls}
    Let $u \in \wsp$ satisfy \eqref{equn_intermediate_normalization}. Then there exist $C > 0$, $\alpha > 0$ and $\beta \in (0,1)$, all depending only on $n$, $p$ and $s$, such that
    \begin{equation*}
        \mathcal{A}_h := \int_0^{t_h} \mathcal{A}^X (E_t)^2 \dt \leq C h^{-\alpha} \delta_{\mathrm{PS}} (u)^{\beta}, \text{ for every } h\in (0,1).
    \end{equation*}
\end{lemma}

\begin{proof}
    We first note that since $u \in \wsp$ satisfy \eqref{equn_intermediate_normalization}, in view of the coarea formula Lemma \ref{lem:coarea}~(a) and Proposition \ref{proposition_positive_negative_split}, we have $\int_0^\infty P_{\sigma'} \left( \{ u^+ > t \} \right) \dt < \infty $. Thus, $P_{\sigma'} \left( \{ u^+ > t \} \right)$ is finite for a.e. $t$. Similarly, for a.e. $t$, $P_{\sigma'} \left( \{ u^- > t \} \right) < \infty$ and hence $P_{\sigma'}^X (E_t) < \infty $ as well. Therefore, applying Lemma \ref{lemma_isoperimetry_in_X} and \ref{lemma_self_deficit_to_perimeter_deficit} respectively for the set $E_t \subset X$, we obtain
    \begin{equation*}
        \mathcal{A}^X (E_t)^2 \leq c\ \mathcal{D}^X_{\mathrm{per}} (E_t; \sigma) \leq c \left[ \eta^{-\frac{s^2p}{3n}} \rho_t^{sp-n} \mathcal{D}_\eta (E_t) + \eta^{\frac{s}{3}} \left( \rho_t^{\sigma' - n} P_{\sigma'}^X (E_t) + 1 \right) \right],
    \end{equation*}
    where $\eta \in (0,1]$ and $c>0$ depends on $n$ and $s$. Now, recalling that $\rho_t \leq \rho_0 = \om_n^{-1/n}$ and as by \eqref{equn_estimate_for_rho_t}, we have $\rho_t^{-n} \leq \om_n h^{-1}$, for $t< t_h$, the above estimate further simplifies to
    \begin{equation}\label{equn_level_set_ball_1}
        \mathcal{A}^X (E_t)^2 \leq c \left[ \eta^{-\frac{s^2p}{3n}} h^{-1} \mathcal{D}_\eta (E_t) + \eta^{\frac{s}{3}} \left( h^{-1} P_{\sigma'}^X (E_t) + 1 \right) \right], \text{ for a.e. } t < t_h,
    \end{equation}
    and $c = c(n, p, s)$. Now, since $P_{\sigma'}^X (E_t) < \infty$, integrating \eqref{equn_level_set_ball_1} over $(0, t_h)$ and substituting $t_h \leq ch^{-1}$ (Proposition \ref{proposition_elementary_properties_under_normalization}~(a)) and the estimate from Lemma \ref{lemma_ps_deficit_to_self_deficit}, we arrive at
    \begin{align}\label{equn_to_choose_parameters}
        \mathcal{A}_h = \int_0^{t_h} \mathcal{A}^X (E_t)^2 \dt &\leq c \left[ \eta^{-\frac{s^2p}{3n}} h^{-1} \left( \delta_{\mathrm{PS}} (u) k^{1-p} + \eta^{-sp} h^{-sp/n} k \right) + \eta^{\frac{s}{3}} h^{-1} \right]\nonumber\\
        &\leq c h^{-1 - \frac{sp}{n}} \left[ \eta^{-\frac{s^2p}{3n}} \left( \delta_{\mathrm{PS}} (u) k^{1-p} + \eta^{-sp} k \right) + \eta^{\frac{s}{3}} \right], \text{ as } h \in (0,1).
    \end{align}
    Moreover, the above estimate holds for every $h \in (0,1)$, $\eta$, $k \in (0,1]$ and the constant $c$ depends only on $n$, $p$ and $s$. Finally, we thus choose these parameters $k$ and $\eta$ as suitable powers of $\delta_{\mathrm{PS}} (u)$ to complete the proof. Since $u$ satisfies \eqref{equn_intermediate_normalization}, we first choose
    \begin{equation}
        \eta^{\frac{s}{3}} = \delta_{\mathrm{PS}} (u)^\beta,
    \end{equation}
    where $\beta \in (0,1)$ is to be determined. Then $\eta \in (0,1)$ and the second term on the RHS of \eqref{equn_to_choose_parameters} now becomes $\displaystyle \eta^{-\frac{s^2p}{3n} - sp} k = k\ \delta_{\mathrm{PS}} (u)^{\beta \left(-3p - \frac{sp}{n} \right)}$. Thus, we next choose
    \begin{equation}
        k = \delta_{\mathrm{PS}} (u)^{\beta \left(1 + 3p + \frac{sp}{n} \right)} \in (0,1) \quad \text{so that} \quad \eta^{-\frac{s^2p}{3n} - sp} k = \delta_{\mathrm{PS}} (u)^\beta.
    \end{equation}
    As a result, the first term on the RHS of \eqref{equn_to_choose_parameters} reduces to
    \begin{equation*}
        \eta^{-\frac{s^2p}{3n}} k^{1-p} \delta_{\mathrm{PS}} (u) = \delta_{\mathrm{PS}} (u)^{ 1 - \beta \left( (p-1)(1 + 3p) + \frac{sp^2}{n} \right) }.
    \end{equation*}
    Consequently, we choose $\beta$ in such a way that
    \[ 1 - \beta \left( (p-1)(1 + 3p) + \frac{sp^2}{n} \right) = \beta, \text{ or equivalently, } \beta = \frac{1}{ 1 + (p-1)(1 + 3p) + \frac{sp^2}{n}}. \]
    Then, clearly, $\beta = \beta (n, p, s) \in (0,1)$ and from \eqref{equn_to_choose_parameters}, it follows that
    \[ \mathcal{A}_h \leq C h^{-\alpha} \delta_{\mathrm{PS}} (u)^\beta, \text{ for every } h \in (0,1), \]
    where $\alpha = 1 + \frac{sp}{n}$ and $C$ are both positive constants depending only on $n$, $p$ and $s$. This completes the proof. 
\end{proof}

\subsection{The balls are nearly concentric}\label{subsection_concentricity}

Unlike the local case, the concentricity of the level sets of $u$ is already encoded in the pair-deficits $D^X (E_t, E_\tau; r)$. In this subsection, we make this information quantitative -- first for two balls and then for two nearly spherical sets. To achieve this, we use Lemma \ref{lemma_properties_in_X}~(b) with $E', F'$ as optimal balls for $\mathcal{A}^X (E)$ and $\mathcal{A}^X (F)$ respectively, giving rise to the term $I^X \left( B_{\rho_E}^i (x), B_{\rho_F}^j (y); r \right)$. When the two balls are in the same copy, by Lemma \ref{lemma_properties_in_X}~(d), the quantity $I^X \left( B_{\rho_E}^i (x), B_{\rho_F}^j (y); r \right)$ is equal to $J_{\rho_E, \rho_F,r}(y-x)$; in particular, $J_{\rho_E, \rho_F,r}(0)$ if the balls are concentric. Therefore, we first obtain an estimate for $J_{a,b,r} (0) - J_{a,b,r} (\xi)$, for $a$, $b$, $r > 0$.

\begin{lemma}\label{lemma_concentricity_balls}
    Let $a$, $b$, $r > 0$. Then
    \begin{enumerate}[label=\textup{(\alph*)}]
        \item $J_{a,b,r}$ is radial and radially non-increasing,

        \item if $ b \leq a \leq r \leq a + \frac{b}{4} $, then there exists a positive constant $C = C(n)$ such that
        \begin{equation*}
            J_{a,b,r} (0) - J_{a,b,r} (\xi) \geq C a^{n-1} b^{n-1} \min{ \left\{ \abs{\xi}, \frac{b}{4} \right\}}^2, \text{ for every } \xi \in \sr^n.
        \end{equation*}
    \end{enumerate}
\end{lemma}

\begin{proof}
    By rotation invariance of Lebesgue measure, the map $z \mapsto \m{B_a(0) \cap B_r (z)}$ is radial. Thus, we rewrite $J_{a,b,r}$ as
    \[ J_{a,b,r} (\xi) = \int_{B_b(\xi)} \phi \left( \abs{z} \right) \ dz, \]
    where $\phi : [0, \infty) \to [0, \infty)$ is given by $\phi(t) = \m{B_a(0) \cap B_r (t e_1)}$, $t \geq 0$ and $e_1 = (1,0, \dots, 0)$.

    \medskip

    \noindent (a) Clearly, for any rotation $O$, the substitution $z= Ow$ gives
    \[ J_{a,b,r} (O \xi) = \int_{B_b(O\xi)} \phi \left( \abs{z} \right) \ dz = \int_{B_b(\xi)} \phi \left( \abs{Ow} \right) \ dw = \int_{B_b(\xi)} \phi \left( \abs{w} \right) \ dw = J_{a,b,r} (\xi). \]
    Thus, $J_{a,b,r}$ is radial. Consequently, to show that $J_{a,b,r}$ is radially non-increasing, it is sufficient to show that the map $t \mapsto J_{a,b,r} (te_1)$, $t \geq 0$, is non-increasing; because if $\xi_1$, $\xi_2 \in \sr^n$ be such that $\abs{\xi_1} \leq \abs{\xi_2}$, then
    \[ J_{a,b,r} (\xi_1) = J_{a,b,r} (|\xi_1|e_1) \geq J_{a,b,r} (|\xi_2|e_1) = J_{a,b,r} (\xi_2). \]
    Thus, proving that $t \mapsto J_{a,b,r} (te_1)$, $t \geq 0$, is non-increasing completes the proof of part (a). We divide the proof through the following two claims.
    
    \medskip

    \noindent\textbf{Claim 1:} The map $t \mapsto \phi(t) = \m{B_a(0) \cap B_r (t e_1)}$ is non-increasing on $[0, \infty)$.

    \medskip

    Clearly, $\phi$ is continuous on $[0, \infty)$. We investigate the behavior of $\phi$ separately in the following three regions.

    \begin{enumerate}
        \item Let $0 \leq t \leq |r-a|$. Then, $B_a (0) \subset B_r (te_1)$ if $r \geq a$ and $B_r (te_1) \subset B_a (0)$ if $r \leq a$. Hence, we have
        \[ \phi(t) = \om_n \min{ \{ a, r \} }^n, \text{ for } 0 \leq t \leq |r-a|. \]

        \item Let $t \geq r+a$. Then if there exists $x \in B_a (0) \cap B_r (te_1)$, then
        \[ t = |te_1| \leq |x-te_1| + |x| < r + a, \]
        which is a contradiction. Thus, $B_a (0) \cap B_r (te_1) = \emptyset$ and hence $ \phi (t) = 0$ for $t \geq r+a$.

        \item Let $|r-a| < t < r+a$. In this case, we compute $\phi(t)$ using Fubini's theorem. The slice of $B_a(0) \cap B_r (t e_1)$ through the hyperplane $\{ x_1 = \vartheta \}$ is an $(n-1)$-dimensional ball with radius $ \min{ \left\{ a^2 - \vartheta^2,\ r^2 - (\vartheta - t)^2 \right\} }_+^{1/2} $. Moreover, $a^2 - \vartheta^2 = r^2 - (\vartheta - t)^2$ when $\vartheta = \vartheta(t) = \frac{t^2 + a^2 - r^2}{2t}$. Therefore,
        \begin{align*}
            \phi(t) &= \int_{- \infty}^{\vartheta(t)} \om_{n-1} \left( r^2 - ( \vartheta - t )^2 \right)_+^{\frac{n-1}{2}}\ d\vartheta + \int_{\vartheta (t)}^\infty \om_{n-1} \left( a^2 - \vartheta^2 \right)_+^{\frac{n-1}{2}}\ d\vartheta\\
            &= \om_{n-1} \left[ \int_{- \infty}^{\vartheta(t) - t} \left( r^2 - \eta^2 \right)_+^{\frac{n-1}{2}}\ d\eta + \int_{\vartheta (t)}^\infty \left( a^2 - \vartheta^2 \right)_+^{\frac{n-1}{2}}\ d\vartheta \right], \text{ where } \eta = \vartheta - t.
        \end{align*}
        and since $t \mapsto \vartheta$ is smooth for $t > 0$, we get 
        \begin{align}\label{equn_phi_derivative}
            \phi'(t) &= \om_{n-1} \left[ \left( r^2 - (\vartheta - t)^2 \right)_+^{\frac{n-1}{2}} \left( \vartheta'(t) - 1 \right) - \left( a^2 - \vartheta^2 \right)_+^{\frac{n-1}{2}} \vartheta' (t) \right] \nonumber \\
            &= - \om_{n-1} \left( a^2 - \vartheta^2 \right)_+^{\frac{n-1}{2}} \leq 0, \text{ for } |r-a| < t < r+a,
        \end{align}
        where we have used that $r^2 - (\vartheta - t)^2 = a^2 - \vartheta^2$, by definition of $\vartheta(t)$.
    \end{enumerate}

    Therefore, $\phi$ is a continuous function on $[0, \infty)$ which is constant on $[0, |r-a|]$ and on $[r+a, \infty)$ and non-increasing on $( |r-a|, r+a )$. Hence, $\phi$ is non-increasing on $[0, \infty)$. This proves Claim 1.

    \medskip

    \noindent\textbf{Claim 2:} The map $t \mapsto J_{a,b,r} (te_1)$, $t \geq 0$, is non-increasing.

    \medskip

    Let $0 \leq t_1 \leq t_2$. Then
    \begin{align}\label{equn_J_1}
        J_{a,b,r} ( t_1 e_1) - J_{a,b,r} (t_2 e_1) &= \int_{B_b(t_1 e_1)} \phi \left( \abs{z} \right) \ dz - \int_{B_b(t_2 e_1)} \phi \left( \abs{z} \right) \ dz\nonumber\\
        &= \int_{B_b(t_1 e_1) \setminus B_b(t_2 e_1)} \phi \left( \abs{z} \right) \ dz - \int_{B_b(t_2 e_1) \setminus B_b(t_1 e_1)} \phi \left( \abs{z} \right) \ dz.
    \end{align}
    In the first integral on the RHS, we apply a change of variable $z = Rw$, where $R$ denotes the reflection across the hyperplane $\left\{ w_1 = \tilde{t}\ \right\}$, where $\tilde{t} = \frac{t_1 + t_2}{2}$, so that $Rw = R(w_1, w') = ( 2 \tilde{t} - w_1, w')$. Moreover, $R \left( B_b(t_1 e_1) \right) = B_b(t_2 e_1)$, $R \left( B_b(t_2 e_1) \right) = B_b(t_1 e_1)$ and
    \[ R \left( B_b(t_1 e_1) \setminus B_b(t_2 e_1) \right) = R \left( B_b(t_1 e_1) \right) \setminus R \left( B_b(t_2 e_1) \right) = B_b(t_2 e_1) \setminus B_b(t_1 e_1). \]
    Therefore, substituting $z = Rw$ in the first integral on the RHS and renaming $w$ as $z$ again, \eqref{equn_J_1} becomes
    \begin{align}\label{equn_J_2}
        J_{a,b,r} ( t_1 e_1) - J_{a,b,r} (t_2 e_1) = \int_{B_b(t_2 e_1) \setminus B_b(t_1 e_1)} \left( \phi (|Rz|) - \phi (|z|) \right)\ dz.
    \end{align}
    Now, for any $z = (z_1, z') \in B_b(t_2 e_1) \setminus B_b(t_1 e_1)$, a direct computation gives that
    \[ |Rz|^2 - |z|^2 = ( 2 \tilde{t} - z_1)^2 - z_1^2 = 4 \tilde{t} ( \tilde{t} - z_1) \leq 0. \]
    Consequently, by Claim 1, it follows from \eqref{equn_J_2} that $\displaystyle J_{a,b,r} ( t_1 e_1) - J_{a,b,r} (t_2 e_1) \geq 0$. Since $0 \leq t_1 \leq t_2$ are arbitrary, this completes the proof that $J$ is radially non-increasing.

    \medskip

    \noindent (b) Let $b \leq a \leq r \leq a + \frac{b}{4}$. Since $J_{a,b,r}$ is radial by part (a), it is thus sufficient to prove the estimate for $\xi = t e_1$, $t \geq 0$. Now, if $t = 0$, then the estimate holds trivially. Therefore, we show that there exists $C= C(n)$ such that
    \begin{equation}\label{equn_J_simplified}
        J_{a,b,r} (0) - J_{a,b,r} (te_1) \geq C a^{n-1} b^{n-1} \min{ \left\{ t, \frac{b}{4} \right\} }^2, \text{ for every } t>0.
    \end{equation}

    In view of \eqref{equn_J_2}, to prove \eqref{equn_J_simplified}, we first derive a suitable estimate for $\phi$ as follows.

    \medskip

    \noindent\textbf{Claim 3:} For $\frac{b}{2} \leq t_1 \leq t_2 \leq \frac{3b}{2}$,
    \begin{equation}\label{equn_phi_quantitative}
        \phi(t_1) - \phi(t_2) \geq \om_{n-1} \left(\frac{a}{2}\right)^{n-1} (t_2 - t_1).
    \end{equation}

    \medskip

    Let $t \in \left[ \frac{b}{2},\ \frac{3b}{2} \right]$. We show that $- \phi' (t) \geq \om_{n-1} \left(\frac{a}{2}\right)^{n-1}$ for all $t \in \left[ \frac{b}{2},\ \frac{3b}{2} \right]$. Since $b \leq a \leq r \leq a + \frac{b}{4}$, we have
    \[ |r-a| = r - a \leq \frac{b}{4} < \frac{b}{2} < t \leq \frac{3b}{2} < 2a \leq r +a. \]
    Hence, from \eqref{equn_phi_derivative}, it follows that
    \begin{equation}\label{equn_phi_derivative_2}
        - \phi' (t) = \om_{n-1} \left( a^2 - \vartheta^2 \right)_+^{\frac{n-1}{2}}.
    \end{equation}
    Now, note that $\displaystyle \vartheta(t) = \frac{t^2 + a^2 - r^2}{2t} = \frac{t}{2} - \frac{r^2 - a^2}{2t}$ and
    \[ \frac{t}{2} \leq \frac{3b}{4} \leq \frac{3a}{4} \quad \text{and} \quad \frac{r^2 - a^2}{2t} = \frac{(r-a)(r+a)}{2t} \leq \frac{\frac{b}{4} \cdot \frac{9a}{4}}{b} = \frac{9a}{16} \leq \frac{3a}{4}. \]
    Thus, as $r \geq a$, $\vartheta(t)$ is the difference of two non-negative numbers each lying in $\left[ 0, \frac{3a}{4} \right]$ so that $|\vartheta(t)| \leq \frac{3a}{4} \implies a^2 - \vartheta^2 \geq \frac{7a^2}{16} \geq \frac{a^2}{4}$. Hence, \eqref{equn_phi_derivative_2} simplifies to
    \begin{equation}\label{equn_phi_derivative_3}
        - \phi' (t) \geq \om_{n-1} \left( \frac{a}{2} \right)^{n-1}, \text{ for all } t \in \left[ \frac{b}{2},\ \frac{3b}{2} \right].
    \end{equation}
    Therefore, for any $\frac{b}{2} \leq t_1 \leq t_2 \leq \frac{3b}{2}$, integrating \eqref{equn_phi_derivative_3} over $[t_1, t_2]$, we get the desired estimate \eqref{equn_phi_quantitative} and this proves Claim 3.
    
    \medskip

    Now, we turn to establishing \eqref{equn_J_simplified}. We first prove \eqref{equn_J_simplified} in the case when $ t \leq \frac{b}{4}$. Applying \eqref{equn_J_2} with $t_1 =0$ and $t_2 =t$, we get $Rz = (t - z_1, z')$, for $z = (z_1, z')$, and
    \begin{equation}\label{equn_J_estimate_1}
        J_{a,b,r} ( 0) - J_{a,b,r} (t e_1) = \int_{B_b(t e_1) \setminus B_b(0)} \left( \phi (|Rz|) - \phi (|z|) \right)\ dz = \int_{B_b(t e_1) \setminus B_b(0)} \hspace{-2pt} \left( \phi (|z - te_1|) - \phi (|z|) \right)\ dz
    \end{equation}
    as $|Rz| = |z - te_1|$. Moreover, thanks to Claim 1, the integrand $\phi (|z - te_1|) - \phi (|z|) \geq 0$.
    
    Now, we consider a subset $S$ of $B_b(t e_1) \setminus B_b(0)$ such that $\frac{b}{2} \leq |z - te_1| \leq |z| \leq \frac{3b}{2}$ holds for all $z \in S$ and $t \leq \frac{b}{4}$. To this end, we define
    \[ S:= \left\{ te_1 + w : b - \frac{t}{4}  < |w| < b, w_1 \geq \frac{|w|}{2} \right\}. \]
    Clearly, $S \not= \emptyset$. Let $z = te_1 +w \in S$. Then $|z-te_1| = |w| < b $ so that $z \in B_b (te_1)$. Moreover,
    \begin{equation*}
        |z|^2 - |w|^2 = t^2 + 2tw_1 \geq t |w|, \text{ as } w_1 \geq \frac{|w|}{2},
    \end{equation*}
    \begin{equation*}
        \implies |z|^2 \geq |w|^2 + t|w| \geq \left( b - \frac{t}{4} \right)^2 + t \left( b - \frac{t}{4} \right) = b^2 + \frac{bt}{2} - \frac{3t^2}{16} > b^2, \text{ as } t \leq \frac{b}{4},
    \end{equation*}
    and hence $z \not\in B_b (0)$. Therefore, $S \subset B_b(t e_1) \setminus B_b(0)$. Furthermore, for $t \leq \frac{b}{4}$, we have
    \[ \frac{b}{2} \leq b - \frac{t}{4} < |w| = |z- te_1| < |z| = |te_1 + w| \leq t + |w| < \frac{b}{4} + b < \frac{3b}{2}. \]
    Consequently, applying \eqref{equn_phi_quantitative} with $t_1 = |z-te_1|$ and $t_2 = |z|$ for $z \in S$, we obtain
    \begin{equation}\label{equn_phi_estimate_2}
        \phi (|z - te_1|) - \phi (|z|) \geq \om_{n-1} \left( \frac{a}{2} \right)^{n-1} \left( |z| - |z - te_1| \right).
    \end{equation}
    Now, $ |z| - |z - te_1| = |z| - |w| = \frac{|z|^2 - |w|^2}{|z| + |w|} \geq \frac{t|w|}{3|w|} = \frac{t}{3} $, where the last inequality follows from the fact that $|z| \leq t + |w| \leq 2|w|$ as $t \leq \frac{b}{4} \leq b - \frac{t}{4}$. As a result, \eqref{equn_phi_estimate_2} simplifies to
    \begin{equation*}
        \phi (|z - te_1|) - \phi (|z|) \geq \om_{n-1} \left( \frac{a}{2} \right)^{n-1} \frac{t}{3}.
    \end{equation*}
    Hence, from \eqref{equn_J_estimate_1}, we obtain
    \begin{equation}\label{equn_J_estimate_2}
        J_{a,b,r} ( 0) - J_{a,b,r} (t e_1) \geq \int_{S} \left( \phi (|z - te_1|) - \phi (|z|) \right)\ dz \geq \om_{n-1} \left( \frac{a}{2} \right)^{n-1} \frac{t}{3}\ \m{S}.
    \end{equation}
    By translation invariance of Lebesgue measure, $\m{S} = \m{S_0}$, where
    \[S_0 = \left\{ v \in \sr^n : b - \frac{t}{4}  < |v| < b,\ v_1 \geq \frac{|v|}{2} \right\}.\]
    Now, every $v \not= 0$ can be written uniquely as $v = \varrho \zeta$, where $\varrho = |v| > 0$ and $\zeta = \frac{v}{|v|} \in \mathbb{S}^{n-1}$. In these co-ordinates, the two conditions thus become $b - \frac{t}{4}  < \varrho < b$ and $\varrho \zeta_1 \geq \frac{\varrho}{2}$ so that $S_0 = \{ \varrho \zeta \in \sr^n : b - \frac{t}{4}  < \varrho < b, \zeta_1 \geq \frac{1}{2} \}$. Therefore, writing $\Sigma := \left\{ \zeta \in \mathbb{S}^{n-1} : \zeta_1 \geq \frac{1}{2} \right\}$, we get
    \begin{align*}
        \m{S} = \m{S_0} = \int_{\Sigma} \int_{b - \frac{t}{4}}^b \varrho^{n-1}\ d\varrho\ d\mathcal{H}^{n-1} (\zeta) \geq \mathcal{H}^{n-1} (\Sigma) \left( \frac{b}{2} \right)^{n-1} \int_{b - \frac{t}{4}}^b d\varrho = c_1 b^{n-1} t,
    \end{align*}
    where $c_1 = c_1 (n) = \frac{\mathcal{H}^{n-1} (\Sigma)}{2^{n+1}} > 0$. Substituting this in \eqref{equn_J_estimate_2}, we obtain $C = C (n) > 0$ such that
    \begin{equation}\label{equn_J_near_zero}
        J_{a,b,r} (0) - J_{a,b,r} (te_1) \geq C a^{n-1} b^{n-1} t^2, \text{ for all } t \leq \frac{b}{4}.
    \end{equation}
    
    \medskip

    Now, we consider the case $t > \frac{b}{4}$. Since $J_{a,b,r}$ is radially non-increasing by part (a), applying \eqref{equn_J_near_zero}, we have
    \begin{align}\label{equn_J_away_from_zero}
        &J_{a,b,r} (te_1) \leq J_{a,b,r} \left( \frac{b}{4} e_1 \right) \leq J_{a,b,r} (0) - C a^{n-1} b^{n-1} \left( \frac{b}{4} \right)^2 \nonumber\\
        \implies &J_{a,b,r} (0) - J_{a,b,r} (te_1) \geq C a^{n-1} b^{n-1} \left( \frac{b}{4} \right)^2, \text{ for all } t > \frac{b}{4}.
    \end{align}
    Therefore, \eqref{equn_J_near_zero} and \eqref{equn_J_away_from_zero} together complete the proof.
\end{proof}

Lemma \ref{lemma_concentricity_balls} settles the case for balls and next, we extend it to the setting of nearly spherical sets.

\begin{lemma}\label{lemma_concentricity_nearly_spherical_sets}
    Let $E$, $F \subset X$ with $\abs{E} \geq \abs{F} > 0$. Let $B^i_{\rho_E} (x)$ and $B^j_{\rho_F} (y)$ be two balls in $X$ for which the infimum $\mathcal{A}^X (E)$ and $\mathcal{A}^X (F)$ are attained respectively. Set
    \[ \Gamma (E, F):= \int_{\rho_E}^{\rho_E + \frac{\rho_F}{4}} r^{-n -sp -1} D^X (E, F; r)\ dr. \]
    Then there exists a constant $C = C(n, p, s) > 0$ such that
    \begin{equation*}
        \abs{F\ \Delta\ B^i_{\rho_F}(x)} \leq \mathcal{A}^X (F) \abs{F} + C \rho_F^{n-1} \left[ \rho_E^{sp+2}\ \rho_F^{-n}\ \Gamma(E,F) + \rho_E\ \rho_F \left( \mathcal{A}^X (E) + \mathcal{A}^X (F) \right) \right]^{1/2}.
    \end{equation*}
\end{lemma}

\begin{proof}
    Since $\mathcal{A}^X (F)$ is attained for $B^j_{\rho_F} (y)$, we have
    \begin{equation}\label{equn_conc_gen_1}
        \abs{F\ \Delta\ B^i_{\rho_F}(x)} \leq \abs{F\ \Delta\ B^j_{\rho_F}(y)} + \abs{B^j_{\rho_F}(y)\ \Delta\ B^i_{\rho_F}(x)} = \mathcal{A}^X (F) \abs{F} + \abs{B^j_{\rho_F}(y)\ \Delta\ B^i_{\rho_F}(x)}.
    \end{equation}
    To estimate the term $\abs{B^j_{\rho_F}(y)\ \Delta\ B^i_{\rho_F}(x)}$, we set
    \[ M =M_{x,y}^{i,j} := \begin{cases}
        \min{ \left\{ \abs{x-y}, \frac{\rho_F}{4} \right\} }, \text{ if } i = j\\
        \frac{\rho_F}{4}, \text{ if } i \not= j.
    \end{cases} \]
    Now, if $i \not= j$,
    \[ \abs{B^j_{\rho_F}(y)\ \Delta\ B^i_{\rho_F}(x)} = \abs{B^j_{\rho_F}(y)} + \abs{B^i_{\rho_F}(x)} = 2 \om_n \rho_F^n. \]
    Also, if $i=j$ and $\abs{x-y} \geq \frac{\rho_F}{4}$, then
    \[ \abs{B^j_{\rho_F}(y)\ \Delta\ B^i_{\rho_F}(x)} \leq \abs{B^j_{\rho_F}(y)} + \abs{B^i_{\rho_F}(x)} = 2 \om_n \rho_F^n. \]
    Next, suppose $i=j$ and $\abs{x-y} < \frac{\rho_F}{4}$. In this case, using the BV definition of perimeter, we have
    \[ \abs{B^j_{\rho_F}(y)\ \Delta\ B^i_{\rho_F}(x)} \leq P(B_{\rho_F}) \abs{x-y} = n \om_n \rho_F^{n-1} \abs{x-y}. \]
    Therefore, in either case, we obtain
    \begin{equation}\label{equn_conc_gen_2}
        \abs{B^j_{\rho_F}(y)\ \Delta\ B^i_{\rho_F}(x)} \leq c_1 \rho_F^{n-1} M_, \text{ where } c_1 = c_1 (n).
    \end{equation}

    \medskip

    Next, we make the following claim.

    \medskip

    \noindent\textbf{Claim:} There exists $c_2 = c_2(n, p, s)$ such that
    \begin{equation}\label{equn_conc_gen_3}
        M^2 \leq C \left[ \rho_E^{sp+2}\ \rho_F^{-n}\ \Gamma(E,F) + \rho_E\ \rho_F \left( \mathcal{A}^X (E) + \mathcal{A}^X (F) \right) \right].
    \end{equation}

    \medskip

    Since $E^* = B_{\rho_E}$ and $F^* = B_{\rho_F}$ are concentric balls in $\sr^n$, by Lemma \ref{lemma_properties_in_X}~(d), we have
    \begin{equation}\label{equn_J(0)}
        I(E^*, F^*; r) = J(0).
    \end{equation}
    Now, we estimate $\displaystyle I^X \left( B^i_{\rho_E} (x), B^j_{\rho_F} (y); r \right) $, for $r \in \left[ \rho_E, \rho_E + \frac{\rho_F}{4} \right]$. By Lemma \ref{lemma_properties_in_X}~(d) and Lemma \ref{lemma_concentricity_balls}~(b), there exists $c_3 = c_3 (n) >0$ such that
    \begin{equation*}
        I^X \left( B^i_{\rho_E} (x), B^j_{\rho_F} (y); r \right) = \begin{cases}
            J_{\rho_E, \rho_F, r} (y-x)\ \leq\ J(0) - c_3\ \rho_E^{n-1} \rho_F^{n-1} \min{ \left\{ |x-y|, \frac{\rho_F}{4} \right\} }^2, \text{ if } i=j,\\
            0\ \leq\ J_{\rho_E, \rho_F, r} \left( \frac{\rho_F}{4} e_1 \right)\ \leq\ J(0) - c_3\ \rho_E^{n-1} \rho_F^{n-1} \left( \frac{\rho_F}{4} \right)^2 , \text{ if } i \not= j.
        \end{cases}
    \end{equation*}
    so that using \eqref{equn_J(0)}, 
    \begin{equation}\label{equn_conc_est_for_I^X}
        I^X \left( B^i_{\rho_E} (x), B^j_{\rho_F} (y); r \right) \leq J(0) - c_3\ \rho_E^{n-1} \rho_F^{n-1} M^2 \leq I(E^*, F^*; r) - c_3\ \rho_E^{n-1} \rho_F^{n-1} M^2.
    \end{equation}
    Next, from Lemma \ref{lemma_properties_in_X}~(b), we get
    \begin{align*}
        I^X (E,F; r) &\leq  I^X \left( B^i_{\rho_E} (x), B^j_{\rho_F} (y); r \right) + \abs{E\ \Delta\ B^i_{\rho_E} (x)} \abs{F} + \abs{F\ \Delta\ B^j_{\rho_F} (y)} \abs{B^i_{\rho_E} (x)}\\
        &\leq I(E^*, F^*; r) - c_3\ \rho_E^{n-1} \rho_F^{n-1} M^2 + \abs{E} \abs{F} \left( \mathcal{A}^X (E) + \mathcal{A}^X (F) \right).
    \end{align*}
    Thus, for $r \in \left[ \rho_E, \rho_E + \frac{\rho_F}{4} \right]$, we have
    \begin{equation}\label{equn_for_M^2}
        D^X (E, F; r) \geq c_3\ \rho_E^{n-1} \rho_F^{n-1} M^2 - \om_n^2 \rho_E^n  \rho_F^n \left( \mathcal{A}^X (E) + \mathcal{A}^X (F) \right) =: L \text{ (say)}.
    \end{equation}

    Now, if $L \leq 0$, then we directly get $ c_2 = c_2 (n)$ such that
    \[ M^2 \leq c_4\ \rho_E\  \rho_F \left( \mathcal{A}^X (E) + \mathcal{A}^X (F) \right) \leq c_4 \left[ \rho_E^{sp+2}\ \rho_F^{-n}\ \Gamma(E,F) + \rho_E\ \rho_F \left( \mathcal{A}^X (E) + \mathcal{A}^X (F) \right) \right]. \]
    On the other hand, if $L > 0$, using the fact that $r \leq \rho_E + \frac{\rho_F}{4} \leq \frac{5}{4} \rho_E$, we obtain
    \begin{align*}
        \Gamma (E, F) = \int_{\rho_E}^{\rho_E + \frac{\rho_F}{4}} r^{-n -sp -1} D^X (E, F; r)\ dr \geq L \int_{\rho_E}^{\rho_E + \frac{\rho_F}{4}} r^{-n -sp -1}\ dr \geq c_5\ L\ \rho_F\ \rho_E^{ - n - sp -1},
    \end{align*}
    or equivalently, $\displaystyle L \leq \frac{1}{c_5} \rho_E^{n+sp+1} \rho_F^{-1}\ \Gamma (E, F)$, where $c_5 = c_5 (n, p, s) = \frac{1}{4} \left( \frac{5}{4} \right)^{-n -sp -1}$. Consequently, from \eqref{equn_for_M^2}, it follows there exists $c_6 = c_6 (n, p, s)$ such that
    \begin{equation*}
        M^2 \leq c_6 \left[ \rho_E^{sp+2}\ \rho_F^{-n}\ \Gamma(E,F) + \rho_E\ \rho_F \left( \mathcal{A}^X (E) + \mathcal{A}^X (F) \right) \right].
    \end{equation*}
    Taking $c_2 = c_2 (n,p,s) = \max{ \{c_4, c_6 \}}$, this proves our claim.

    \medskip

    Finally, combining \eqref{equn_conc_gen_1}, \eqref{equn_conc_gen_2} and \eqref{equn_conc_gen_3}, we arrive at
    \[ \abs{F\ \Delta\ B^i_{\rho_F}(x)} \leq \mathcal{A}^X (F) \abs{F} + C \rho_F^{n-1} \left[ \rho_E^{sp+2}\ \rho_F^{-n}\ \Gamma(E,F) + \rho_E\ \rho_F \left( \mathcal{A}^X (E) + \mathcal{A}^X (F) \right) \right]^{1/2} \],
    where $C = C(n, p, s) = c_1c_2 > 0$ and this concludes the proof.
\end{proof}

\subsection{Proof of Theorem \ref{theorem_polya_szego_stability}}

Now, we present the proof of Theorem \ref{theorem_polya_szego_stability}.

\medskip

We first prove the result for $u \in \wsp$ satisfying the following normalization
\begin{equation}\label{equn_normalization_for_polya_szego}
    \m{\{ \abs{u} > 0\}} = 1 \quad \text{and} \quad \seminorm{u^*} =1.
\end{equation}
Note that for such a function $u$, we have $\mathcal{D}_{\mathrm{PS}} (u) = \delta_{\mathrm{PS}} (u)$. Our aim is thus to show that there exists $C$, $\gamma >0$, depending only on $n$, $s$ and $p$, such that for all $u\in \wsp$ satisfying \eqref{equn_normalization_for_polya_szego}, the following holds:
\begin{equation}\label{equn_pz_proof_main_claim}
    \min_{\pm} \inf_{x_0 \in \sr^n} \int_{\sr^n} \abs{u(x) \pm u^*(x+x_0)} \dx \leq C \delta_{\mathrm{PS}} (u)^{\gamma}.
\end{equation}
Observe that if $\delta_{\mathrm{PS}} (u) \geq 1$, then the above estimate \eqref{equn_pz_proof_main_claim} holds for any $\gamma >0$. Indeed, as $u$ satisfies the normalization given by \eqref{equn_normalization_for_polya_szego}, using Lemma \ref{lemma_poincare_finite_measure}, we have
\begin{align*}
    \min_{\pm} \inf_{x_0 \in \sr^n} \int_{\sr^n} \abs{u(x) \pm u^*(x+x_0)} \dx &\leq \norm{u}_1 + \norm{u^*}_1 = 2 \norm{u^*}_1 \\
    &\leq 2 \norm{u^*}_p \leq 2c(n,p,s)\seminorm{u^*} \leq C\ \delta_{\mathrm{PS}} (u)^{\gamma},
\end{align*}
for any $\gamma>0$ as $\delta_{\mathrm{PS}} (u) \geq 1$ and $C = C(n,p,s)$.

\medskip

Now onward, we thus consider $u\in \wsp$ satisfying \eqref{equn_normalization_for_polya_szego} and $\delta_{\mathrm{PS}} (u) <1$ and establish the estimate given in \eqref{equn_pz_proof_main_claim}. We divide the proof into the following steps.

\medskip

\noindent\textbf{Step 1:} Consider the product space $X$ and define a function $\mathbf{u} : X \to \sr$ by
\[ \mathbf{u} (x,i) := \begin{cases}
    u^+ (x), \text{ if } i=1\\
    u^- (x), \text{ if } i=2
\end{cases}, \text{ where } x\in\sr^n. \]
Also, for each $i_0 \in \{1, 2 \}$ and for every $x_0 \in \sr^n$, we define $\mathbf{v}_{i_0, x_0} : X \to \sr$ as
\[ \mathbf{v}_{i_0, x_0} (x,i) := \begin{cases}
    u^* (x - x_0), \text{ if } i=i_0\\
    0, \text{ if } i \not= i_0
\end{cases}, \text{ where } (x, i) \in X. \]
At a later stage of the proof, we shall fix a particular choice of $i_0$ and $x_0$. Until then, we carry out the analysis for each $i_0 \in \{1, 2 \}$ and for all $x_0 \in \sr^n$.

Now, writing $u = u^+ - u^-$, we observe that
\begin{align*}
    \norm{\mathbf{u} - \mathbf{v}_{1,x_0}}_{L^1(X)} &= \norm{ u^+ - u^*(\cdot - x_0)}_{L^1 (\sr^n)} + \norm{u^- - 0}_{L^1 (\sr^n)}\\
    &\geq \norm{ u^+ - u^*(\cdot - x_0) - u^-}_{L^1 (\sr^n)} = \norm{ u - u^*(\cdot - x_0)}_{L^1 (\sr^n)}.
\end{align*}
Similarly, we have
\begin{align*}
    \norm{\mathbf{u} - \mathbf{v}_{2,x_0}}_{L^1(X)} &= \norm{u^+ - 0}_{L^1 (\sr^n)} + \norm{ u^- - u^*(\cdot - x_0)}_{L^1 (\sr^n)}\\
    &\geq \norm{ u^+ - u^- + u^*(\cdot - x_0)}_{L^1 (\sr^n)} = \norm{ u + u^*(\cdot - x_0)}_{L^1 (\sr^n)}.
\end{align*}
Consequently, we obtain the following:
\begin{equation}\label{equn_pz_lhs_to_product_space}
    \min_{\pm} \inf_{x_0 \in \sr^n} \int_{\sr^n} \abs{u(x) \pm u^*(x+x_0)} \dx \leq \norm{\mathbf{u} - \mathbf{v}_{i_0, x_0}}_{L^1(X)}
\end{equation}
Using the layer cake representation (Lemma \ref{lemma_layer_cake}), we further obtain that
\begin{equation}\label{equn_pz_product_space_to_symmetric_difference}
    \norm{\mathbf{u} - \mathbf{v}_{i_0, x_0}}_{L^1(X)} = \int_0^{\infty} \abs{ \{ \mathbf{u} > \tau \}\ \Delta\ \{ \mathbf{v}_{i_0, x_0} > \tau \} }\ d\tau = \int_0^{\infty} \abs{ E_{\tau}\ \Delta\ \{ \mathbf{v}_{i_0, x_0} > \tau \} } \ d\tau.
\end{equation}
Finally, observing that
\[ \{ \mathbf{v}_{i_0, x_0} > \tau \} = \{ u^* (\cdot - x_0) > \tau \} \times \{i_0\} = B_{\rho_{\tau}} (x_0) \times \{i_0\} = B_{\rho_{\tau}}^{i_0} (x_0), \text{ where } \om_n \rho_{\tau}^n = \mu(\tau), \]
and combining \eqref{equn_pz_lhs_to_product_space} and \eqref{equn_pz_product_space_to_symmetric_difference}, we get
\begin{equation}\label{equn_step_1}
    \min_{\pm} \inf_{x_0 \in \sr^n} \int_{\sr^n} \abs{u(x) \pm u^*(x+x_0)} \dx \leq \int_0^{\infty} \abs{ E_{\tau}\ \Delta\ B_{\rho_\tau}^{i_0} (x_0) } \ d\tau.
\end{equation}

\medskip

Now, we estimate the integral $\displaystyle \int_0^{\infty} \abs{ E_{\tau}\ \Delta\ B_{\rho_\tau}^{i_0} (x_0) } \ d\tau$.

\medskip

\noindent\textbf{Step 2:} We split the integral as follows:
\begin{align}\label{equn_integral_splitting_step_2}
    \int_0^\infty \abs{E_\tau\ \Delta\ B^{i_0}_{\rho_\tau} (x_0)}\ d\tau &= \left( \int_0^h + \int_h^{t_h} + \int_{t_h}^\infty \right) \abs{E_\tau\ \Delta\ B^{i_0}_{\rho_\tau} (x_0)}\ d\tau \nonumber\\
    &= I_1 + I_2 + I_3 \text{ (say)},
\end{align}
where $h \in (0,1)$ is to be chosen later and $t_h = \sup \{ t>0 : \mu (t) > h \}$. In case $h \geq t_h$, $I_2$ does not appear; however, the following holds:
\begin{equation}\label{equn_integral_splitting_easier_case}
    \int_0^\infty \abs{E_\tau\ \Delta\ B^{i_0}_{\rho_\tau} (x_0)}\ d\tau \leq \left( \int_0^h + \int_{t_h}^\infty \right) \abs{E_\tau\ \Delta\ B^{i_0}_{\rho_\tau} (x_0)}\ d\tau.
\end{equation}
Therefore, we may assume that $h < t_h$ and estimate each of $I_1$, $I_2$ and $I_3$ separately.
Due to the normalization as in \eqref{equn_normalization_for_polya_szego}, we have
\[ \abs{E_\tau\ \Delta\ B^{i_0}_{\rho_\tau} (x_0)} \leq \abs{E_\tau} + \abs{B^{i_0}_{\rho_\tau} (x_0)} = 2\mu (\tau). \]
Therefore, we obtain the following estimates for $I_1$ and $I_3$:
\begin{equation}\label{equn_estimate_for_I_1}
    I_1 = \int_0^h \abs{E_\tau\ \Delta\ B^{i_0}_{\rho_\tau} (x_0)}\ d\tau \leq 2 \int_0^h \mu(\tau)\ d\tau \leq 2h, \text{ as } \mu \leq 1,
\end{equation}
and
\begin{equation}\label{equn_estimate_for_I_3}
    I_3 = \int_{t_h}^\infty \abs{E_\tau\ \Delta\ B^{i_0}_{\rho_\tau} (x_0)}\ d\tau \leq 2 \int_{t_h}^\infty \mu(\tau)\ d\tau \leq c h^{1/p'}, \text{ by Proposition } \ref{proposition_elementary_properties_under_normalization}~ (b).
\end{equation}
Hence, if $h \geq t_h$, from \eqref{equn_step_1}, \eqref{equn_integral_splitting_easier_case}, \eqref{equn_estimate_for_I_1} and \eqref{equn_estimate_for_I_3}, we get
\begin{equation}\label{equn_h_geq_th_case}
    \min_{\pm} \inf_{x_0 \in \sr^n} \int_{\sr^n} \abs{u(x) \pm u^*(x+x_0)} \dx \leq \int_0^{\infty} \abs{ E_{\tau}\ \Delta\ B_{\rho_\tau}^{i_0} (x_0) } \ d\tau \leq c h^{1/p'}, \text{ as } h\in (0,1).
\end{equation}

\medskip

Next, we thus consider the case $h < t_h$ and estimate the integral $\displaystyle I_2 = \int_h^{t_h} \abs{E_\tau\ \Delta\ B_{\rho_\tau}^{i_0} (x_0)}\ d\tau $.

\medskip

\noindent\textbf{Step 3:} To estimate $I_2$, for every $\tau \in (h, t_h)$, we compare the level set $E_\tau$ with a fixed level set $E_{\tau_0}$, for $\tau_0>0$ small enough. We now fix the choices of $i_0$ and $x_0$ depending on $\tau_0$ and $\tau_0$ sufficiently small will be chosen later. 

By Lemma \ref{lemma_properties_in_X}~(e), the infimum in the definition of $\mathcal{A}^X \left( E_{\tau_0} \right)$ is attained. Let $\rho_{\tau_0}$ be such that $\om_n \rho_{\tau_0}^n = \abs{E_{\tau_0}} $ and we choose $i_0$ and $x_0$ in such a way that the infimum is achieved for $B_{\rho_{\tau_0}}^{i_0}(x_0)$. Next, we apply Lemma \ref{lemma_concentricity_nearly_spherical_sets} for the sets $E_{\tau_0}$ and $E_\tau$ and estimate the integrand of $I_2$. Choosing $\tau_0 < h$, we have that for every $\tau \in (h, t_h)$
\[ \abs{E_{\tau_0}} = \mu(\tau_0) \geq \mu(\tau) = \abs{E_\tau}. \]
Let $\rho_\tau >0$ be such that $\abs{E_\tau} = \om_n \rho_{\tau}^n$. Then, by Lemma \ref{lemma_concentricity_nearly_spherical_sets}, we obtain that there exists a constant $c>0$, depending only on $n$, $p$ and $s$, such that
\begin{equation}
    \abs{E_\tau\ \Delta\ B_{\rho_\tau}^{i_0} (x_0)} \leq \mathcal{A}^X (E_\tau) + c \left[ \Gamma \left( E_{\tau_0}, E_\tau \right) + \mathcal{A}^X (E_{\tau_0}) + \mathcal{A}^X (E_\tau) \right]^{1/2}.\nonumber
\end{equation}
where we have used the fact that $n\geq 2$ and $\abs{E_\tau}$, $\abs{E_{\tau_0}} \leq 1$ as $\mu \leq 1$ due to the normalization in \eqref{equn_normalization_for_polya_szego}. Therefore,
\begin{equation}\label{equn_symmetric_difference_to_asymmetry_and_interaction}
    I_2 \leq \int_h^{t_h} \mathcal{A}^X (E_\tau)\ d\tau + c \int_h^{t_h} \left[ \Gamma \left( E_{\tau_0}, E_\tau \right) + \mathcal{A}^X (E_{\tau_0}) + \mathcal{A}^X (E_\tau) \right]^{1/2}\ d\tau =I_{21} + c I_{22} \text{ (say)}.
\end{equation}

Now, using H\"older's inequality, $I_{21}$ can be estimated as
\begin{equation}\label{equn_estimate_for_I_21}
    I_{21} = \int_h^{t_h} \mathcal{A}^X (E_\tau)\ d\tau \leq t_h^{1/2} \left( \int_0^{t_h} \mathcal{A}^X (E_\tau)^2\ d\tau \right)^{1/2} = t_h^{1/2} \mathcal{A}_h^{1/2},
\end{equation}
where $\displaystyle \mathcal{A}_h:= \int_0^{t_h} \mathcal{A}^X (E_\tau)^2\ d\tau$ and for $I_{22}$ we obtain
\begin{align}\label{equn_estimate_for_I_22}
    I_{22} &= \int_h^{t_h} \left[ \Gamma \left( E_{\tau_0}, E_\tau \right) + \mathcal{A}^X (E_{\tau_0}) + \mathcal{A}^X (E_\tau) \right]^{1/2}\ d\tau \nonumber\\
    &\leq t_h^{1/2} \left( \int_h^{t_h} \left[ \Gamma \left( E_{\tau_0}, E_\tau \right) + \mathcal{A}^X (E_{\tau_0}) + \mathcal{A}^X (E_\tau) \right]\ d\tau \right)^{1/2} \nonumber\\
    &\leq t_h^{1/2} \left[ G(\tau_0) + t_h \mathcal{A}^X (E_{\tau_0}) + t_h^{1/2} \mathcal{A}_h^{1/2} \right]^{1/2} \nonumber\\
    &\leq t_h^{1/2} \left[ G(\tau_0)^{1/2} + t_h^{1/2} \mathcal{A}^X (E_{\tau_0})^{1/2} + t_h^{1/4} \mathcal{A}_h^{1/4} \right],
\end{align}
where $\displaystyle G(t):= \int_h^{t_h} \Gamma \left( E_{t}, E_\tau \right)\ d\tau$, for $t \in (0,h)$, and the last inequality follows by applying the elementary inequality $(x+y+z)^{1/2} \leq x^{1/2} + y^{1/2} + z^{1/2}$ for any $x$, $y$, $z \geq 0$. Next, as from Proposition \ref{proposition_elementary_properties_under_normalization}~(a), we have $t_h \leq \frac{c}{h}$, the estimates \eqref{equn_symmetric_difference_to_asymmetry_and_interaction}, \eqref{equn_estimate_for_I_21} and \eqref{equn_estimate_for_I_22} together yields
\begin{align}\label{equn_estimate_for_I_2}
    I_2 &\leq\ I_{21} + c I_{22}\ \leq\ t_h^{1/2} \mathcal{A}_h^{1/2} + c t_h^{1/2} \left[ G(\tau_0)^{1/2} + t_h^{1/2} \mathcal{A}^X (E_{\tau_0})^{1/2} + t_h^{1/4} \mathcal{A}_h^{1/4}\right] \nonumber\\
    &\leq\ c \left[ h^{-1/2} \mathcal{A}_h^{1/2} + h^{-1/2} G(\tau_0)^{1/2} + h^{-1} \mathcal{A}^X (E_{\tau_0})^{1/2} + h^{-3/4} \mathcal{A}_h^{1/4} \right].
\end{align}

Substituting the estimates for $I_1$, $I_2$ and $I_3$, as obtained in \eqref{equn_estimate_for_I_1}, \eqref{equn_estimate_for_I_2} and \eqref{equn_estimate_for_I_3} respectively, into \eqref{equn_integral_splitting_step_2} and recalling \eqref{equn_step_1}, we arrive at
\begin{align}\label{equn_after_step_3}
    &\min_{\pm} \inf_{x_0 \in \sr^n} \int_{\sr^n} \abs{u(x) \pm u^*(x+x_0)} \dx \nonumber\\
    \leq\ &\int_0^{\infty} \abs{ E_{\tau}\ \Delta\ B_{\rho_\tau}^{i_0} (x_0) } \ d\tau \leq I_1 + I_2 + I_3 \nonumber\\
    \leq\ &2h + c \left[ h^{-1/2} \mathcal{A}_h^{1/2} + h^{-1/2} G(\tau_0)^{1/2} + h^{-1} \mathcal{A}^X (E_{\tau_0})^{1/2} + h^{-3/4} \mathcal{A}_h^{1/4} \right] + c h^{1/p'} \nonumber\\
    \leq\ &c \left[ h^{1/p'} + h^{-1/2} \mathcal{A}_h^{1/2} + h^{-1/2} G(\tau_0)^{1/2} + h^{-1} \mathcal{A}^X (E_{\tau_0})^{1/2} + h^{-3/4} \mathcal{A}_h^{1/4} \right], \text{ as } h\in(0,1).
\end{align}
Note that at this stage, only the parameters $h\in (0,1)$ and $\tau_0 \in (0,h)$ are to be chosen appropriately; all other parameters are fixed.

\medskip

In the next step, we choose the fixed level $\tau_0$ appropriately and for that chosen $\tau_0$, we estimate the terms $\mathcal{A}^X (E_{\tau_0})$and $G(\tau_0)$.

\medskip

\noindent\textbf{Step 4:} To estimate $\mathcal{A}^X (E_{\tau_0})$and $G(\tau_0)$, we will use Chebyshev's inequality. Therefore, we begin with estimates for $\displaystyle \int_0^{h/2} \mathcal{A}^X (E_t)^2 \dt$ and $\displaystyle \int_0^{h/2} G(t) \dt$ respectively. Also, we further restrict the choice of $\tau_0$ to the sub-interval $\left(0, \frac{h}{2} \right)$.

Since $\frac{h}{2} < h < t_h$, we have
\begin{equation}\label{equn_step_4_estimate_1}
    \int_0^{h/2} \mathcal{A}^X (E_t)^2 \dt \leq \int_0^{t_h} \mathcal{A}^X (E_t)^2 \dt = \mathcal{A}_h
\end{equation}
and by definition of $G$, we have
\begin{align*}
    G_h := \int_0^{h/2} G(t) \dt &= \int_0^{h/2} \int_h^{t_h} \Gamma \left( E_t, E_\tau \right)\ d\tau \dt\\
    &= \int_0^{h/2} \int_h^{t_h} \int_{\rho_t}^{\rho_t + \frac{\rho_\tau}{4}} r^{-n-sp-1} D^X \left( E_t, E_\tau; r \right)\ dr\ d\tau \dt,
\end{align*}
where $\om_n \rho_t^n = \abs{E_t}$ and $\om_n \rho_\tau^n = \abs{E_\tau}$. Observe that for $t$ and $\tau$ with $0 < t < \frac{h}{2} < h < \tau < t_h$, we have
\begin{align*}
    \abs{t-\tau} &= \tau - t > \frac{h}{2} \implies \abs{t - \tau}^{p-2} \geq \left( \frac{h}{2} \right)^{p-2}, \text{ if } p\geq 2,\\
    \abs{t-\tau} &= \tau - t < t_h \leq \frac{c}{h} \implies \abs{t - \tau}^{p-2} \geq \left( \frac{c}{h} \right)^{p-2}, \text{ if } 1< p <2,
\end{align*}
so that in either case we get $\abs{t - \tau}^{p-2} \geq c h^{\abs{p-2}}$. Consequently, we obtain
\begin{align}\label{equn_step_4_estimate_2}
    G_h &\leq c h^{- \abs{p-2}} \int_0^{h/2} \int_h^{t_h} \abs{t - \tau}^{p-2} \int_{\rho_t}^{\rho_t + \frac{\rho_\tau}{4}} r^{-n-sp-1} D^X \left( E_t, E_\tau; r \right)\ dr\ d\tau \dt\\
    &\leq c h^{- \abs{p-2}} \delta_{\mathrm{PS}} (u),
\end{align}
where the last inequality follows from Lemma \ref{lemma_deficit_identity}.

Now, let $S:= \left( 0, \frac{h}{2} \right)$ and consider the following two subsets of $S$:
\[ S_1 := \left\{ t \in S : \mathcal{A}^X (E_t)^2 > \frac{6 \mathcal{A}_h}{h} \right\}  \quad \text{and} \quad S_2 := \left\{ t \in S : G(t) > \frac{6G_h}{h} \right\}. \]
Using Chebyshev's inequality and \eqref{equn_step_4_estimate_1}, we obtain
\[ \mathcal{L}^1 (S_1) \leq \frac{\int_0^{h/2} \mathcal{A}^X (E_t)^2 \dt}{\frac{6 \mathcal{A}_h}{h}} \leq \frac{h}{6} \quad \text{and} \quad \mathcal{L}^1 (S_2) \leq \frac{\int_0^{h/2} G(t) \dt}{\frac{6G_h}{h}} \leq \frac{h}{6} \]
so that $\mathcal{L}^1 (S_1 \cup S_2) \leq \mathcal{L}^1 (S_1) + \mathcal{L}^1 (S_2) \leq \frac{h}{3} < \frac{h}{2}$. Therefore, there exists $\tau_0 \in S \setminus (S_1 \cup S_2)$ and we fix such a $\tau_0$. Consequently, for this choice of $\tau_0$,
\[ \mathcal{A}^X (E_{\tau_0}) \leq c h^{-1/2} \mathcal{A}_h^{1/2} \quad \text{and} \quad G(\tau_0) \leq c h^{-1} G_h \leq c h^{-1-\abs{p-2}} \delta_{\mathrm{PS}} (u), \text{ by } \eqref{equn_step_4_estimate_2}.\]
Therefore, the estimate \eqref{equn_after_step_3} further simplifies to
\begin{align}\label{equn_after_step_4}
    &\min_{\pm} \inf_{x_0 \in \sr^n} \int_{\sr^n} \abs{u(x) \pm u^*(x+x_0)} \dx \nonumber\\
    \leq\ &c \left[ h^{1/p'} + h^{-1/2} \mathcal{A}_h^{1/2} + h^{-1 - \frac{\abs{p-2}}{2}} \delta_{\mathrm{PS}} (u)^{1/2} + h^{-5/4} \mathcal{A}_h^{1/4} + h^{-3/4} \mathcal{A}_h^{1/4} \right] \nonumber\\
    \leq\ &c \left[ h^{1/p'} + h^{-1/2} \mathcal{A}_h^{1/2} + h^{-5/4} \mathcal{A}_h^{1/4} + h^{-1 - \frac{\abs{p-2}}{2}} \delta_{\mathrm{PS}} (u)^{1/2}  \right],
\end{align}
where $h \in (0,1)$ is yet to be chosen.

\medskip

Although the steps 3 and 4 are carried under the condition $h < t_h$ which led us to the above estimate \eqref{equn_after_step_4}, in view of \eqref{equn_h_geq_th_case} and as all the terms on the RHS of \eqref{equn_after_step_4} are non-negative, the estimate \eqref{equn_after_step_4} holds irrespective of the relation between $h$ and $t_h$. We now estimate the term $\mathcal{A}_h$ and choose a suitable $h\in (0,1)$.

\medskip

\noindent\textbf{Step 5:} By Lemma \ref{lemma_most_level_sets_are_nearly_balls}, there exists $\alpha>0$ and $\beta \in (0,1)$, depending only on $n$, $p$ and $s$, such that
\[ \mathcal{A}_h \leq c h^{-\alpha} \delta_{\mathrm{PS}} (u)^{\beta}, \text{ for all } h\in (0,1). \]
Substituting in \eqref{equn_after_step_4}, we obtain
\begin{multline*}
    \min_{\pm} \inf_{x_0 \in \sr^n} \int_{\sr^n} \abs{u(x) \pm u^*(x+x_0)} \dx\\
    \leq c \left[ h^{1/p'} + h^{- \frac{\alpha + 1}{2}} \delta_{\mathrm{PS}} (u)^{\frac{\beta}{2}} + h^{- \frac{\alpha + 5}{4}} \delta_{\mathrm{PS}} (u)^{\frac{\beta}{4}} + h^{-1 - \frac{\abs{p-2}}{2}} \delta_{\mathrm{PS}} (u)^{\frac{1}{2}} \right].
\end{multline*}
Let $\alpha_0 := \max \left\{ \frac{\alpha + 1}{2},\ \frac{\alpha + 5}{4},\ 1 + \frac{\abs{p-2}}{2} \right\}$ and $\beta_0 := \min \left\{ \frac{\beta}{2},\ \frac{\beta}{4},\ \frac{1}{2} \right\}$. Then both $\alpha_0$ and $\beta_0$ are constants depending only on $n$, $p$ and $s$, $\alpha_0 \geq 1$, $\beta_0 \leq \frac{1}{2}$ and
\begin{equation*}
    \min_{\pm} \inf_{x_0 \in \sr^n} \int_{\sr^n} \abs{u(x) \pm u^*(x+x_0)} \dx \leq c \left[ h^{1/p'} + h^{- \alpha_0} \delta_{\mathrm{PS}} (u)^{\beta_0} \right].
\end{equation*}
Finally, choosing $\displaystyle h= \delta_{\mathrm{PS}} (u)^{\frac{\beta_0}{2\alpha_0}} \in (0,1)$, we arrive at
\begin{equation}\label{equn_final_estimate_under_normalization}
    \min_{\pm} \inf_{x_0 \in \sr^n} \int_{\sr^n} \abs{u(x) \pm u^*(x+x_0)} \dx \leq c \left[ \delta_{\mathrm{PS}} (u)^{\frac{\beta_0}{2\alpha_0 p'}} + \delta_{\mathrm{PS}} (u)^{\frac{\beta_0}{2}} \right] \leq C \delta_{\mathrm{PS}} (u)^{\gamma},
\end{equation}
where $C= C(n,p,s) > 0$ and $\gamma = \min \left\{ \frac{\beta_0}{2\alpha_0 p'},\ \frac{\beta_0}{2} \right\} = \frac{\beta_0}{2\alpha_0 p'}$ as $\alpha_0$, $p' \geq 1$.

\medskip

This proves Theorem \ref{theorem_polya_szego_stability} for all $u \in \wsp$ satisfying the additional normalization \eqref{equn_normalization_for_polya_szego}. Now, let $u\ 
(\not\equiv 0)$ be any function in $\wsp$ satisfying only \eqref{finite_measure_condition}. By normalizing and rescaling $u$, we first produce a function $\tilde{u}$ which satisfies \eqref{equn_normalization_for_polya_szego}. To this end, we set
\[ \tilde{u}(x): = a u\left( \frac{x}{b} \right),\ x\in \sr^n, \]
where $a,b > 0$ are real numbers, to be chosen appropriately. Clearly, $\tilde{u} \in \wsp$ and satisfies \eqref{finite_measure_condition}. As a result, $\tilde{u}^* \in \wsp$. Let
\[ M_1 = \m{ \left\{ \abs{u} >0 \right\}} \quad \text{and} \quad M_2 = \seminorm{u^*}. \]
A simple calculation then directs us to the following choice for $a$ and $b$:
\[ a= \frac{1}{M_1^{\frac{s}{n} -\frac{1}{p}} M_2} \quad \text{and} \quad b= \frac{1}{M_1^{\frac{1}{n}}}. \]
Next, since $\tilde{u}$ satisfies \eqref{equn_normalization_for_polya_szego}, estimate \eqref{equn_pz_proof_main_claim} holds for $\tilde{u}$, that is,
\[ \min_{\pm} \inf_{x_0 \in \sr^n} \int_{\sr^n} \abs{\tilde{u}(x) \pm \tilde{u}^*(x+x_0)} \dx \leq C \delta_{\mathrm{PS}} (\tilde{u})^{\gamma}, \]
where $C$ and $\gamma$ depend only on $n$, $s$ and $p$. On simplification, this yields
\[ \min_{\pm} \inf_{x_{0}\in \sr^n}\ \int_{\sr^n} \abs{u(x)\pm u^*(x + x_{0})} \dx \leq C\ \m{ \left\{ \abs{u} > 0 \right\}}^{1-\frac{1}{p}+\frac{s}{n}} \seminorm{u^*}\ \mathcal{D}_{\mathrm{PS}} (u)^{\gamma}. \]

Finally, if $u \geq 0$, we always have
\begin{equation*}
    \norm{u - u^*(\cdot + x_0)}_{L^1(\Rn)} \leq \norm{u}_{L^1(\Rn)} + \norm{u^*}_{L^1(\Rn)} = \norm{u + u^*(\cdot + x_0)}_{L^1(\Rn)},
\end{equation*}
from which \eqref{equn_polya_szego_stability_estimate_plus} becomes evident. This completes the proof.\hfill\qed

\begin{remark}\label{gamma}
    Here, we obtain $\gamma = \frac{\beta_0}{2\alpha_0 p'} \leq \frac{\beta_0}{2} \leq \frac{1}{4}$.
\end{remark}


\section{Stability of Nonlocal Faber-Krahn Inequality}\label{section_faber_krahn}

In this section, we establish the second main result of this paper, namely the quantitative stability of the Faber-Krahn inequality. We begin with deducing some necessary lemmas which will be useful for the proof.

\subsection{Auxiliary Lemmas}

As described in Section \ref{subsection_strategy_and_novelty}, an important step is the ``propagation of asymmetry" from the level sets of a minimizer to that of the whole domain $\Om$. To this end, we derive the following lemma.

\begin{lemma}\label{lemma_fk_asymmetry_transfer}
    Let $\Om \subset \sr^n$ be a measurable set with $0< \m{\Om} < \infty$. Suppose that $E \subset \Om$ is measurable and $B \subset \sr^n$ is a ball with $\m{E} = \m{B}$. Then
    \begin{equation}\label{equn_fk_asymmetry_transfer}
        \mathcal{A}(\Om) \leq \frac{\m{E\ \Delta\ B}}{\m{\Om}} + 2\ \frac{\m{\Om \setminus E}}{\m{\Om}}.
    \end{equation}
\end{lemma}

\begin{proof}
    Let $z$ be the center of $B$ and $\widetilde B:= z+\Omega^*$ be the concentric ball with
    \[ \m{\widetilde B} = \m{\Omega} \geq \m{E} = \m{B}. \]
    Thus $B \subset \widetilde B$. Now, by Definition \ref{def:asym},
    \begin{equation}\label{equn_fk_asymmetry_transfer_1}
        \Asym(\Omega) \m{\Omega} \leq \m{\Omega\ \Delta\ \widetilde B}.
    \end{equation}
    Using the triangle inequality for symmetric difference of sets, we get
    \begin{equation}\label{equn_fk_asymmetry_transfer_2}
        \m{\Omega\ \Delta\ \widetilde B} \leq \m{\Omega\ \Delta\ B} + \m{B\ \Delta\ \widetilde B}.
    \end{equation}
    Since $E\subset\Omega$, we have
    \begin{equation*}
        (\Omega \setminus B) \subset (E \setminus B) \cup (\Omega \setminus E) \quad \text{and} \quad (B \setminus \Omega) \subset (B\setminus E),
    \end{equation*}
    and therefore,
    \begin{equation}\label{equn_fk_asymmetry_transfer_3}
        \m{\Omega\ \Delta\ B} \leq \m{E \setminus B} + \m{\Omega \setminus E} + \m{B \setminus E} = \m{E\ \Delta\ B} + \m{\Omega \setminus E}.
    \end{equation}
    Again, since $B$ and $\widetilde B$ are concentric balls with $B \subset \widetilde B$ and by our assumption, $\m{E} = \m{B}$, we get
    \begin{equation}\label{equn_fk_asymmetry_transfer_4}
        \m{B\ \Delta\ \widetilde B} = \m{\widetilde B} -\m{B} = \m{\Omega} - \m{E} = \m{\Omega \setminus E},
    \end{equation}
    where the last equality uses $E\subset\Omega$. Combining \eqref{equn_fk_asymmetry_transfer_1}, \eqref{equn_fk_asymmetry_transfer_2}, \eqref{equn_fk_asymmetry_transfer_3} and \eqref{equn_fk_asymmetry_transfer_4}, we obtain the desired result \eqref{equn_fk_asymmetry_transfer}.
\end{proof}

The next two lemmas, although very simple, we record for future purpose.

\begin{lemma}\label{lemma_mean_value_fk}
    Let $T > 0$ and let $g: (0,T) \to [0,\infty)$ be a measurable function with $\int_{0}^{T} g \dt < \infty$. Then there exists $t^* \in (0, T)$ such that
    \begin{equation*}
        g(t^*) \leq \frac{1}{T} \int_{0}^{T} g(t) \dt.
    \end{equation*}
\end{lemma}

\begin{proof}
    Let $M:= \frac{1}{T} \int_0^T g(t) \dt$ and define $S:= \left\{ t \in (0,T): g(t) \leq M \right\}$. Suppose, for contradiction, that $\abs{S} = 0$. Then $g- M > 0$ a.e., while $\int_0^T (g - M) \dt = 0$, which is a contradiction. Hence, $|S| \not= 0$ or, in other words, $S \not= \emptyset$ and $t^* \in S$ serves the purpose.
\end{proof}

\begin{lemma}\label{lemma_fk_algebraic_inequalities}
    \begin{enumerate}[label=\textup{(\alph*)}]
        \item For $q\geq1$ and any $a \geq 0$ and $b > 0$,
        \[a^q \leq \left((a-b)^+ \right)^q + q b a^{q-1}. \]

        \item For any $\zeta \in (0,1)$ and $\alpha > 0$,
        \[ 1 - \zeta^\alpha \leq \max{\{1, \alpha\}} (1-\zeta). \]
    \end{enumerate}
\end{lemma}

\begin{proof}
    (a) Since $q \geq 1$, if $a \leq b$, we have
    \[a^q \leq qa^q \leq qa^{q-1} \min{\{a,b\}} \leq qba^{q-1} = \left((a-b)^+ \right)^q + q b a^{q-1}.\]
    On the other hand, if $a > b$, by mean value theorem, there exists $\zeta \in (a-b,\ a)$ such that
    \[ a^q = (a-b)^q + qb \zeta^{q-1} \leq \left((a-b)^+ \right)^q + qba^{q-1}, \text{ as } q \geq 1. \]

    \medskip

    \noindent (b) If $\alpha \geq 1$, by mean value theorem, there exists $\xi \in (\zeta, 1)$ such that
    \[ 1 - \zeta^\alpha = \alpha \xi^{\alpha - 1} (1 -\zeta) \leq \alpha (1 - \zeta). \]
    Also, if $0 < \alpha < 1$, then $1 - \zeta^\alpha \leq 1 - \zeta$. Thus, for any $\alpha > 0$, we have $1 - \zeta^\alpha \leq \max{\{1, \alpha\}} (1 - \zeta)$.
\end{proof}

Next, we present another key result for the proof of Theorem \ref{theorem_stability_nonlocal_faber_krahn}.

\begin{lemma}\label{lemma_fk_main_lemma}
    Let $1\leq q < p_s^*$ and $\Om \subset \sr^n$ be a measurable set with $0< \m{\Om} < \infty$. If $u \in \Dsp (\Om)$, $u \geq 0$, satisfies
    \begin{equation*}
        \norm{u}_q = 1 \quad \text{and} \quad \seminorm{u}^p \leq (1 + \eta) \lambda_{s,p,q} (\Om^*), \text{ for some } \eta>0,
    \end{equation*}
    then for every $t>0$, there holds
    \begin{equation*}
        \frac{\m{\Om \setminus E_t}}{\m{\Om}} \leq \left( 1 + \frac{1}{\kappa} \right) \left( \max{ \{p, q \}} t \m{\Om}^{1/q} + \eta \right),
    \end{equation*}
    where $\kappa:= \frac{p}{q} - 1 + \frac{sp}{n}$ and $E_t = \{ u > t \}$ denotes the level set of $u$.
\end{lemma}

\begin{proof}
    Observe that if $\max{ \{p, q \}} t \m{\Om}^{1/q} \geq 1$, the conclusion follows directly, as
    \begin{equation*}
        \frac{\m{\Om \setminus E_t}}{\m{\Om}} \leq 1 < \left( 1 + \frac{1}{\kappa} \right) \leq \left( 1 + \frac{1}{\kappa} \right) \left( \max{ \{p, q \}} t \m{\Om}^{1/q} + \eta \right), \text{ since } \eta > 0.
    \end{equation*}
    Thus, we now consider the case when $\max{ \{p, q \}} t \m{\Om}^{1/q} < 1$.

    Define $u_t := (u-t)^+$, for $t>0$. Clearly, $u_t \in \Dsp (\Om)$.
    Using Lemma \ref{lemma_fk_algebraic_inequalities}~(a) with $a = u(x)$ and $b=t$, followed by integrating over $\sr^n$ and by H\"older's inequality, we get
    \begin{equation*}
        1= \norm{u}_q^q \leq \norm{u_t}_q^q + q t \int_{\Om} u^{q-1} \dx \leq \norm{u_t}_q^q + q t \norm{u}^{q-1}_q \m{\Om}^{1/q} = \norm{u_t}_q^q + q t \m{\Om}^{1/q}.
    \end{equation*}
    Further, applying Lemma \ref{lemma_fk_algebraic_inequalities}~(b) with $\zeta = 1 - q t \m{\Om}^{1/q} \in (0,1)$ and $\alpha = \frac{p}{q}$ and simplifying, we obtain
    \begin{equation}\label{equn_fk_main_lemma_1}
        \norm{u_t}_q^p \geq \left( 1 - q t \m{\Om}^{1/q} \right)^{p/q} \geq 1 - \max{\left\{ 1, \frac{p}{q} \right\}} q t \m{\Om}^{1/q} > 0.
    \end{equation}
    Since $\Om^*$ is a ball with $\m{\Om^*} = \m{\Om}$ and by \eqref{equn_fk_main_lemma_1}, $0 < \m{E_t} \leq \m{\Om} < \infty$, applying the Faber-Krahn inequality from Theorem  \ref{general nonlocal Faber Krahn} for the sets $E_t$ and $\Om^*$, we obtain
    \begin{equation}\label{equn_fk_main_lemma_2}
        \lambda_{s,p,q} (\Om^*) \m{\Om}^{\kappa} \leq \lambda_{s,p,q} (E_t) \m{E_t}^{\kappa} \leq \frac{\seminorm{u_t}^p}{\norm{u_t}_q^p}\ \m{E_t}^{\kappa} \leq \frac{\seminorm{u}^p}{\norm{u_t}_q^p}\ \m{E_t}^{\kappa},
    \end{equation}
    where the last inequality follows from the fact that $\seminorm{u_t} \leq \seminorm{u}$ as $|u_t (x) - u_t (y)| \leq |u(x) - u(y)|$, for any $x,y \in \sr^n$. Therefore, using \eqref{equn_fk_main_lemma_1} and our assumption that $\seminorm{u}^p \leq (1 + \eta) \lambda_{s,p,q} (\Om^*)$, it follows from \eqref{equn_fk_main_lemma_2} that
    \begin{equation*}
        \frac{\m{E_t}}{\m{\Om}} \geq \left( \frac{\norm{u_t}_q^p}{\seminorm{u}^p}\ \lambda_{s,p,q} (\Om^*) \right)^{1/\kappa} \geq \left( 1 - \max{\left\{ 1, \frac{p}{q} \right\}} q t \m{\Om}^{1/q} \right)^{1/\kappa} ( 1 + \eta)^{-1/\kappa} =: \tilde{\zeta}^{1/\kappa} \text{ (say)}.
    \end{equation*}
    Then $\tilde{\zeta} \in (0,1)$ and
    \begin{equation*}
        1 - \tilde{\zeta} = \frac{\max{\left\{ 1, \frac{p}{q} \right\}} q t \m{\Om}^{1/q} + \eta}{1 + \eta} \leq \max{\left\{ 1, \frac{p}{q} \right\}} q t \m{\Om}^{1/q} + \eta.
    \end{equation*}
    Consequently, as $E_t \subset \Om$ and using Lemma \ref{lemma_fk_algebraic_inequalities}~(b) for $\zeta = \tilde{\zeta}$ and $\alpha = \frac{1}{\kappa}$, we obtain
    \begin{align*}
        \frac{\m{\Om \setminus E_t}}{\m{\Om}} = 1 - \frac{\m{E_t}}{\m{\Om}} &\leq 1 - \tilde{\zeta}^{1/\kappa} \leq \max{\left\{1, \frac{1}{\kappa}\right\}} (1-\tilde{\zeta}) \\
        &\leq \left( 1 + \frac{1}{\kappa} \right) \left( \max{\left\{ 1, \frac{p}{q} \right\}} q t \m{\Om}^{1/q} + \eta \right)\\
        &\leq \left( 1 + \frac{1}{\kappa} \right) \left( \max{\left\{ p, q \right\}} t \m{\Om}^{1/q} + \eta \right)
    \end{align*}
    and this completes the proof.
\end{proof}

\subsection{Proof of Theorem \ref{theorem_stability_nonlocal_faber_krahn}}

Now, we are ready to present the proof of Theorem \ref{theorem_stability_nonlocal_faber_krahn}.

\medskip

We first note that if $\mathcal{D}_{\rm FK}(\Omega) \geq 1$, then
\begin{equation*}
    \mathcal{A}(\Om) \leq 2 \leq 2\ \mathcal{D}_{\rm FK}(\Omega)^{\gamma/2}, \text{ for any } \gamma > 0,
\end{equation*}
and the conclusion of Theorem \ref{theorem_stability_nonlocal_faber_krahn} follows trivially. Now, we consider the case $\mathcal{D}_{\rm FK}(\Omega) < 1$. 

\medskip

\noindent \textbf{Step 1:} Take $\eta \in \left( \mathcal{D}_{\rm FK}(\Omega), 1\right)$ so that
\begin{equation}\label{equn_fk_main_lemma_condition}
    \lambda_{s,p,q}(\Om) = \left( 1 + \mathcal{D}_{\rm FK}(\Omega) \right) \lambda_{s,p,q} (\Om^*) < ( 1 + \eta ) \lambda_{s,p,q} (\Om^*).
\end{equation}
Thus, by definition of $\lambda_{s,p,q} (\Om)$, there exists $u \in \Dsp (\Om)$, $u \geq 0$, $\norm{u}_q = 1$ such that
\begin{equation}\label{equn_fk_almost_minimizer_of_eigenvalue}
    \seminorm{u}^p \leq ( 1 + \eta) \lambda_{s,p,q} (\Om^*).
\end{equation}
Then $u^* \in \Dsp (\Om^*)$ and since $\norm{u}_q = \norm{u^*}_q$, we also have
\begin{equation*}
    \lambda_{s,p,q} (\Om^*) \leq  \seminorm{u^*}^p.
\end{equation*}
As a result, for the normalized \pz deficit of $u$, we have
\begin{equation}\label{equn_u_with_small_ps_deficit}
    \mathcal{D}_{\rm PS} (u) = \frac{\seminorm{u}^p}{\seminorm{u^*}^p} - 1 \leq \eta.
\end{equation}
Since $u$ is non-negative and $\m{\{ u > 0\}} \leq \m{\Om} < +\infty$, applying Theorem \ref{theorem_polya_szego_stability}, we obtain positive constants $c_1$ and $\gamma$, depending only on $n$, $p$ and $s$, such that
\begin{equation}\label{equn_fk_after_ps_1}
    \inf_{x_0 \in \sr^n} \norm{u - u^* (\cdot + x_0)}_{L^1 (\sr^n)} \leq c_1\ \m{\Om}^{1 - \frac{1}{p} + \frac{s}{n}} \seminorm{u^*}\ \eta^{\gamma}.
\end{equation}
Further, from the nonlocal \pz inequality and \eqref{equn_fk_almost_minimizer_of_eigenvalue}, we get
\begin{equation*}
    \seminorm{u^*} \leq \seminorm{u} \leq ( 1 + \eta)^{1/p} \left( \om_n^{\kappa} \lambda_{s,p,q} (B_1) \right)^{1/p} \m{\Om}^{-\kappa/p} = c_2(n,p,s,q)\ \m{\Om}^{-\kappa/p},
\end{equation*}
where $\kappa:= \frac{p}{q} - 1 + \frac{sp}{n}$ and we have used that $\eta < 1$ and $\lambda_{s,p,q} (\Om^*) = \om_n^{\kappa} \m{\Om}^{-\kappa} \lambda_{s,p,q} (B_1) $, by scaling. Therefore, \eqref{equn_fk_after_ps_1} simplifies to
\begin{equation}\label{equn_fk_after_ps_2}
    \inf_{x_0 \in \sr^n} \norm{u - u^* (\cdot + x_0)}_{L^1 (\sr^n)} \leq c_3(n,p,s,q)\ \m{\Om}^{1 - \frac{1}{q}}\ \eta^{\gamma}.
\end{equation}
Now, note that the infimum on the LHS of \eqref{equn_fk_after_ps_2} is attained. Indeed, the map $x \mapsto \|u - $ $u^* (\cdot + x) \|_{L^1 (\sr^n)}$ is continuous and $\norm{u - u^* (\cdot + x)}_{L^1 (\sr^n)} \leq 2 \norm{u}_{L^1 (\sr^n)}$ with $\norm{u - u^* (\cdot + x)}_{L^1 (\sr^n)} \to 2 \norm{u}_{L^1 (\sr^n)}$ as $\norm{x} \to \infty$. Hence, there exists $x_0 \in \sr^n$ for which the infimum on the LHS of \eqref{equn_fk_after_ps_2} is attained. Define $v:= u^* ( \cdot + x_0)$. Then \eqref{equn_fk_after_ps_2} can be rewritten as
\begin{equation}\label{equn_fk_after_ps_3}
    \norm{u - v}_{L^1 (\sr^n)} \leq c_3(n,p,s,q)\ \m{\Om}^{1 - \frac{1}{q}}\ \eta^{\gamma}.
\end{equation}
Moreover, defining $E_t := \{ u>t \}$ and $F_t := \{v > t\}$, by the translation invariance of Lebesgue measure, we have
\begin{equation}\label{equn_fk_u_v_level_sets}
    \m{F_t} = \m{\{v>t\}} = \m{\{u^* >t \} } = \m{\{u>t\}} = \m{E_t}, \text{ for any } t>0.\nonumber
\end{equation}

\medskip

\noindent \textbf{Step 2:} Applying Lemma \ref{lemma_fk_asymmetry_transfer} for the sets $E_t$ and $F_t$, we obtain that
\begin{equation}\label{equn_fk_asymmetry_splitting}
    \mathcal{A}(\Om) \leq \frac{\m{E_t\ \Delta\ F_t}}{\m{\Om}} + 2 \frac{\m{\Om \setminus E_t}}{\m{\Om}}, \text{ for any } t>0.
\end{equation}
Now, to estimate the first term on the RHS of \eqref{equn_fk_asymmetry_splitting}, we consider the function
\begin{equation*}
    g(t):= \m{E_t\ \Delta\ F_t} = \m{ \{u>t\}\ \Delta \{v>t\} },\ t \in (0, T),
\end{equation*}
where $T>0$ is to be chosen later. By Lemma \ref{lemma_mean_value_fk}, there exists $t^* \in (0,T)$ such that
\begin{equation}\label{equn_fk_t^*}
    g(t^*) \leq \frac{1}{T} \int_0^T g(t) \dt \leq \frac{1}{T} \int_0^\infty g(t) \dt = \frac{1}{T} \norm{u-v}_{L^1 (\sr^n)},\nonumber
\end{equation}
where the last equality follows from the layer-cake lemma (Lemma \ref{lemma_layer_cake}). Combining with \eqref{equn_fk_after_ps_3}, we thus have the following estimate for the first term on the RHS of \eqref{equn_fk_asymmetry_splitting} for $t=t^*$
\begin{equation}\label{equn_fk_asymmetry_estimate_1}
    \frac{\m{E_{t^*}\ \Delta\ F_{t^*}}}{\m{\Om}} = \frac{g(t^*)}{\m{\Om}} \leq \frac{c_3 (n,p,s,q)}{T\ \m{\Om}^{1/q}}\ \eta^\gamma.
\end{equation}
Next, in view of \eqref{equn_fk_main_lemma_condition}, from Lemma \ref{lemma_fk_main_lemma}, it follows that
\begin{equation}\label{equn_fk_asymmetry_estimate_2}
    \frac{\m{\Om \setminus E_{t^*}}}{\m{\Om}} \leq \left( 1 + \frac{1}{\kappa} \right) \left( \max{ \{p, q \}}t^* \m{\Om}^{1/q} + \eta \right).
\end{equation}
Substituting the estimates \eqref{equn_fk_asymmetry_estimate_1} and \eqref{equn_fk_asymmetry_estimate_2} in \eqref{equn_fk_asymmetry_splitting} for $t=t^*$ and taking $\eta \to \mathcal{D}_{\rm FK} (\Om)$, we obtain
\begin{equation}\label{equn_fk_asymmetry_estimate_combined}
    \mathcal{A}(\Om) \leq \frac{c_3 (n,p,s,q)}{T\ \m{\Om}^{1/q}}\ \mathcal{D}_{\rm FK} (\Om)^\gamma + 2 \left( 1 + \frac{1}{\kappa} \right) \left( \max{ \{p, q \}} T \m{\Om}^{1/q} + \mathcal{D}_{\rm FK} (\Om) \right), \text{ for any } T>0.
\end{equation}

Therefore, if $\mathcal{D}_{\rm FK} (\Om) = 0$, taking $T \to 0$ in \eqref{equn_fk_asymmetry_estimate_combined}, we get $\mathcal{A}(\Om) = 0$. On the other hand, if $\mathcal{D}_{\rm FK} (\Om) > 0$, we choose
\begin{equation*}
    T = \m{\Om}^{-1/q} \mathcal{D}_{\rm FK} (\Om)^{\gamma/2} > 0.
\end{equation*}
Consequently, as $\mathcal{D}_{\rm FK} (\Om) < 1$, and $\gamma < 2$ from Remark \ref{gamma}, \eqref{equn_fk_asymmetry_estimate_combined} reduces to
\begin{equation*}
    \mathcal{A}(\Om) \leq \left[c_3(n,p,s,q) + 2 \left( 1 + \frac{1}{\kappa} \right) \left( p + q + 1 \right) \right] \mathcal{D}_{\rm FK}(\Om)^{\gamma/2} = C\ \mathcal{D}_{\rm FK}(\Om)^{\gamma/2},
\end{equation*}
where the constant $C >0$ depends only on $n$, $p$, $s$ and $q$. This completes the proof.\hfill\qed

\medskip

As a consequence of Theorem \ref{theorem_stability_nonlocal_faber_krahn} in the case $q=1$, we now derive the quantitative stability of the nonlocal Saint-Venant inequality for any $1<p<\infty$.

\medskip

\noindent\textbf{Proof of Corollary \ref{general nonlocal Saint-Venant stability}}: For any open set $E$ with finite measure, let us define
\begin{equation*}
    \mathfrak{t}(E) := \frac{\mathcal{T}_{s,p}(E)}{\m{E}^{1 + \frac{sp}{n(p-1)}}} \quad \text{and} \quad \mathcal{D}_{\rm SV}(\Om) := \frac{\mathfrak{t}(B) - \mathfrak{t}(\Om)}{\mathfrak{t}(B)} \in [0,1).
\end{equation*}
We will show that there exists $C=C(n,p,s)>0$ such that
\begin{equation}\label{sv_stability_with_t}
    \mathfrak{t}(B) - \mathfrak{t}(\Om) \geq\ C\ \mathcal A(\Omega)^{2/\gamma},\nonumber
\end{equation}
where $B$ is any ball in $\sr^n$ and $\gamma = \gamma(n,p,s) > 0$ is as in Theorem \ref{theorem_polya_szego_stability}.

Since $\lambda_{s,p,1}(\Om) = \mathcal{T}_{s,p}(\Om)^{-(p-1)}$, the quantitative Faber-Krahn inequality (Theorem \ref{theorem_stability_nonlocal_faber_krahn}) with $q=1$ gives
\begin{equation*}
    c_1(n,p,s)\ \mathcal{A}(\Om)^{2/\gamma} \leq \left( \frac{\mathfrak{t}(B)}{\mathfrak{t}(\Om)} \right)^{p-1} - 1 = \left( 1 - \mathcal{D}_{\rm SV} (\Om) \right)^{-(p-1)} - 1.
\end{equation*}
On simplification and using $\mathcal{A}(\Om) \leq 2$, we obtain
\begin{equation}\label{equn_sv}
    1 - \left( 1 - \mathcal{D}_{\rm SV} (\Om) \right)^{p-1} \geq \frac{c_1 \mathcal{A}(\Om)^{2/\gamma}}{1 + c_1 \mathcal{A}(\Om)^{2/\gamma}} \geq c_2(n,p,s)\ \mathcal{A}(\Om)^{2/\gamma}.
\end{equation}
Clearly, when $\mathcal{D}_{\rm SV} (\Om) = 0$, we get $\mathcal{A}(\Om) = 0$. Otherwise, when $\mathcal{D}_{\rm SV} (\Om) \in (0,1)$, applying Lemma \ref{lemma_fk_algebraic_inequalities}~(b) with $\zeta = 1 - \mathcal{D}_{\rm SV} (\Om) \in (0,1)$ and $\alpha = p-1$, we get
\begin{equation*}
    \mathcal{D}_{\rm SV}(\Om) \geq \frac{1}{\max{ \{ 1, p-1\}}} \left( 1 - \left( 1 - \mathcal{D}_{\rm SV} (\Om) \right)^{p-1} \right) \geq c_3(n,p,s)\ \mathcal{A}(\Om)^{2/\gamma}, \text{ by } \eqref{equn_sv}.
\end{equation*}
Consequently, since $\mathfrak{t}(B)$ depends only on $n$, $p$ and $s$, we obtain
\begin{equation*}
    \mathfrak{t}(B) - \mathfrak{t}(\Om) = \mathcal{D}_{\rm SV}(\Om)\ \mathfrak{t}(B) \geq C(n,p,s)\ \mathcal{A}(\Om)^{2/\gamma}
\end{equation*}
and this completes the proof.\hfill\qed


\section{Stability of Nonlocal Gidas-Ni-Nirenberg-type Symmetry under Domain Perturbation}\label{section_radial_symmetry}

In this section, we consider the following Dirichlet problem
\begin{equation}\tag{$P$}
    \left.
    \begin{aligned}
        \ps u &= f(u) &&\text{in } \Om\\
        u &> 0 &&\text{in } \Om\\
        u &= 0 &&\text{in } \bdry
    \end{aligned}
    \right\}
\end{equation}
where $n \geq 2$, $1 < p < \infty$, $s \in (0,1)$, $f : [0,\infty) \to \sr$ is a non-negative continuous function and $\Om \subset \sr^n$ is a bounded open set with Lipschitz boundary.

The natural solution space for \eqref{P} is $\Dsp (\Om)$, which is defined as the completion of $\test$ with respect to the $\wsp$-norm. Since $\Om$ has a Lipschitz boundary, we also have the following identification:
\[ \Dsp (\Om) = \left\{ v \in \wsp : v = 0 \text{ a.e. in } \bdry \right\}. \]

\begin{definition}
    We say that $u \in \Dsp (\Om)$ is a (weak) solution of \eqref{P} if $ess\ inf_K\ u > 0$ for every $K \Subset \Om$ and for all $\varphi \in \test$, there holds
    \begin{equation}\label{symmetry_defn_weak_soln}
        \iint_{\sr^n \times \sr^n} \frac{\abs{ u(x) - u(y)}^{p-2} \left( u(x) - u(y) \right) \left( \varphi (x) - \varphi (y) \right)}{\abs{x-y}^{n+sp}} \dx \dy = \int_{\Om} f\left( u \right) \varphi \dx.
    \end{equation}
\end{definition}
Clearly, if $u \in \Dsp (\Om)$ is a solution of \eqref{P}, then by density \eqref{symmetry_defn_weak_soln} holds for all $\varphi \in \Dsp (\Om)$ as well. The energy functional $J_{\Om} : \Dsp (\Om) \to \sr$ associated with \eqref{P} is given by
\begin{equation}
    \mathcal{J}_{\Om} (v) := \frac{1}{p} \seminorm{v}^p - \int_{\Om} F(v) \dx, \text{ where } F(t):= \int_0^t f(\tau)\ d\tau.
\end{equation}

Now, we establish the quantitative stability result (Theorem \ref{theorem_symmetry_stability}) under the following hypotheses.

\smallskip

\begin{enumerate}
    \item[(A1)] The map $t \mapsto f(t) t^{1-p}$ is monotone on $(0, \infty)$ and one of the following holds:
    \begin{enumerate}
        \item[(A1-a)] the map $t \mapsto f(t) t^{1-p}$ is non-increasing, or

        \item[(A1-b)] the map $t \mapsto f(t) t^{1-p}$ is increasing with $\lim_{t \to 0+} \frac{f(t)}{t^{p-1}} =0$, $\lim_{t \to \infty} \frac{f(t)}{t^{p-1}} = + \infty$ and there exists $C_0 > 0$ such that
        \[ f(t) \leq C_0 \left( 1 + t^r \right), \text{ for all } t \geq 0, \text{ where } r \in \begin{cases}
        \left( p-1, p_s^* -1 \right), \text{ if } sp<n,\\
        \left( p-1, \infty \right), \text{ if } sp \geq n,
        \end{cases}\]
        and $p_s^*$ is the critical fractional Sobolev exponent.
    \end{enumerate}

    \smallskip

    \item[(A2)] Let $u \in \Dsp (\Om) \cap L^{\infty}(\Om)$ be a weak solution of \eqref{P}. In case of (A1-b), we assume, in addition, that $u$ is a least energy solution.
\end{enumerate}

We also recall that
\[ r_{\mathrm{in}} (\Om):= \sup \left\{ r > 0 : \exists\ x \in \Om \text{ such that } B_r(x) \subset \Om \right\}, \]
and the normalized inradius deficit is defined as
\[\mathcal{D}_{\mathrm{in}}(\Om):= \frac{r_{\mathrm{in}} (\Om^*) - r_{\mathrm{in}} (\Om)}{r_{\mathrm{in}} (\Om^*)} = \frac{\rho_{\Om} - r_{\mathrm{in}} (\Om)}{\rho_{\Om}}. \]
Furthermore, throughout this section, we write
\begin{equation*}
    \gamma' := \min \left\{ \gamma,\ 1/p \right\}, \quad M := \norm{u}_\infty \quad \text{and} \quad M_f := \sup_{[0,M]} f,
\end{equation*}
where $\gamma$ is the exponent obtained in Theorem \ref{theorem_polya_szego_stability}. We also note that since $u \in \Dsp (\Om)$, $u^* \in \Dsp (\Om^*)$. Moreover, taking $u$ itself as the test function in the weak formulation of \eqref{P}, we obtain
\begin{equation}\label{equn_bound_seminorm_with_M_and_Mf}
    \seminorm{u^*}^p \leq \seminorm{u}^p = \int_{\Om} f(u) u \dx \leq M M_f \m{\Om}.
\end{equation}

Now, we begin by establishing a variational characterization of the solution $u$ of \eqref{P}, separately under (A1-a) and (A1-b) respectively. In each case, we identify a suitable class of functions and show that $u$ minimizes the energy functional $\mathcal{J}_\Om$ over that class. Also, in the following two subsections, we write $U$ to denote any non-empty bounded open set with Lipschitz boundary.

\subsection{Variational characterization in case (A1-a)}

In this case, we define
\begin{equation*}
    \mathcal{K}_M (U) := \left\{ v\in \Dsp (U) : 0 \leq v \leq M \text{ a.e. in } \sr^n \right\},
\end{equation*}
and we denote the corresponding variational level by
\begin{equation*}
    \mathfrak{m}_1 (U):= \inf_{\mathcal{K}_M (U)} \mathcal{J}_U.
\end{equation*}

Clearly, $u \in \mathcal{K}_M (\Om)$ and $u^* \in \mathcal{K}_M( \Om^*)$. Now, we show that $\mathfrak{m}_1 (U)$ is finite and attained.

\begin{lemma}\label{lemma_infimum_attained_in_case_A1-a}
    Assume (A1-a) and (A2). Then the infimum $\mathfrak{m}_1 (U)$ is finite and attained.
\end{lemma}

\begin{proof}
    Clearly, $\mathcal{K}_M (U)$ is a non-empty, closed and convex subset of $\Dsp (U)$, and hence is weakly closed. Since $F$ is continuous, $\mathcal{J}_U$ is weakly lower semicontinuous on $\mathcal{K}_M (U)$. Moreover, $v \in \Dsp (U)$, we have
    \begin{equation}\label{equn_bounds_coercivity_case_A1_a}
        \abs{\int_U F(v) \dx} \leq M M_f \m{U} \quad \text{so that} \quad \mathcal{J}_U (v) \geq \frac{1}{p} \seminorm{v}^p - M M_f \m{U}.
    \end{equation}
    Thus, $\mathcal{J}_U$ is coercive on $\mathcal{K}_M (U)$. Consequently, $\mathcal{J}_U$ attains the minimum $\mathfrak{m}_1 (U)$ over $\mathcal{K}_M (U)$.
\end{proof}

\begin{remark}
    While defining $\mathcal{K}_M (U)$, the bound $v \leq M$ is taken to make sure that the infimum $\mathfrak{m}_1 (U)$ is finite when $U = \Om^*$. For instance, suppose $\Om$ is not a ball and take $f(t) = \lambda_{s,p} (\Om) t^{p-1}$. Then by the Faber-Krahn inequality $\lambda_{s,p} (\Om^*) < \lambda_{s,p} (\Om)$. If $\phi \in \Dsp (\Om^*)$ be a first eigenfunction in $\Om^*$, then
    \begin{equation*}
        \mathcal{J}_{\Om^*} (t \phi) = \frac{t^p}{p} \seminorm{\phi}^p - \lambda_{s,p} (\Om) \frac{t^p}{p} \int_{\Om^*} \phi^p \dx = \frac{t^p}{p} \left( \lambda_{s,p} (\Om^*) - \lambda_{s,p} (\Om) \right) \norm{\phi}_p^p \to -\infty \text{ as } t \to \infty.
    \end{equation*}
    Hence, $\inf_{\Dsp (\Om^*)} \mathcal{J}_{\Om^*} = -\infty$. However, $\inf_{\mathcal{K}_M (\Om^*)} \mathcal{J}_{\Om^*}$ is finite, by the above Lemma \ref{lemma_infimum_attained_in_case_A1-a}.
\end{remark}

Next, we show that for $U = \Om$, the infimum $\mathfrak{m}_1 (\Om)$ is attained by the solution $u$ of \eqref{P}.

\begin{lemma}\label{lemma_K_M_minimizer}
    Assume (A1-a) and (A2). Then
    \begin{equation*}
        \mathfrak{m}_1 (\Om) = \inf_{\mathcal{K}_M (\Om)} \mathcal{J}_\Om = \mathcal{J}_\Om (u).
    \end{equation*}
\end{lemma}

\begin{proof}
    By Lemma \ref{lemma_infimum_attained_in_case_A1-a}, the infimum $\mathfrak{m}_1 (\Om)$ is attained. Let $v \in \mathcal{K}_M (\Om)$ such that $\mathfrak{m}_1 (\Om) = \mathcal{J}_\Om (v)$. Since $u$ solves \eqref{P}, taking $u$ itself as the test function in \eqref{P}, we get
    \begin{equation}\label{equn_m1_u}
        \seminorm{u}^p = \int_\Om f(u)u \dx.
    \end{equation}
    Again, since $v\geq 0$ and $u > 0$ in $\Om$, taking $\varphi_\varepsilon = \frac{v^p}{(u+\varepsilon)^{p-1}}$, for $\varepsilon > 0$, as test functions in \eqref{P} and applying discrete Picone's inequality \cite[Proposition 4.2]{brasco2014convexity}, we get
    \begin{equation}
        \int_\Om f \left(u \right) \varphi_\varepsilon \dx = \iint_{\sr^n \times \sr^n} \frac{\abs{u(x) - u(y)}^{p-2} (u(x) - u(y)) (\varphi_\varepsilon (x) - \varphi_\varepsilon (y))}{\abs{x-y}^{n+sp}} \dx \dy \leq \seminorm{v}^p. \nonumber
    \end{equation}
    Using Fatou's lemma, we obtain
    \begin{equation}\label{equn_m1_v}
        \int_\Om \frac{f(u)}{u^{p-1}}\ v^p \dx \leq \seminorm{v}^p.
    \end{equation}
    Therefore, from \eqref{equn_m1_u} and \eqref{equn_m1_v}, it follows that
    \begin{equation}\label{equn_m1_u_v}
        \mathcal{J}_\Om (v) - \mathcal{J}_\Om (u) \geq \frac{1}{p} \int_\Om \frac{f(u)}{u^{p-1}}\ \left( v^p - u^p \right) \dx - \int_\Om \left( F(v) - F(u) \right) \dx.
    \end{equation}
    Now, defining $\tilde{F}(t) := F \left( t^{1/p} \right)$, for $t \in [0, M^p]$, we note that $\tilde{F}'(t) = \frac{1}{p} f \left( t^{1/p} \right) t^{(1-p)/p} $, which is non-increasing by our assumption (A1-a). Thus, $\tilde{F}$ is concave on $[0, M^p]$ and hence $\tilde{F}(t_2) - \tilde{F} (t_1) \leq \tilde{F}' (t_1) (t_2 - t_1)$ for any $t_1$, $t_2 \in [0, M^p]$. Consequently,
    \begin{equation}
        \int_\Om \left( F(v) - F(u) \right) \dx = \int_\Om \left( \tilde{F} \left( v^p \right) - \tilde{F} \left( u^p \right) \right) \dx \leq \frac{1}{p} \int_\Om \frac{f(u)}{u^{p-1}} \left( v^p - u^p \right) \dx,
    \end{equation}
    which in turn implies that $\mathcal{J}_\Om (v) \geq \mathcal{J}_\Om (u)$, by \eqref{equn_m1_u_v}. Therefore, since $u \in \mathcal{K}_M (\Om)$, we must have $\mathfrak{m}_1 (\Om) = \mathcal{J}_\Om (v) = \mathcal{J}_\Om (u)$, completing the proof.
\end{proof}

\begin{remark}
    Lemma \ref{lemma_K_M_minimizer} only identifies the variational level $\mathfrak{m}_1 (\Om)$ and does not say anything about the uniqueness of the minimizer. Indeed, the uniqueness of minimizer fails when $f(t) = \lambda_{s,p}(\Om) t^{p-1}$. In this case, $f$ satisfies (A1-a) and $u$ is a first eigenfunction on $\Om$. From the variational characterization of $\lambda_{s,p}(\Om)$, it follows that
    \begin{equation*}
        \mathcal{J}_\Om (v) = \frac{1}{p} \left( \seminorm{v}^p - \lambda_{s,p}(\Om) \norm{v}_p^p \right) \geq 0, \text{ for every } v \in \mathcal{K}_M (\Om),
    \end{equation*}
    and as $\mathcal{J}_\Om (0) = 0$, we get $\mathfrak{m}_1 (\Om) =  \mathcal{J}_\Om (u) = 0$. Moreover, for every $t \in [0,1]$, $tu \in \mathcal{K}_M (\Om)$ and $\mathcal{J}_\Om (tu) = t^p \mathcal{J}_\Om (u) = 0$. Thus, every $tu$ with $t \in [0,1]$ minimizes $\mathcal{J}_\Om$ over $\mathcal{K}_M (\Om)$.
\end{remark}

\subsection{Variational characterization in case (A1-b)}

Under (A1-b), we derive the variational characterization of $u$ through the Nehari manifold and fibering map analysis. We refer to Szulkin-Weth \cite{szulkinweth2010book} for details. Since $\lim_{t \to 0+} \frac{f(t)}{t^{p-1}} =0$, we have $f(0) = 0$ and we extend $f$ to whole $\sr$ via odd reflection, i.e., $f(-t) = - f(t)$ for all $t>0$. Then the extended function $f$ is continuous on $\sr$ and the map $t \mapsto \frac{f(t)}{|t|^{p-1}}$ is increasing on $\sr$. Now, we consider the Nehari manifold
\begin{equation*}
    \mathcal{N}(U) := \left\{ v \in \Dsp (U) \setminus \{0\} : \seminorm{v}^p = \int_{U} f(v)v \dx \right\}.
\end{equation*}
Clearly, if $u$ is a weak solution of \eqref{P}, then $u \in \mathcal{N}(\Om)$. For $v\in \Dsp (U) \setminus \{0\}$, the associated fibering map $\psi_v : \sr^+ \to \sr$ is given by
\begin{equation*}
    \psi_v (t) = \mathcal{J}_U (tv),\ t>0.
\end{equation*}
Then $\psi_v$ is a $C^1$-function and since $f$ is an odd function,
\begin{equation*}
    \psi_v'(t) = t^{p-1} \left( \seminorm{v}^{p} - \int_U \frac{f(t|v|)}{(t|v|)^{p-1}}\ |v|^{p} \dx \right).
\end{equation*}
Now, the map $t \mapsto \int_U \frac{f(t|v|)}{(t|v|)^{p-1}}\ |v|^{p} \dx$ is increasing, continuous, goes to $0$ as $t \to 0+$ and to $+\infty$ as $t \to +\infty$. Thus, the fibering map $\psi_v$ has a unique critical point $t_v > 0$, which is its global maximum. Consequently, $t_v v \in \mathcal N(U)$ so that $\mathcal N(U) \not= \emptyset$ and for every $v \in \mathcal N(U)$, we have
\begin{equation}\label{fibering_map_critical_point}
    \mathcal{J}_U (v) = \max_{t>0}\ \mathcal{J}_U (tv) = \max_{t>0}\ \psi_v (t).
\end{equation}
Next, we define the variational level by
\begin{equation*}
    \mathfrak{m}_2 (U):= \inf_{\mathcal{N} (U)} \mathcal{J}_U.
\end{equation*}

\begin{remark}\label{remark_nehari_non-negative}
    Note that for defining $\mathfrak{m}_2 (U)$, it is sufficient to consider only the non-negative functions, that is
    \begin{equation}\label{equn_nehari_minimizer_only_non-negative}
        \inf_{v \in \mathcal{N} (U)} \mathcal{J}_U (v) = \inf_{\substack{v \in \mathcal{N} (U) \\ v \geq 0}} \mathcal{J}_U (v).
    \end{equation}
    Indeed, since $\seminorm{|v|} \leq \seminorm{v}$ and $F$ is an even function, for any $v \in \mathcal{N}(U)$, we have $\mathcal{J}_U (t|v|) \leq \mathcal{J}_U (tv)$, for every $t>0$. Now, there exists $t_{|v|} > 0$ such that $t_{|v|} |v| \in \mathcal{N}(U)$. Then, applying \eqref{fibering_map_critical_point} for the functions $t_{|v|} |v|$ and $v$, we get
    \begin{equation*}
        \mathcal{J}_U \left( t_{|v|} |v| \right) = \max_{t>0} \mathcal{J}_U (t t_{|v|} |v|) = \max_{t>0} \mathcal{J}_U (t|v|) \leq \max_{t>0} \mathcal{J}_U (tv) = \mathcal{J}_U (v).
    \end{equation*}
    Thus, for every $v \in \mathcal{N}(U)$, there exists a non-negative function $t_{|v|} |v| \in \mathcal{N}(U)$ for which $\mathcal{J}_U$ takes the same value and hence \eqref{equn_nehari_minimizer_only_non-negative} follows.
\end{remark}

\begin{lemma}\label{lemma_infimum_finite_in_case_A1-b}
    Assume (A1-b). Then the infimum $\mathfrak{m}_2 (U)$ is finite, non-negative and attained at a critical point of $\mathcal{J}_U$.
\end{lemma}

\begin{proof}
    Clearly, $\mathfrak{m}_2 (U) < + \infty$. Now, since $t \mapsto \frac{f(t)}{t^{p-1}}$ is increasing on $\sr$, for any $t\geq 0$, we have
    \begin{equation*}
        F(t) = \int_0^t f(\tau)\ d\tau = \int_0^t \frac{f(\tau)}{\tau^{p-1}} \tau^{p-1}\ d\tau \leq \frac{f(t)}{t^{p-1}} \int_0^t \tau^{p-1}\ d\tau = \frac{f(t)t}{p}.
    \end{equation*}
    Therefore, if $v \in \mathcal{N}(U)$, $v\geq 0$, the Nehari constraint gives
    \begin{equation*}
        \mathcal{J}_U (v) = \frac{1}{p} \int_U f(v)v \dx - \int_U F(v) \dx \geq 0.
    \end{equation*}
    Consequently, $\mathfrak{m}_2 (U)$ is a finite non-negative real number. Now, if $\{v_n\} \subset \mathcal{N}(U)$ is a minimizing sequence for $\mathfrak{m}_2 (U)$, by \cite[Proposition 14 (a)]{szulkinweth2010book}, $v_n \rightharpoonup v$ as $n \to \infty$, where $v \not\equiv 0$, and there exists $t_v > 0$ such that $t_v v \in \mathcal{N}(U)$ and $\mathcal{J}_U (t_v v) \leq \liminf_{n \to \infty} \mathcal{J}_U (v_n)$. Consequently, $\mathcal{J}_U (t_v v) = \lim_{n \to \infty} \mathcal{J}_U (v_n) = \mathfrak{m}_2 (U)$. Moreover, a careful inspection of the proof of Theorem 13 and Proposition 14 of \cite{szulkinweth2010book} shows that $\mathcal{J}_U' (t_v v) = 0$, or equivalently, $t_v v$ is a critical point of $\mathcal{J}_U$.
\end{proof}

\begin{lemma}\label{lemma_nehari_minimizer_for_Omega}
    Assume (A1-b) and (A2). Then
    \begin{equation*}
        \mathfrak{m}_2 (\Om) = \inf_{\mathcal{N}(\Om)} \mathcal{J}_\Om = \mathcal{J}_\Om (u).
    \end{equation*}
\end{lemma}

\begin{proof}
    By Lemma \ref{lemma_infimum_finite_in_case_A1-b}, there exists $v \in \mathcal{N}(\Om)$ such that $\mathcal{J}_{\Om}' (v) = 0$ and $\mathfrak{m}_2 (\Om) = \mathcal{J}_\Om (v)$. In view of \eqref{equn_nehari_minimizer_only_non-negative}, we can assume that $v \geq 0$. Therefore, $v$ is a solution of \eqref{P}. Since $u$ is a least energy solution, we have $ \mathfrak{m}_2 (\Om) = \mathcal{J}_{\Om} (v) \geq \mathcal{J}_{\Om} (u) $. Therefore, we get $\mathfrak{m}_2 (\Om) = \mathcal{J}_{\Om} (u)$.
\end{proof}

\subsection{Auxiliary Lemmas}

Now onward, we treat the hypotheses (A1-a) and (A1-b) simultaneously. To this end, we set
\begin{equation*}
    \mathcal{C}(U) := \displaystyle \begin{cases}
        \mathcal{K}_M (U), \text{ in case of (A1-a)}\\[1em]
        \mathcal{N}(U), \text{ in case of (A1-b)}
    \end{cases}
    \quad \text{ and } \quad \quad
    \mathfrak{m}(U) := \inf_{\mathcal{C}(U)} \mathcal{J}_{U}.
\end{equation*}

\begin{lemma}\label{lemma_t_*}
    Assume (A1)-(A2). Then $u \in \mathcal{C}(\Om)$, $\mathcal{J}_\Om (u) = \mathfrak{m}(\Om)$ and there exists $t_* \in (0,1]$ such that
    \begin{equation*}
        t_* u^* \in \mathcal{C}(\Om^*) \quad \text{and} \quad \mathcal{J}_\Om (t_* u) \leq \mathcal{J}_\Om (u).
    \end{equation*}
    Moreover, in case of (A1-a), $t_* = 1$; and in case of (A1-b), there exists $t_0 >0$, depending only on $n$, $p$, $s$, $\m{\Om}$, $M$, $r$ and $C_0$, such that $t_* \geq t_0$.
\end{lemma}

\begin{proof}
    We consider the two cases.

    \medskip

    \noindent\textbf{Case (A1-a):} In this case, $\mathcal{C}(\Om) = \mathcal{K}_M (\Om)$. Clearly, $u \in \mathcal{C}(\Om)$ and by Lemma \ref{lemma_K_M_minimizer},
    \[\mathfrak{m}(\Om) = \inf_{\mathcal{K}_M (\Om)} \mathcal{J}_\Om = \mathcal{J}_\Om (u).\]
    Moreover, $u^* \in \mathcal{C}(\Om^*)$ and hence the conclusions hold trivially with $t_* = 1$.

    \medskip

    \noindent\textbf{Case (A1-b):} In this case, $\mathcal{C}(\Om) = \mathcal{N} (\Om)$. Since $u$ is a solution of \eqref{P}, clearly $u \in \mathcal{N} (\Om)$ and by Lemma \ref{lemma_nehari_minimizer_for_Omega}, $\mathfrak{m}(\Om) = \mathcal{J}_{\Om} (u)$. Now, as $u^* \in \Dsp (\Om^*)$, the associated fibering map $\psi_{u^*}$ admits a unique critical point $t_* =t_{u^*}$ and $t_* u^* \in \mathcal{N}(\Om^*)$. Then
    \begin{equation*}
        \seminorm{t_* u^*}^p = \int_{\Om^*} f(t_* u^*) t_* u^* \dx \text{ or, } \seminorm{u^*}^p = \int_{\Om^*} \frac{f(t_* u^*)}{(t_*u^*)^{p-1}} (u^*)^p \dx.
    \end{equation*}
    Therefore, as $u$ solves \eqref{P}, applying Proposition \ref{proposition_equimeasurability} and the nonlocal \pz inequality \cite[Theorem 9.2]{lieb1989nonlocal_plya_szego}, we get
    \begin{equation*}
        \int_{\Om^*} \frac{f(u^*)}{(u^*)^{p-1}} (u^*)^p \dx = \int_{\Om^*} f(u^*) u^* \dx = \int_{\Om} f(u) u \dx = \seminorm{u}^p \geq \seminorm{u^*}^p = \int_{\Om^*} \frac{f(t_* u^*)}{(t_*u^*)^{p-1}} (u^*)^p \dx.
    \end{equation*}
    By our assumption (A1-b), the map $t \mapsto \int_{\Om^*} \frac{f(tu^*)}{(tu^*)^{p-1}}\ (u^*)^{p} \dx$ is increasing and hence we must have $t_* \leq 1$. Furthermore, as $u \in \mathcal{N} (\Om)$, it follows from \eqref{fibering_map_critical_point} that $t =1$ is the point of maximum for the fibering map $\psi_u (t)$ and hence $\mathcal{J}_\Om (t_* u) \leq \mathcal{J}_\Om (u)$.

    Now, it only remains to show that there exists $t_0 >0$, depending only on $n$, $p$, $s$, $\m{\Om}$, $M$, $r$ and $C_0$, such that $t_* \geq t_0$. Note that as $\lim_{t \to 0+} \frac{f(t)}{t^{p-1}} =0$, using the growth condition $f(t) \leq C_0 (1+t^r)$, it follows that for every $\epsilon > 0$, there exists $c_\epsilon > 0$ such that $f(t)t \leq \epsilon t^p + c_\epsilon t^{r+1}$. Since $t_* u^* \in \mathcal{N} (\Om^*)$, using this fact for $\epsilon = \frac{1}{2} \lambda_{s,p} (\Om^*)$, we get 
    \begin{align*}
        t_*^p \seminorm{u^*}^p &= \int_{\Om^*} f \left(t_* u^* \right) t_* u^* \dx \leq \int_{\Om^*} \left[ \epsilon t_*^p (u^*)^p + c_\epsilon t_*^{r+1} (u^*)^{r+1} \right] \dx\\
        &\leq \epsilon t_*^p \norm{u^*}_p^p + c_\epsilon t_*^{r+1} M^{r + 1 - p} \norm{u^*}_p^p, \text{ as } r > p-1 \\
        &\leq \frac{1}{\lambda_{s,p} (\Om^*)} \left[ \epsilon t_*^p \seminorm{u^*}^p + c_\epsilon t_*^{r+1} M^{r + 1 - p} \seminorm{u^*}^p \right].
    \end{align*}
    so that on simplification, we obtain
    \begin{equation*}
        t_*^p \seminorm{u^*}^p \leq \frac{2 c_\epsilon}{\lambda_{s,p} (\Om^*)} M^{r+1-p} t_*^{r+1} \seminorm{u^*}^p.
    \end{equation*}
    This implies that $t_* \geq t_0$, for some $t_0 >0$ which depends only on $n$, $p$, $s$, $\m{\Om}$, $M$, $r$ and $C_0$. This completes the proof.
\end{proof}

\begin{lemma}\label{lemma_ps_deficit_to_energy_deficit}
    Assume (A1)-(A2) and $t_*$ be as in Lemma \ref{lemma_t_*}. Then
    \begin{equation*}
        0 \leq \frac{t_*^p}{p}\ \delta_{\mathrm{PS}} (u) \leq \mathfrak{m} (\Om) - \mathfrak{m} (\Om^*).
    \end{equation*}
\end{lemma}

\begin{proof}
    From Lemma \ref{lemma_t_*}, we obtain $t_* \in (0,1]$ such that
    \begin{equation}\label{equn_symmetry_claim_2}
        t_* u^* \in \mathcal{C} (\Om^*) \quad \text{and} \quad \mathcal{J}_{\Om} (t_* u) \leq \mathcal{J}_{\Om}(u) = \mathfrak{m}(\Om).
    \end{equation}
    Applying Proposition \ref{proposition_equimeasurability} to the function $F(t_* \cdot)$, we get
    \begin{align*}
        \mathfrak{m} (\Om^*) = \inf_{\mathcal{C} (\Om^*)} \mathcal{J}_{\Om^*} \leq \mathcal{J}_{\Om^*} (t_* u^*) &= \frac{t_*^p}{p}\ \seminorm{u^*}^p - \int_{\sr^n} F(t_* u^*) \dx\\
        &= \frac{t_*^p}{p}\ \seminorm{u^*}^p - \int_{\sr^n} F(t_* u) \dx\\
        &= \mathcal{J}_{\Om}(t_* u) - \frac{t_*^p}{p} \left( \seminorm{u}^p - \seminorm{u^*}^p \right) \leq \mathfrak{m}(\Om) - \frac{t_*^p}{p}\ \delta_{\mathrm{PS}} (u),
    \end{align*}
    where the last inequality follows from \eqref{equn_symmetry_claim_2}. Thus, rearranging the terms and from the nonlocal \pz inequality \cite[Theorem 9.2]{lieb1989nonlocal_plya_szego}, we derive that
    \[ 0 \leq \frac{t_*^p}{p}\ \delta_{\mathrm{PS}} (u) \leq \mathfrak{m} (\Om) - \mathfrak{m} (\Om^*) \]
    and this completes the proof.
\end{proof}

\begin{lemma}\label{lemma_energy_deficit_estimate}
    Assume (A1)-(A2). If $B_{(1-\eta) \rho_{\Om}} (x_0) \subseteq \Om $ for some $x_0 \in \Om$ and $\eta \in \left[ 0, \frac{1}{2} \right]$, then there exists a constant $C>0$, depending on $n$, $p$, $s$, $\m{\Om}$, $M$, $M_f$, and also on $C_0$ and $r$ in case of (A1-b), such that
    \begin{equation*}
        \mathfrak{m} (\Om) - \mathfrak{m} (\Om^*) \leq C \eta.
    \end{equation*}
    In particular, $\mathfrak{m} (\Om) - \mathfrak{m} (\Om^*) \leq C\ \mathcal{D}_{\mathrm{in}} (\Om)$ whenever $\mathcal{D}_{\mathrm{in}} (\Om) \leq \frac{1}{2}$.
\end{lemma}

\begin{proof}
    Set $\varrho:= 1 - \eta \in \left[ \frac{1}{2}, 1 \right]$. Since $B_{\varrho \rho_{\Om}} (x_0) \subseteq \Om $, we have $\mathcal{C} \left(B_{\varrho \rho_{\Om}} (x_0) \right) \subseteq \mathcal{C} (\Om) $ and hence
    \begin{equation}\label{equn_reduction_to_balls}
        \mathfrak{m} (\Om) \leq \mathfrak{m} \left( B_{\varrho \rho_{\Om}} (x_0) \right) = \mathfrak{m} \left( B_{\varrho \rho_{\Om}} \right) \implies \mathfrak{m} (\Om) - \mathfrak{m} (\Om^*) \leq \mathfrak{m} \left( B_{\varrho \rho_{\Om}} \right) - \mathfrak{m} (\Om^*),
    \end{equation}
    where $B_{\varrho \rho_{\Om}} = B_{\varrho \rho_{\Om}} (0)$. Now, we establish the following claim.

    \medskip

    \noindent\textbf{Claim: } There exists $C>0$, depending on $n$, $p$, $s$, $\m{\Om}$, $M$, $M_f$, and also on $C_0$ and $r$ in case of (A1-b), such that
    \begin{equation}\label{equn_energy_deficit_main_claim}
        \mathfrak{m} \left( B_{\varrho \rho_{\Om}} \right) - \mathfrak{m} (B_{\rho_{\Om}}) \leq C \eta.
    \end{equation}

    \medskip

    We prove the claim separately for the two cases. Before that we recall that since $\eta \in \left[ 0, \frac{1}{2} \right]$, we have the following elementary inequalities
    \begin{equation}\label{equn_eta_inequality}
        \abs{\varrho^{n-sp} - 1} = \abs{(1 - \eta)^{n-sp} - 1} \leq \abs{n-sp} \max{ \left\{ 1, 2^{1+sp -n} \right\}} \eta \quad \text{and} \quad 0 \leq 1 - \varrho^n \leq n (1 - \varrho) = n \eta.
    \end{equation}

    \medskip

    \noindent\textbf{Case (A1-a):} By Lemma \ref{lemma_infimum_attained_in_case_A1-a}, there exists $v \in \mathcal{K}_M ( B_{\rho_\Om} )$ such that $\mathcal{J}_{B_{\rho_\Om}} (v) = \mathfrak{m} (B_{\rho_{\Om}})$. Then $v_{\varrho} := v (\cdot / \varrho) \in \mathcal{K}_M (B_{\varrho \rho_{\Om}})$. Thus,
    \begin{equation}\label{equn_energy_deficit_case_a}
        \mathfrak{m} \left( B_{\varrho \rho_{\Om}} \right) - \mathfrak{m} (B_{\rho_{\Om}}) \leq \mathcal{J}_{B_{\varrho\rho_\Om}} (v_{\varrho}) - \mathcal{J}_{B_{\rho_\Om}} (v) = \frac{\varrho^{n-sp} - 1}{p} \seminorm{v}^p + ( 1 - \varrho^n) \int_{\sr^n} F(v) \dx.
    \end{equation}
    Now, $\mathcal{J}_{B_{\rho_\Om}} (v) = \mathfrak{m} (B_{\rho_{\Om}}) \leq \mathcal{J}_{B_{\rho_\Om}} (0) = 0$ and hence
    \begin{equation*}
        \frac{1}{p} \seminorm{v}^p \leq \int_{\sr^n} F(v) \dx \leq M M_f \m{\Om}.
    \end{equation*}
    Consequently, using \eqref{equn_eta_inequality}, it follows from \eqref{equn_energy_deficit_case_a} that
    \begin{equation*}
        \mathfrak{m} \left( B_{\varrho \rho_{\Om}} \right) - \mathfrak{m} (B_{\rho_{\Om}}) \leq c_{n,p,s} M M_f \m{\Om} \eta.
    \end{equation*}
    This proves \eqref{equn_energy_deficit_main_claim} in case (A1-a).

    \medskip

    \noindent\textbf{Case (A1-b):} By Lemma \ref{lemma_infimum_finite_in_case_A1-b} and Remark \ref{remark_nehari_non-negative}, there exists $v \in \mathcal{N} ( B_{\rho_\Om} )$, $v \geq 0$, such that $\mathcal{J}_{B_{\rho_\Om}} (v) = \mathfrak{m} (B_{\rho_{\Om}})$. Define $v_{\varrho} := v (\cdot / \varrho)$. Then there exists $t_\varrho > 0$, the unique critical point of the corresponding fibering map $\psi_{v_{\varrho}}$, such that $t_\varrho v_\varrho \in \mathcal{N} (B_{\varrho\rho_{\Om}})$. Thus
    \begin{align}\label{equn_energy_deficit_case_b}
        \mathfrak{m} (B_{\varrho\rho_{\Om}}) \leq \mathcal{J}_{B_{\varrho\rho_\Om}} (t_\varrho v_\varrho) &= \frac{t_\varrho^p}{p} \seminorm{v_\varrho}^p - \int_{\sr^n} F(t_\varrho v_\varrho) \dx = \frac{\varrho^{n-sp}\ t_\varrho^p}{p}\ \seminorm{v}^p - \varrho^n \int_{\sr^n} F(t_\varrho v) \dx\nonumber\\
        &= \mathcal{J}_{B_{\rho_\Om}} (t_\varrho v) + (\varrho^{n-sp} - 1) \frac{t_\varrho^p}{p} \seminorm{v}^p + (1 - \varrho^n) \int_{\sr^n} F(t_\varrho v) \dx.
    \end{align}
    Since $v \in \mathcal{N} (B_{\rho_{\Om}})$, by \eqref{fibering_map_critical_point}, we get
    \begin{equation}\label{rs_bound_1}
        \mathcal{J}_{B_{\rho_\Om}} (t_\varrho v) \leq \max_{t>0}{ \mathcal{J}_{B_{\rho_\Om}} (tv) } = \mathcal{J}_{B_{\rho_\Om}} (v) = \mathfrak{m} (B_{\rho_{\Om}}).
    \end{equation}
    Furthermore, as $t_\varrho v_\varrho \in \mathcal{N} (B_{\varrho\rho_{\Om}})$, simplifying the Nehari condition, we have
    \begin{equation*}
        \varrho^{-sp} \seminorm{v}^p = \int_{\sr^n} \frac{f(t_\varrho v)}{(t_\varrho v)^{p-1}} v^p \dx, \text{ for every } \varrho \in \left[ \frac{1}{2}, 1 \right].
    \end{equation*}
    Since $\varrho \mapsto \varrho^{-sp} \seminorm{v}^p$ is decreasing, for every $\varrho \in \left[ \frac{1}{2}, 1 \right]$, there holds
    \begin{equation*}
        \int_{\sr^n} \frac{f(t_\varrho v)}{(t_\varrho v)^{p-1}} v^p \dx = \varrho^{-sp} \seminorm{v}^p \leq \left(\frac{1}{2}\right)^{-sp} \seminorm{v}^p = \int_{\sr^n} \frac{f(t_{1/2} v)}{(t_{1/2} v)^{p-1}} v^p \dx.
    \end{equation*}
    Again since $t \mapsto \int_{\sr^n} \frac{f(t v)}{(t v)^{p-1}} v^p \dx$ is increasing, we must have
    \begin{equation}
        t_{\varrho} \leq t_{1/2}, \text{ for every } \varrho \in \left[ \frac{1}{2}, 1 \right].
    \end{equation}
    Therefore, combining \eqref{equn_energy_deficit_case_b}, \eqref{rs_bound_1} and \eqref{equn_eta_inequality}, we get
    \begin{equation*}
        \mathfrak{m} (B_{\varrho\rho_{\Om}}) \leq \mathfrak{m} (B_{\rho_{\Om}}) + C \eta
    \end{equation*}
    and this proves our claim in case (A1-b).
    
    \medskip

    Consequently, recalling that $\Om^* = B_{\rho_{\Om}}$, combining \eqref{equn_reduction_to_balls} and \eqref{equn_energy_deficit_main_claim}, we conclude that
    \begin{equation*}
        \mathfrak{m} (\Om) - \mathfrak{m} (\Om^*) \leq C \eta,
    \end{equation*}
    where $C>0$ depends only on $n$, $p$, $s$, $\m{\Om}$, $M$, $M_f$, and also on $C_0$ and $r$ in case of (A1-b).

    \medskip

    Finally, note that $\left( 1 - \mathcal{D}_{\mathrm{in}} (\Om) \right) \rho_\Om = r_{\mathrm{in}} (\Om)$. Thus if $x_0 \in \Om$ be a point for which $r_{\mathrm{in}} (\Om)$ is attained, then $B_{\left( 1 - \mathcal{D}_{\mathrm{in}} (\Om) \right) \rho_\Om} (x_0) = B_{r_{\mathrm{in}} (\Om)} (x_0) \subseteq \Om$. Therefore, whenever $\mathcal{D}_{\mathrm{in}} (\Om) \leq \frac{1}{2}$, taking $\eta = \mathcal{D}_{\mathrm{in}} (\Om)$, we obtain $\mathfrak{m} (\Om) - \mathfrak{m} (\Om^*) \leq C\ \mathcal{D}_{\mathrm{in}} (\Om)$. This completes the proof.
\end{proof}

\subsection{Proof of Theorem \ref{theorem_symmetry_stability}}

Now, we present the proof of Theorem \ref{theorem_symmetry_stability}.

\medskip

\noindent\textbf{Proof of Theorem \ref{theorem_symmetry_stability}:} We show that there exists $C > 0$, depending on $n$, $p$, $s$, $\m{\Om}$, $M$, $M_f$, and also on $C_0$ and $r$ in case of (A1-b), such that
\begin{equation}\label{equn_symmetry_main_estimate}
    \inf_{x_0 \in \sr^n} \int_{\sr^n} \abs{u(x) - u^* (x+ x_0)} \dx \leq C\ \mathcal{D}_{\mathrm{in}}(\Om)^{\gamma'},
\end{equation}
where $\mathcal{D}_{\mathrm{in}} (\Om)$ is the normalized inradius deficit, $\gamma' := \min \left\{ \gamma, 1/p \right\}$ and $\gamma$ is as in Theorem \ref{theorem_polya_szego_stability}.

We first observe that if $\mathcal{D}_{\mathrm{in}} (\Om) \geq \frac{1}{2}$, then the above estimate \eqref{equn_symmetry_main_estimate} holds for any $\gamma' >0$. Indeed, using Lemma \ref{lemma_poincare_finite_measure} and \eqref{equn_bound_seminorm_with_M_and_Mf}, we obtain
\begin{align*}
    \inf_{x_0 \in \sr^n} \int_{\sr^n} \abs{u(x) - u^*(x+x_0)} \dx &\leq \norm{u}_1 + \norm{u^*}_1 = 2 \norm{u}_1 \leq 2 \norm{u}_p \m{\Om}^{(p-1)/p} \\
    &\leq c\ \seminorm{u}, \text{ where } c= c \left(n, p, s, \m{\Om} \right)\\
    &= c\ \left( M M_f \m{\Om} \right)^{1/p} \leq C\ \mathcal{D}_{\mathrm{in}} (\Om)^{\gamma'},
\end{align*}
for any $\gamma' > 0$ as $\mathcal{D}_{\mathrm{in}} (\Om) \geq \frac{1}{2}$ and $C = C \left(n, p, s, \m{\Om}, M, M_f \right)$.

\medskip

Next, we assume that $\mathcal{D}_{\mathrm{in}} (\Om) < \frac{1}{2}$ and establish \eqref{equn_symmetry_main_estimate}. Since $u = 0$ a.e. in $\bdry$, $u$ satisfies \eqref{finite_measure_condition}. Thus, from Theorem \ref{theorem_polya_szego_stability}, we obtain positive constants $C_{\mathrm{PS}}$ and $\gamma_{\mathrm{PS}}$, depending only on $n$, $p$ and $s$, such that
\begin{align}\label{equn_symmetry_1}
    &\inf_{x_0 \in \sr^n} \int_{\sr^n} \abs{u(x) - u^*(x+x_0)} \dx \nonumber \\
    \leq\ & C_{\mathrm{PS}}\ \m{\{ u > 0\}}^{1- \frac{1}{p} + \frac{s}{n}} \seminorm{u^*}\ \mathcal{D}_{\mathrm{PS}} (u)^{\gamma_{\mathrm{PS}}} \nonumber \\
    \leq\ & c\ \seminorm{u^*}\ \mathcal{D}_{\mathrm{PS}} (u)^{\gamma'}, \text{ where } \gamma' = \min \left\{ \gamma_{\mathrm{PS}},\ \frac{1}{p} \right\} \text{ and } c= c \left(n, p, s, \m{\Om} \right) \nonumber \\
    =\ & c\ \seminorm{u^*}^{1- p \gamma'} \ \delta_{\mathrm{PS}} (u)^{\gamma'} \leq c\ \seminorm{u}^{1- p \gamma'} \ \delta_{\mathrm{PS}} (u)^{\gamma'}, \text{ by Theorem B, as } 1- p \gamma' \geq 0 \nonumber \\
    \leq\ & c\ \left( M M_f \m{\Om}\right)^{\frac{1}{p} \left( 1 - p\gamma' \right)} \delta_{\mathrm{PS}} (u)^{\gamma'} = C\ \delta_{\mathrm{PS}} (u)^{\gamma'},
\end{align}
where $\delta_{\mathrm{PS}} (u) = \seminorm{u}^p - \seminorm{u^*}^p$ and $C= C \left(n, p, s, \m{\Om}, M, M_f \right)$.

\medskip

Now, from Lemma \ref{lemma_ps_deficit_to_energy_deficit}, we have
\begin{equation}\label{equn_symmetry_claim_1}
    \delta_{\mathrm{PS}} (u) \leq \frac{p}{t_*^p} \left( \mathfrak{m} (\Om) - \mathfrak{m} (\Om^*) \right),
\end{equation}
where $t_* \in (0,1]$ is as in Lemma \ref{lemma_t_*}. Consequently, as $\mathcal{D}_{\mathrm{in}} (\Om) < \frac{1}{2}$, combining \eqref{equn_symmetry_1}, \eqref{equn_symmetry_claim_1} and applying Lemma \ref{lemma_energy_deficit_estimate}, it follows that
\begin{equation}\label{equn_symmetry_2}
    \inf_{x_0 \in \sr^n} \int_{\sr^n} \abs{u(x) - u^*(x+x_0)} \dx \leq C\ \left( \mathfrak{m} (\Om) - \mathfrak{m} (\Om^*) \right)^{\gamma'} \leq C\ \mathcal{D}_{\mathrm{in}} (\Om)^{\gamma'},
\end{equation}
where $C$ depends on $n$, $p$, $s$, $\m{\Om}$, $M$, $M_f$, and also on $C_0$ and $r$ in case of (A1-b). This completes the proof.\hfill\qed

\medskip

Next, we proceed to the proof of Corollary \ref{corollary_symmetry_stability_convex}, where we show that for convex domains, the inradius deficit $\mathcal{D}_{\rm in}(\Om)$ can be replaced by the isoperimetric deficit
\begin{equation*}
    \mathcal{D}_{\text{iso}}(\Omega;s)=\frac{P_s(\Omega)-P_{s}(\Omega^*)}{P_s(\Omega^*)}.
\end{equation*}
To this end, we first deduce the following supporting lemma. Recall that $\omega_n$ and $\omega_{n-1}$ denote the volume of the unit balls in $\R^n$ and $\R^{n-1}$ respectively.

\begin{lemma}\label{cap estimate}
    Let $\Om\subset\Rn$ be bounded, open and convex. Let $x_0$ be a point for which the infimum in $\mathcal{A}(\Om)$ is attained and let $R:=(\m{\Om}/\omega_n)^{1/n}$. Then 
    \begin{equation*}
        B_{(1-\eta)R}(x_0) \subset \Om, \text{ for every } \eta \geq \eta_0 := \left( \frac{n \om_n}{\om_{n-1}} \mathcal{A}(\Om) \right)^{\frac{2}{n+1}}.
    \end{equation*}
    In particular, $\mathcal{D}_{\rm in}(\Om) \leq \eta_0$.
\end{lemma}

\begin{proof}
    Suppose, for contradiction, that there exists $\eta \geq \eta_0$ and a point $z$ such that $|z - x_0| < (1-\eta)R$ but $z \not\in \Om$. Then the distance of $z$ from $\partial B_R(x_0)$ is given by
    \begin{equation}\label{equn_convex_lemma}
        h = R - |z - x_0| > \eta R \geq \eta_0 R.
    \end{equation}
    Since $\Om$ is open and convex, Hahn-Banach separation gives a closed half-space $H$ satisfying $\Om \subset H$ and $z \in \partial H$. Thus, the spherical cap $\mathcal{C}_0 := B_R (x_0) \setminus H \subset B_R (x_0) \setminus \Om$ and has a height at least $R - \mathrm{dist}(x_0, \partial H) \geq R - |z - x_0| = h$.

    Now, a cap of $B_R (x_0)$ of height $h \in (0,R]$ contains the cone with apex at the pole over the $(n-1)$-dimensional disc of radius $a = \sqrt{2Rh - h^{2}} \geq \sqrt{Rh}$. Hence,
    \begin{equation*}
        \m{\mathcal{C}_0} \geq \frac{\omega_{n-1} a^{n-1} h}{n} \geq \frac{\omega_{n-1}}{n} R^{\frac{n-1}{2}} h^{\frac{n+1}{2}}.
    \end{equation*}
    Since $\mathcal{C}_0 \subset \Om\ \Delta\ B_R (x_0)$ and $\m{\Om\ \Delta\ B_R (x_0)} = \mathcal{A}(\Om) \omega_n R^{n}$, we thus obtain
    \begin{equation*}
        \frac{\omega_{n-1}}{n} \left( \frac{h}{R} \right)^{\frac{n+1}{2}} \leq \m{\mathcal{C}_0} R^{-n} \leq \om_n \mathcal{A}(\Om) \implies h \leq \eta_0 R,
    \end{equation*}
    which contradicts \eqref{equn_convex_lemma}. Therefore, $B_{(1-\eta)R}(x_0) \subset \Om$ for every $\eta \geq \eta_0$. Finally, if $r_{\rm in} (\Om)$ is the inradius of $\Om$, then $r_{\rm in} (\Om) \geq (1 - \eta_0)R$ which implies that $\mathcal{D}_{\rm in}(\Om) \leq \eta_0$.
\end{proof}

\noindent\textbf{Proof of Corollary \ref{corollary_symmetry_stability_convex}:} Since $\Om$ is convex, by Lemma \ref{cap estimate}, there exists $c_1 = c_1 (n) > 0$ such that
\begin{equation*}
    \mathcal{D}_{\rm in}(\Om) \leq c_1\ \mathcal{A}(\Om)^{\frac{2}{n+1}}.
\end{equation*}
Therefore, applying Theorem \ref{theorem_symmetry_stability} and the quantitative nonlocal isoperimetric inequality (Theorem \ref{theorem_nonlocal_isoperimetric}), we obtain $C > 0$, depending only on $n$, $p$, $s$, $\m{\Om}$, $M$, $M_f$, and also on $C_0$ and $r$ in case of (A1-b), such that
\begin{equation*}
    \inf_{x_0 \in \sr^n} \int_{\sr^n} \abs{u(x) - u^* (x+ x_0)} \dx \leq c_2\ \mathcal{A}(\Om)^{\frac{2 \gamma'}{n+1}} \leq C\ \mathcal{D}_{\rm iso}(\Om;s)^{\frac{\gamma'}{n+1}},
\end{equation*}
where $\gamma'$ is as in Theorem \ref{theorem_symmetry_stability}.\hfill\qed


\section*{Acknowledgements}

The authors are grateful to Dr. Debdip Ganguly and Dr. Dhanya Rajendran for their kind support. A. Banerjee is supported by the Doctoral Fellowship of the Indian Statistical Institute, Delhi
Centre. S. Pramanik acknowledges the support of the Prime Minister's Research Fellowship, and subsequently, the Institute Fellowship of the Indian Institute of Science Education and Research Thiruvananthapuram.

\section*{AI Declaration}

The authors declare that no AI tools were used in the preparation of this manuscript. The authors take full responsibility for the content of the paper.


\bibliographystyle{amsplain}
\bibliography{ref_arxiv}

\bigskip

\end{document}